\documentclass[a4paper, 11pt]{article}
\usepackage [a4paper,left=2.5cm,bottom=2.5cm,right=2.5cm,top=2.5cm]{geometry}
\usepackage{mathpazo}
\usepackage[english]{babel}
\usepackage{amssymb}
\usepackage{amsmath,amsthm, dsfont}
\usepackage{subcaption}
\usepackage{comment}
\usepackage{tabularx,array}
\usepackage{graphicx, url}
\usepackage{enumitem} 
\usepackage{bm}
\usepackage{bbm}
\usepackage{xcolor}
\usepackage{graphicx}
\usepackage{todonotes}
\usepackage{todonotes}
\usepackage{hyperref}
\usepackage{tikz}
\usepackage{xcolor}
\hypersetup{colorlinks=true, linkcolor=blue,citecolor=gray}
\usepackage[nameinlink,capitalise]{cleveref}
\usepackage[normalem]{ulem}
\crefformat{equation}{#2(#1)#3}

\theoremstyle{plain}
\theoremstyle{plain}
\newtheorem{assumption}{Assumption}
\crefname{assumption}{Assumption}{Assumptions}
\newtheorem{theorem}{Theorem}[section]
\newtheorem{lemma}[theorem]{Lemma}
\newtheorem{corollary}[theorem]{Corollary}
\newtheorem{proposition}[theorem]{Proposition}
\newtheorem{example}[theorem]{Example}
\newtheorem{remark}[theorem]{Remark}
\newtheorem{definition}{Definition}

\newcommand{\E}[1]{\mathbb{E}\left[ #1 \right]}
\newcommand{\Et}[1]{\widetilde{\mathbb{E}}\left[ #1 \right]}

\newcommand{\R}{\mathbb{R}}
\newcommand{\N}{\mathbb{N}}

\renewcommand{\P}{\mathbb{P}}

\newcommand{\F}{\mathcal{F}}

\newcommand{\D}{\mathbb{D}}

\title{Nonparametric estimation of interaction potentials in fractional particle systems and the impact of the initial distribution}

\author{Chiara Amorino\thanks{Universitat Pompeu Fabra and Barcelona School of Economics, Department of Economics and Business, Ram\'on Trias Fargas 25-27, 08005, Barcelona, Spain. CA gratefully acknowledges financial support of PID2022-138268NB-I00/AEI/10.13039/501100011033.}%
\and
Yasan Odeh \thanks{Universit\'e Côte d’Azur, Laboratoire J.A. Dieudonné, UMR CNRS 7351, Nice, 06108, France, and Centrale Méditerranée.}
\and
Radomyra Shevchenko\footnotemark[2]%
}

\date{\today}
\begin{document}
\maketitle

\begin{abstract}
We study nonparametric estimation of the drift function in interacting particle systems driven by independent fractional Brownian motions with Hurst parameter \(H\in[1/2,1)\). We observe continuously the trajectories of \(N\) interacting particles over a finite time interval and construct a projection estimator for a general measure-dependent drift. Our first result provides an oracle-type risk bound and relies on a new concentration inequality for the empirical Gram matrix, established through Malliavin calculus. We then specialize to convolution-type interactions, \(b(x,\mu)=(\varphi\star\mu)(x)\), and investigate the estimation of the interaction potential \(\varphi\) in \(L^2(\mathbb T)\). The main difficulty is that convolution can make the inverse problem severely ill-conditioned: the relevant Gram matrix is governed by the Fourier coefficients of the evolving mean-field distribution. We show how to control this degeneracy by exploiting the Fourier decay of the initial distribution and choosing an observation horizon that shrinks with the projection dimension. This yields polynomial convergence rates for suitable initial distributions, whereas Gaussian initial distributions lead to logarithmic rates. Finally, since the theoretical estimator involves an unobservable Skorohod integral, we construct a computable approximation by exploiting the short-time behaviour of the Malliavin derivative. We prove that this second estimator inherits the \(L^2\)-consistency of the theoretical one.

\end{abstract}

\tableofcontents

\section{Introduction}

Interacting particle systems provide a natural mathematical framework for describing the collective evolution of large populations of agents whose individual dynamics depend on the states of the other particles. Originating in kinetic theory and statistical mechanics, these models have become central objects in probability theory, leading to a rich theory of mean-field limits, propagation of chaos and nonlinear Markov processes; see, among others, \cite{kac56, mck66} and \cite{szn91}. Beyond their mathematical interest, interacting particle systems and their associated McKean-Vlasov equations arise in a wide range of applications, including large financial systems, neuroscience, population dynamics and opinion dynamics; see, for instance, \cite{bal12, gie20} and \cite{goddard2022noisy}. More recently, mean-field models have also become prominent in optimization and machine learning; see \cite{CarmonaDelarue2018} for a broad account of the probabilistic framework and its applications.

In many stochastic models, the fluctuations affecting individual agents may exhibit temporal dependence and memory that are not adequately described by standard Brownian motion. Fractional Brownian motion, which allows for persistent or anti-persistent increments depending on its Hurst parameter, provides a natural alternative in such situations. It has been used to model long-range dependence in applications ranging from finance and geophysics to biomedical data; see, for example, \cite{Com12, Lai00} and \cite{MandelbrotVannessRepresentation}. Combining fractional noise with mean-field interactions is therefore a natural way to account simultaneously for temporal dependence at the individual level and collective effects at the population level. Concrete examples of interacting systems driven by fractional Brownian motion have recently appeared as well. In particular, \cite{House2025} proposes a mean-density interaction model motivated by the growth of axon cells in vertebrate brains, where self-repulsion effects suggest that independent-particle descriptions may be insufficient.

From a probabilistic perspective, the combination of mean-field interactions and fractional noise has attracted increasing attention. The propagation of chaos phenomenon connects the dynamics of a large interacting system to a nonlinear stochastic differential equation, commonly referred to as a McKean-Vlasov equation. Under suitable assumptions, as the number of particles increases, the empirical measure converges to the law of the limiting nonlinear process, and individual particles become asymptotically independent. This framework has been studied extensively for Brownian systems and, more recently, for systems driven by general additive noise and fractional Brownian motion; see \cite{pathwiseMcKeanvlasov, singulardrift}. These probabilistic developments provide a foundation for the statistical analysis of interacting systems with memory.

The statistical analysis of interacting particle systems has developed considerably in recent years, with contributions to parametric, semiparametric and nonparametric inference. In the Brownian setting, nonparametric estimation has been studied for general measure-dependent drifts and for convolution-type interaction functions; see \cite{amorino2025polynomial, DellaMaestraHoffmann2022, nonparametric_IPS_Podolskij}. The latter work highlights a fundamental difficulty in estimating an interaction potential: the observations provide information on the convolution of the unknown potential with the particle distribution, rather than on the potential itself. Consequently, the norm naturally induced by the statistical model may be substantially weaker than the usual \(L^2\)-norm. In particular, \cite{nonparametric_IPS_Podolskij} establishes a logarithmic minimax lower bound for the conventional \(L^2(\mathbb R)\)-loss in their stationary Brownian setting, despite obtaining substantially faster rates under a norm adapted to the convolution structure. This illustrates that the difficulty of recovering the interaction potential is already present in the Brownian case. It is caused by the smoothing effect of convolution, rather than by the fractional nature of the driving noise.

A related issue has recently been investigated from a different perspective by \cite{NicklPavliotisRay2025}, who studies Bayesian nonparametric inference for periodic interaction potentials from noisy space-time observations of the mean-field density. Their results show that the initial distribution plays a decisive role in the identifiability of the interaction potential. More precisely, under a suitable deconvolvability condition on the Fourier coefficients of the initial density, they obtain polynomial convergence rates. A key ingredient is a short-time stability argument: by restricting attention to a time interval whose length decreases with the number of Fourier modes considered, they exploit the information present in the initial condition before it is lost through the evolution of the mean-field density. This observation is particularly relevant to the present work. It suggests that the ill-conditioning induced by convolution need not lead inevitably to logarithmic rates, and that the attainable accuracy can depend strongly on the Fourier behaviour of the initial distribution and on the time interval over which the system is observed.

The corresponding statistical problem for interacting particle systems driven by fractional Brownian motion is much less developed. For a single fractional stochastic differential equation, nonparametric estimation from independent and identically distributed trajectories has been studied in \cite{Comte2021}. The authors construct projection estimators based on Skorohod integrals and derive convergence rates for suitable choices of approximation spaces. The issue of computability of these estimators has been further investigated in \cite{marie2025computable}, which studies an approximation of the Skorohod-based projection estimator that can be calculated from the observed trajectories. These works provide important foundations for nonparametric inference in fractional stochastic differential equations, but they consider independent copies of a single process. In an interacting particle system, the trajectories are dependent at every finite \(N\), since each particle evolves according to the empirical distribution of the whole system. Although propagation of chaos provides an asymptotic connection with independent copies of a McKean-Vlasov diffusion, this dependence must be handled in the construction and analysis of the estimator.

For interacting particle systems driven by fractional Brownian motion, recent work has addressed parametric inference under continuous and discrete observations (see \cite{AMORINO2026104857} and \cite{Aug}, respectively). The present paper develops a nonparametric projection approach in this setting, with particular emphasis on the recovery of an interaction potential. We consider \(N\) particles evolving on \(\mathbb R\) according to
\[
X_t^{i,N}
=
X_0^{i,N}
+\int_0^t b(X_s^{i,N},\mu_s^N)\,ds
+\sigma B_t^{i,H},
\qquad i=1,\ldots,N,
\]
where $\mu_t^N=\frac1N\sum_{j=1}^N\delta_{X_t^{j,N}},$
and \((B^{i,H})_{i=1}^N\) are independent fractional Brownian motions with common Hurst parameter \(H\in[1/2,1)\), independent of the i.i.d. initial conditions. Although in the following we formulate our results for $H\in(1/2,1)$, the general
estimation framework and the consistency results for the interaction
potential also extend to the Brownian case $H=1/2$; see
Remark~\ref{rem:brownian-case}. We assume continuous observation of all particle trajectories over a finite time interval \([0,T]\). Under suitable regularity assumptions on the measure-dependent drift \(b:\mathbb R\times\mathcal P_2(\mathbb R)\to\mathbb R\), the associated mean-field limit is described by
\begin{align}
    \bar{X}_t = \bar{X}_0 + \int_0^t b(\bar{X}_s,\bar{\mu}_s)\, ds + \sigma\, dB_t^H,\label{describ::mean field process}
\end{align}
where \(\bar{\mu}_t = \mathcal{L}(\bar{X}_t)\)  and the initial condition satisfies \(\mathcal{L}(\bar{X}_0)=\rho_0\).

Our first objective is to estimate the general drift function \(b\) from the interacting trajectories. We construct a finite-dimensional projection estimator over a prescribed family of basis functions and establish an oracle-type risk bound in the empirical norm induced by the particle system. The bound separates the approximation error from the stochastic error and makes explicit the role of the empirical Gram matrix. In particular, controlling the smallest eigenvalue of this random matrix is essential: a nearly singular empirical Gram matrix can amplify stochastic fluctuations and invalidate the usual projection argument.

The concentration of the empirical Gram matrix is one of the main technical difficulties in the fractional setting. In the Brownian case, change-of-measure arguments can be used to relate an interacting system to an independent-particle model and then apply classical matrix concentration inequalities. Such an approach is not directly available for fractional Brownian motion, whose increments are neither independent nor Markovian. We therefore develop a matrix concentration inequality based on Malliavin calculus. Its proof requires quantitative propagation-of-chaos estimates not only for the particle trajectories and their empirical measures, but also for the corresponding Malliavin derivatives. These estimates allow us to compare the random empirical Gram matrix with its deterministic mean-field counterpart and to control the stochastic terms in the projection estimator.

We then turn to the more specific, and statistically more delicate, problem of estimating an interaction potential. We assume that the drift has the convolution form
\[
b(x,\mu)=(\varphi\star\mu)(x)
=\int_{\mathbb R}\varphi(x-y)\,\mu(dy),
\]
and seek to recover \(\varphi\) in \(L^2(\mathbb T)\), under periodicity and Sobolev regularity assumptions. In this setting, the mean-field norm naturally associated with the observations becomes
\[
\|f\|_\star^2
=
\frac1T\int_0^T\int_{\mathbb R}
(f\star\bar\mu_t)^2(x)\,\bar\mu_t(dx)\,dt.
\]
The statistical difficulty is that this norm measures \(f\) only after convolution with the evolving law. In Fourier coordinates, the convolution structure permits an explicit representation of the corresponding Gram matrix. Its smallest eigenvalue is controlled by the time-averaged Fourier coefficients of the mean-field distribution. More precisely, define
\[
\lambda_{\min}(D,T)
:=
\min_{|k|\leq D}
\frac1T\int_0^T
\big|\widehat{\bar\mu}_t(k)\big|^2\,dt.
\]
The smallest eigenvalue of the limiting Gram matrix is comparable to this quantity, up to constants depending on the initial density. Thus, controlling the conditioning of the inverse problem amounts to controlling the Fourier coefficients of the evolving mean-field distribution over the observation interval.

This leads to the main idea of our \(L^2\)-analysis. Rather than trying to control these Fourier coefficients uniformly over a fixed time interval, we exploit their stability for short times. More precisely, we show that the Fourier transform of the mean-field distribution remains close to that of the initial law on a time interval whose length depends on the largest frequency retained in the projection space. By choosing the observation horizon \(T=T(D)\) to shrink with the projection dimension \(D\), we prevent the Gram matrix from becoming too degenerate. Under our assumptions on the initial distribution, for \(T\leq\gamma(D)\) we obtain
\[
\frac14\big|\widehat{\rho}_0(D)\big|^2
\leq
\lambda_{\min}(D,T)
\leq
4\big|\widehat{\rho}_0(D)\big|^2.
\]
Together with the comparison between \(\lambda_{\min}(D,T)\) and the smallest eigenvalue of the Gram matrix, this gives an explicit control of its inverse in terms of the Fourier coefficients of the initial distribution. The resulting stability estimate is the key step that allows us to recover the interaction potential in the usual \(L^2\)-norm, rather than only in the weaker convolution-induced norm.

The role of the initial distribution is particularly transparent in our examples. When its Fourier coefficients decay polynomially, as in Example \ref{exampel:initial distribution polynomial decay} below, the inverse Gram matrix grows only polynomially with the projection dimension. Balancing approximation and stochastic errors then yields polynomial convergence rates for the interaction potential in \(L^2(\mathbb T)\). By contrast, for a Gaussian initial distribution the Fourier coefficients decay exponentially fast, and the inverse Gram matrix grows correspondingly fast. In this case our analysis yields a logarithmic convergence rate. Hence polynomial rates are not automatic: they depend on the Fourier behaviour of the initial law. The relevant requirement is that the initial distribution retains enough information at the frequencies needed to identify the interaction potential.

The short-time strategy is closely related in spirit to the approach in \cite{NicklPavliotisRay2025}, where the initial condition is also used to obtain stability of the inverse problem before the mean-field dynamics have had time to smooth out its Fourier modes. The statistical settings, however, are different. Their observations consist of noisy space-time measurements of the mean-field density, and their approach is Bayesian. Here we observe the particle trajectories themselves, which are dependent at finite \(N\), and estimate the interaction potential through a projection procedure for the underlying stochastic system. The fractional noise adds a further layer of difficulty to both the concentration analysis and the construction of an estimator that can be computed from the observed paths.

Indeed, the projection estimator obtained directly from the least-squares contrast involves a Skorohod integral with respect to the fractional Brownian motion. This is a useful theoretical object, but it is not directly computable from the observed particle trajectories. We therefore introduce a second estimator that replaces the Malliavin derivative appearing in the Skorohod correction by a first-order approximation. The justification relies on the fact that the observation horizon shrinks with the projection dimension: over this short time interval, the exponential factor in the expression for the Malliavin derivative can be approximated by its value on the diagonal. We quantify the resulting approximation error and show that, with a suitable choice of the time horizon, the computable estimator inherits the \(L^2\)-consistency of the theoretical one.

To summarize, our contributions are threefold. First, we develop a projection estimation framework for general measure-dependent drifts in fractional interacting particle systems and establish an oracle-type risk bound. Second, we obtain \(L^2\)-consistency and convergence rates for a periodic interaction potential by exploiting the short-time stability of the Fourier coefficients of the mean-field distribution. Our results make explicit how these rates depend on the initial law, and show that polynomial Fourier decay can lead to polynomial rates, in contrast with the logarithmic rate obtained for Gaussian initial distributions. Third, we construct a computable estimator by approximating the Malliavin derivative in the Skorohod correction and prove that its distance from the theoretical estimator vanishes asymptotically. The arguments rely on a combination of Malliavin calculus, matrix concentration and quantitative propagation of chaos, and are developed in detail in the technical sections of the paper.

The paper is organized as follows. Section \ref{section::Estimating a measure-dependent drift function} introduces the general projection framework and establishes the risk bound for a measure-dependent drift. Section \ref{section:: interaction potential} specializes to convolution-type interactions and derives the \(L^2\)-consistency results and convergence rates, including the construction and analysis of the computable estimator. Section \ref{s: periodicity} discusses the role of periodicity and a possible extension to non-periodic interaction potentials. Section \ref{s: technical} collects the technical background, while Sections \ref{section::proof of main results}--\ref{s: proof technical} contain the proofs of the main results and the auxiliary technical statements.

\subsection{Notation}
For a matrix $A=(a_{k\ell})_{1\leq k,\ell \leq D}\in \mathbb{R}^{D\times D}$ the operator norm is defined as
$\|A\|_{op} := \sup_{x\in \mathbb{R}^D,\|x\|\leq 1} \|Ax\|,$ and its Frobenius norm by $\|A\|_F := \sqrt{\sum_{l,\ell =1}^D |a_{k \ell}|^2}$.
We consider $2\pi$-periodic functions on $\mathbb{R}$ and identify them with functions on the torus $\mathbb{T}:=\mathbb{R}/2\pi\mathbb{Z}$. For $k\in\mathbb{Z}$, let $e_k(x):=\frac{1}{\sqrt{2\pi}}e^{ikx}$, $x\in\mathbb{R}$. The family $\{e_k\}_{k\in\mathbb{Z}}$ forms an orthonormal basis of $L^2(\mathbb{T})$. For a $2\pi$-periodic function $f:\mathbb{R}\to\mathbb{R}$, we denote its Fourier coefficients by $\widehat f(k):=\langle f,e_k\rangle_{L^2(\mathbb{T})}$. The space $L^2(\mathbb{T})$ is equipped with the norm $\|f\|_{L^2(\mathbb{T})}:=\left(\int_{-\pi}^{\pi}|f(x)|^2\,dx\right)^{1/2}$. For $s\geq 0$, the Sobolev space $H^s(\mathbb{T})$ consists of the $2\pi$-periodic functions in $L^2(\mathbb{T})$ with finite norm
$\|f\|_{H^s(\mathbb{T})}:=\left(\sum_{k\in\mathbb{Z}}(1+|k|^2)^s|\widehat f(k)|^2\right)^{1/2}$. For a probability measure $\nu\in\mathcal{P}(\mathbb{R})$, we define its Fourier transform by $\widehat{\nu}(z):=\int_{\mathbb{R}}e^{-izx}\,\nu(dx)$, $z\in\mathbb{R}$.

\section{Estimating a measure-dependent drift function}\label{section::Estimating a measure-dependent drift function}

\subsection{Model and assumptions}
As mentioned in the introduction, we consider the following \emph{interacting particle system}:
\begin{align}
    X_t^{i,N}
=
X_0^{i,N}
+
\int_0^t b(X_s^{i,N},\mu_s^N)\,ds
+
\sigma B_t^{i,H},
\qquad
\mathcal{L}(X_0^{1,N},\dots,X_0^{N,N})
=
\rho_0^{\otimes N},\label{N IPS}
\end{align}
where $b:\mathbb{R}\times\mathcal{P}_2(\mathbb{R})\to\mathbb{R}$ is the drift function,
$\{B^{i,H}\}_{i=1}^N$ are independent fractional Brownian motions with Hurst parameter $H \ge \frac12$, and $\mu_t^N:=\frac1N\sum_{i=1}^N\delta_{X_t^{i,N}}
\in\mathcal{P}_2(\mathbb{R})$
is the empirical measure. Here $\mathcal{P}_q(\mathbb{R})$, $q\in\mathbb{N}$, denotes the space of Borel probability measures on $\mathbb{R}$ with finite $q$-th moment, equipped with the Wasserstein distance
\[
W_q(\mu,\nu)
:= \left(
\inf_{\pi\in\Pi(\mu,\nu)}
\int_{\mathbb{R}^2}|x-y|^q\,d\pi(x,y)\right)^{1/q}
=
\inf_{\substack{X\sim\mu\\Y\sim\nu}}
\mathbb{E}\!\left[|X-Y|^q\right]^{1/q},
\]
where $\Pi(\mu,\nu)$ denotes the set of all couplings between $\mu$ and $\nu$.
Letting the number of particles tend to infinity $(N \to \infty)$, the dynamics of a single particle can be described by the McKean--Vlasov diffusion process as in Equation \eqref{describ::mean field process}.
 This phenomenon is commonly referred to as the \emph{propagation of chaos} and further discussed in Section \ref{sec::poc}. The existence and well-posedness of this process were established in \cite[Theorem~3.1]{Fan2022Distribution} and typically require
\begin{align}   
|b(x,\mu)-b(y,\nu)|
\leq L\bigl(|x-y|+W_2(\mu,\nu)\bigr),\quad \forall x,y\in \R, \forall \mu,\nu\in \mathcal{P}_2(\R). \label{standard condition for well posedness}
\end{align}
We will need the following definition to characterize our measure-dependent drift function. The details on the differential calculus on the space of probability measures used in the definition can be found in Section~\ref{section::differential calculus on space of measures}:
\begin{definition}
A bounded and continuous function
$f:\mathbb{R}\times\mathcal{P}_2(\mathbb{R})\to\mathbb{R}$
belongs to $\mathcal{C}_b^1(\mathbb{R}\times\mathcal{P}_2(\mathbb{R}))$
if the following conditions hold:

\begin{enumerate}
    \item For every $\mu\in\mathcal{P}_2(\mathbb{R})$, the map
    $x\mapsto f(x,\mu)$ is continuously differentiable.
    Moreover, the map
    $(x,\mu)\mapsto\partial_x f(x,\mu)$
    is jointly continuous and uniformly bounded.

    \item For every $x\in\mathbb{R}$, the map
    $\mu\mapsto f(x,\mu)$ is continuous with respect to the
    $W_2$-topology and Lions differentiable at every
    $\mu\in\mathcal{P}_2(\mathbb{R})$.

    \item There exists a jointly continuous version of the Lions
    derivative
    $(x,\mu,v)\mapsto\partial_\mu f(x,\mu)(v)$,
    which is uniformly bounded.
\end{enumerate}
The norm on
$\mathcal{C}_b^1(\mathbb{R}\times\mathcal{P}_2(\mathbb{R}))$
is defined by
$\|f\|_{\mathcal{C}_b^1}
:=\|f\|_\infty+\|\partial_x f\|_\infty
+\|\partial_\mu f\|_\infty,$
where
$$\|\partial_\mu f\|_\infty
:=\sup_{(x,\mu,v)\in
\mathbb{R}\times\mathcal{P}_2(\mathbb{R})\times\mathbb{R}}
|\partial_\mu f(x,\mu)(v)|.$$
\end{definition}
Let us now list the assumptions we will rely on throughout this chapter:
\begin{assumption}\label{assumption :: regularity drift}
    The drift function b is of class $\mathcal{C}_b^1(\R \times \mathcal{P}_2(\R))$. 
\end{assumption}
\begin{assumption}\label{ass::L-cont partial_x b}
The spatial derivative of the drift function is Lipschitz continuous in both variables, i.e. there exists a constant $L(\partial_xb)>0$ such that,
\[
\left|\partial_x b(x,\mu)-\partial_x b(y,\nu)\right|
    \leq L({\partial_xb})(|x-y| + W_1(\mu,\nu)).
\]
\end{assumption}
\begin{assumption}\label{sub gaussianity assumption}
We assume that $\rho_0\in\mathcal{P}_2(\R)$ is sub-Gaussian, i.e.,
for every $\beta>0$,
\[
\mathbb E\left[
e^{\beta(X_0-\mathbb E X_0)}
\right]
\leq e^{\lambda^2\beta^2/2},\quad X_0 \sim \rho_0,
\]
for some fixed parameter $\lambda > 0$.
\end{assumption}
\begin{remark}\label{remark:: resulting L-cont of drift b}
Assumption~\ref{assumption :: regularity drift} implies the following
Lipschitz estimate:
\[
|b(x,\mu)-b(y,\nu)|
\leq L_b\bigl(|x-y|+W_1(\mu,\nu)\bigr),
\]
where
$L_b:=
\|\partial_x b\|_\infty
\vee
\|\partial_\mu b\|_\infty$.
Since $W_1\leq W_2$, this is stronger than the regularity
condition actually needed for existence and well-posedness as in
\eqref{standard condition for well posedness}.
In Section~\ref{sec::poc}, the stronger $W_1$-regularity,
together with the sub-Gaussianity from
Assumption~\ref{sub gaussianity assumption}, will be important
for obtaining faster convergence rates in $N$ for the quantitative
propagation of chaos (see Theorem~\ref{Propagation of chaos particles}). Moreover, the uniform bound on the Lions
derivative $\partial_\mu b$, together with
Assumption~\ref{ass::L-cont partial_x b}, will be needed to
obtain the same improved convergence rates for the propagation
of chaos of the Malliavin derivatives (see Theorem~\ref{thm::poc Malliavin derivatives}).
\end{remark}

\subsection{Construction of a projection estimator}
We assume the drift function $b \in \mathcal{C}^1_b(\R\times \mathcal{P}_2(\R))$ to be an element of an infinite dimensional Hilbert space $(\mathcal{S},\langle\cdot,\cdot\rangle_{\mathcal{S}})$ such that we can represent
\begin{align}    b(x,\mu)\,=\,\sum_{k=1}^{\infty}\,\theta_k\,\psi_k(x,\mu),
\end{align}
in $\mathcal{S}$ with respect to $\|\cdot\|^2_{\mathcal{S}} = \langle\cdot,\cdot\rangle_{\mathcal{S}}$. As the basis $\{\psi_1,\psi_2,\dots\}\subset \mathcal{S}$ is not further specified we will refer to it as \textit{pseudo} basis and use it essentially for statistical analysis.
\begin{assumption}\label{ass::basis functions}
    The basis functions $\{\psi_1,\dots,\psi_D\} \subset \mathcal{C}^1_b(\R\times \mathcal{P}_2(\R))$ with dimension $D\in \N$. Furthermore we assume that  for each
    $k\in\{1,\dots,D\}$, the partial derivative
    $\partial_x \psi_k : \R \times \mathcal{P}_2(\R) \to \R$
    is Lipschitz continuous in both arguments. More precisely, there exists a
    constant $L_k>0$ such that
    \[
        \left|\partial_x \psi_k(x,\mu)-\partial_x \psi_k(y,\nu)\right|
        \leq L_k\left(|x-y|+W_1(\mu,\nu)\right),
        \qquad
        \forall x,y\in\R,\quad\forall \mu,\nu\in\mathcal{P}_2(\R).
    \]
\end{assumption}
\begin{remark}
Unlike Euclidean spaces, the Wasserstein space \(\mathcal{P}_2(\mathbb{R})\) does not possess a canonical reference measure. Consequently, there is no natural choice of an \(L^2\)-type function space on \(\mathbb{R}\times\mathcal{P}_2(\mathbb{R})\). This lack of a canonical Hilbert structure will require us to impose later on stronger model assumptions as done in Section~\ref{section:: interaction potential}. For the time being, we postpone this discussion by relying on the
introduced \textit{pseudo-basis}.
\end{remark}
Similar to the approach of \cite{nonparametric_IPS_Podolskij} and \cite{Comte2021}, we define the empirical inner product for functions $\zeta,\psi \in \mathcal{C}^1_b(\R\times\mathcal{P}_2(\R))$ by
\begin{align}\label{empirical inner product}
\langle \zeta,\psi\rangle_{N}
:=
\frac{1}{NT}\sum_{i=1}^{N}\int_{0}^{T}
\zeta(X_t^{i,N},\mu_t^{N})\,\psi(X_t^{i,N},\mu_t^{N})\,dt 
=
\frac{1}{T}\int_{0}^{T}
\Big\langle
\zeta(\cdot,\mu_t^{N})\psi(\cdot,\mu_t^{N}),
\mu_t^{N}
\Big\rangle dt ,
\end{align}
with its mean-field counterpart given by
\begin{align}\label{mean field inner product}
\langle \zeta,\psi\rangle_{\bar\mu}
:=
\frac{1}{T}\int_{0}^{T}\int_{\mathbb{R}}
\zeta(x,\bar\mu_t)\psi(x,\bar\mu_t)\,
\bar\mu_t(dx)\,dt 
=
\frac{1}{T}\int_{0}^{T}
\Big\langle
\zeta(\cdot,\bar\mu_t)\psi(\cdot,\bar\mu_t),
\bar\mu_t
\Big\rangle dt ,
\end{align}
where $\bar{\mu}_t$ is the mean-field limit measure as introduced in (\ref{describ::mean field process}).
\begin{remark}
Notice that $\langle \zeta,\psi\rangle_{\bar\mu}
=
\frac{1}{T}\int_0^T
\mathbb{E}\!\left[
\zeta(\bar{X}_t,\mathcal{L}(\bar{X}_t))
\psi(\bar{X}_t,\mathcal{L}(\bar{X}_t))
\right]dt.$
Hence, the convergence $\langle \zeta,\psi\rangle_{N}
\to
\langle \zeta,\psi\rangle_{\bar\mu},$ for $ N\to\infty,$
resembles a classical law of large numbers. The key difference is that, for finite \(N\), the marginal law of a particle does not coincide with the limiting McKean--Vlasov law. Consequently, $\mathbb{E}\!\left[\langle \zeta,\psi\rangle_{N}\right]
\neq
\langle \zeta,\psi\rangle_{\bar\mu},$
in general. However, this discrepancy vanishes as \(N\to\infty\) as a consequence of the propagation of chaos phenomenon discussed in Section~\ref{sec::poc}.
\end{remark}
The idea behind the projection estimator is to minimize the empirical contrast function
\begin{align*}
\gamma_N(f)
:=
\frac{1}{NT}
\sum_{i=1}^{N}
\left(
\int_{0}^{T}
f^2(X_t^{i,N},\mu_t^N)\,dt
-
2\int_{0}^{T}
f(X_t^{i,N},\mu_t^N)\,\delta X_t^{i,N}
\right)
\end{align*}
over finite dimensional function spaces. Here
\begin{align*}
    \int_{0}^{T}
f(X_t^{i,N},\mu_t^N)\,\delta X_t^{i,N} := \int_{0}^{T}
f(X_t^{i,N},\mu_t^N)b(X_t^{i,N},\mu_t^N) dt \,+\,\sigma\int_0^T f(X_t^{i,N},\mu_t^N)\delta B^{i,H}_t,
\end{align*}
with the latter integral being the so-called \textit{Skorohod} integral, presented in Section~\ref{prelim::malliavin calculus}. This choice is classical in the context of statistical inference for fractional SDEs (see e.g. \cite{AMORINO2026104857} for a discussion).
Moreover, with $\alpha_H = H (2H-1)$ we have by \cite[Proposition~5.2.3]{Nualart2006},
\begin{align}
    \int_0^T f(X^{i,N}_t,\mu_t^N) \delta B^{i,H}_t\,=\, \int_0^T f(X^{i,N}_t,\mu_t^N) \circ dB^{i,H}_t-\alpha_H\int_0^T\int_0^T D^i _s f(X^{i,N}_t,\mu_t^N) |t-s|^{2H-2}dsdt, \label{identitiy skorohod malliavin}
\end{align}
where $\circ\,dB_t^{i,H}$ denotes the Stratonovich integral and
$D_s^i f(X_t^{i,N},\mu_t^N)$ denotes the Malliavin derivative.
For further details, we refer the reader to
Section~\ref{prelim::malliavin calculus} for the Malliavin derivative itself
and to Section~\ref{section::differential calculus on space of measures}
for the additional considerations arising from the measure dependence
of the function.
The resulting estimator is defined by
\begin{align*}
 \hat{b}_N^{(D)}
:=
\arg\min_{f\in \mathcal S^{D}}
\gamma_N(f),
\qquad
\mathcal S^{D}
:=
\mathrm{span}\{\psi_1,\dots,\psi_D\}.
\end{align*}
Due to the Hilbert space structure, the minimizer admits the explicit representation
\begin{align*}
 \hat{b}_N^{(D)} 
= \sum_{k=1}^D \hat{\theta}_N(k)\,\psi_k,\quad\hat{\theta}_N :=
\Psi^{-1}_N (D) Z_N,
\end{align*}
where the Gram matrix \(\Psi_N(D)\in\mathbb{K}^{D\times D},\,\mathbb{K}\in \{\R,\mathbb{C}\}\) is defined as
\begin{align}
\bigl(\Psi_N(D)\bigr)_{k\ell}
:=
\langle \psi_k^{},\psi_\ell^{}\rangle_{N},
\qquad 1\leq k,\ell\leq D,
\end{align}
and the vector \(Z_N\in\mathbb{K}^{D}\) by
\begin{align}
    (Z_N)_k
=
\frac{1}{NT}
\sum_{i=1}^{N}
\int_{0}^{T}
\psi_k^{}(X_t^{i,N},\mu_t^N)\,\delta X_t^{i,N},
\qquad 1\leq k\leq D. \label{def::Z N k}
\end{align}

\begin{remark}
    Notice that the contrast function can be written as
    \begin{align*}
        \gamma_N(f) = \|f - b\|^2_{N}\,-\|b\|^2_N\,+\,\frac{\sigma}{TN} \delta^N(f),
    \end{align*}
    whereby $\delta^N(f):= \sum_{i=1}^N \int_0^T f(X^i_t,\mu_t^N) \delta B^{H,i}_t$
    is a Skorohod integral with mean zero and variance of $\mathcal{O}(N)$, which has been rigorously shown in \cite{AMORINO2026104857}. Hence,
    \[\operatorname{Var}\left(\frac{\sigma}{TN} \delta^N(f)\right) = \frac{\sigma^2}{T^2 N^2}\mathcal{O}(N) =\mathcal{O}(N^{-1}) \to 0,\,N\to \infty.\]
    The estimator therefore minimizes the empirical norm under the influence of noise, which asymptotically - by the increasing number of particles - vanishes. 
\end{remark}
\subsection{Regularized estimator}
The core challenge in the present work is to choose the projection dimension $D$ in accordance with the number of particles $N$. Unlike in \cite{AMORINO2026104857} we assume an infinite dimensional model, which implies that we can at best minimize the empirical distance to the true drift function $b$ on a finite dimensional function space $\mathcal{S}^D$, which leads to a common obstruction in nonparametric statistics: the \textit{bias-variance tradeoff}. More precisely, defining 
\[\Pi^{(D)}_N b := \arg\min_{f\in\mathcal{S}^D} \|b-f\|^2_N,\]
we may decompose the error of our estimator as follows:
\[b-\hat{b}_N^{(D)} =  \underbrace{b - \Pi^{(D)}_N b}_{\text{bias}} \,+\,\underbrace{\Pi^{(D)}_N b - \hat{b}_N^{(D)}}_{\text{variance}}. \]
Recalling that $(Z_N)_k$ is defined in \eqref{def::Z N k} and 
\[(Z_N)_k = \langle \psi_k,b\rangle_N + \frac{\sigma}{TN} \delta^N(\psi_k)=:  \langle \psi_k,b\rangle_N + \sigma E_k,\]
we can write the variance term explicitly:
\[\hat{b}_N^{(D)}-\Pi^{(D)}_N b  = \sigma\,\Psi^{-1}_N(D) E.\]
For the error bound this yields, as the vector $E$ of Skorohod integrals is centered,
\begin{align}
    \E{\|b-\hat{b}_N^{(D)}\|_N ^2}\,\leq\,2\,\E{\inf_{f\in \mathcal{S}^D}\|b-f\|^2_N}\,+\,2\,\sigma^2\,\E{E^T\Psi^{-1}_N (D) E}.
\end{align} 
As the dimension \(D\) increases, one might encounter strong degeneracy - rapid decay of the smallest eigenvalue - of the empirical Gram matrix \(\Psi_N(D)\), which unavoidably leads to the amplification of the stochastic errors from the initial particle trajectory observations (those errors are precisely the ones defining the vector $E$).
 As the empirical Gram matrix \(\Psi_N(D)\) is itself a random object, obtaining a deterministic lower bound on the smallest eigenvalue
$\lambda_{\min}\bigl(\Psi_N(D)\bigr)$
with growing dimension $D$ is not feasible in general or requires a very restrictive structure of the underlying basis (see for example \cite{Comte2025Nonparametric}).
To resolve this issue in the infinite dimensional setting, we introduce the set
\begin{align}
\Lambda_N(D) := \left\{\omega \in \Omega:\, L^2(D)\|\Psi^{-1}_N(D)\|_{op}^2 (\omega)\leq\,4C^{-2}_{\eta,T} \frac{N}{\log(N)}\right\} \label{def::Lambda N D}
\end{align}
with constants explicitly given by
\begin{align}
    C_T := \exp(2(T\|\partial_xb\|_{\infty}+\|\partial_\mu b\|_\infty)),\quad C^2_{\eta,T} = 32\, C^2_T\left((\lambda^2 + 2\sigma^2 T^{2H}\right)\lor 1) \eta, \label{def::C eta T}
\end{align}
with $\eta \geq 4$ , $\sigma$ the diffusion parameter, $\lambda$ being the exponential parameter from Assumption \ref{sub gaussianity assumption},
 and 
\begin{align}
    L(D)
    :=
    2\, \sqrt{\left(\sum_{k=1}^D \|\psi_k\|_\infty^2\right)
    \left(
    \sum_{k=1}^D
    \left(
    \|\partial_x\psi_k\|_\infty
    +
    \|\partial_\mu\psi_k\|_\infty
    \right)^2
    \right)}.\label{def::L(D)^2}
\end{align}
This allows us to define the regularized estimator,
\begin{align}   
\widetilde{b}^{(D)}_N\,:=\,\hat{b}_N^{(D)}\,\mathbb{1}_{\Lambda_N(D)}.\label{def::regularized estimator}
\end{align}
The set $\Lambda(D) \subset \Omega$ can be seen here as a \textit{stability set}, giving us control on the amplification of the stochastic error within the variance term. The specific choice will become clear in Proposition \ref{prop::concentration empirical Gram matrix}.

\subsection{Main results}
We introduce the set
\begin{align}
    \Omega_N(D)
:=
\left\{
\omega\in\Omega:
\left|
\frac{\|f\|_{N}}
{\|f\|_{\bar\mu}}(\omega)
-1
\right|
\leq \frac12,
\quad
\forall f\in\mathcal S^{D}
\right\},
\end{align}
on which empirical and mean-field-norm induced by the respective inner products defined in (\ref{empirical inner product}) and (\ref{mean field inner product}), $\|f\|^2_N = \langle f,f\rangle_N,\,\|f\|^2_{\bar{\mu}} = \langle f,f\rangle_{\bar{\mu}},$
are uniformly equivalent for all functions $f \in \mathcal{S}^D$. 
Note that, unlike $\Lambda_N(D)$ we do not observe $\Omega_N(D)$ from our data as the mean-field-norm of a function is a theoretical limit rather than a given quantity. 
Defining the mean-field \emph{Gram} matrix
\begin{align}
    \Psi = \Psi(D)
    :=
    \bigl(
    \langle \psi_k,\psi_\ell \rangle_{\bar{\mu}}
    \bigr)_{1\le k,\ell\le D},\label{def:: mean field Gram matrix}
\end{align}
we can express the squared empirical and mean-field norms for
\(f\in \mathcal{S}^D\) with expansion $f=\sum_{k=1}^D \theta(f)_k\,\psi_k,$
by
\begin{align*}
    \|f\|_N^2
        = \theta(f)^\top \Psi_N \theta(f), \quad
    \|f\|_{\bar{\mu}}^2
        = \theta(f)^\top \Psi \theta(f),
\end{align*}
and we can characterize $\Omega_N(D)$ equivalently by
\begin{align}
\Omega_N
=
\left\{
\left\|
\Psi^{-1/2}
\Psi_N
\Psi^{-1/2}
-
I_D
\right\|_{\mathrm{op}}
\leq \frac12
\right\}. \label{describtion: Omega_N(D) 2}
\end{align}
To see the equivalence of the representation of $\Omega_N(D)$: for $\omega\in\Omega_N(D)$, we have by (\ref{describtion: Omega_N(D) 2}),
\[
\frac12 I_D
\preceq
\Psi^{-1/2}\Psi_N(\omega)\Psi^{-1/2}
\preceq
\frac32 I_D,
\]
which is equivalent to 
$
\frac12\|f\|_{\bar{\mu}}^2
\le
\|f\|_N^2
\le
\frac32\|f\|_{\bar{\mu}}^2,
$
which can be also seen in \cite[Section~6]{comte2020nonparametric}.
As an immediate consequence we have, again for $\omega \in \Omega_N(D)$, 
\begin{align}
    \|\Psi_N(D)^{-1}\|_{op}(\omega) \leq 2 \|{\Psi}(D)^{-1}\|_{op}, \label{bound operator norm empirical mean field}
\end{align}
which is deterministic and only depends on the choice of the dimension $D$.
Our aim is to present a consistency result in the empirical norm of the regularized estimator $\tilde {b}_N^{(D)}$. 
In order to introduce this consistency result we need the following assumption to hold true:
\begin{assumption}\label{ass::growth D Gram matrix} For $\eta \geq 4$,   
    $L^2(D) \|\Psi^{-1}(D)\|^2_{op} \leq C^{-2}_{\eta,T}N/\log(N)$.
\end{assumption}
Our main statistical results will rely on the following concentration inequality for the empirical Gram matrix.
\begin{proposition}\label{prop::concentration empirical Gram matrix}
Under Assumptions \ref{assumption :: regularity drift}--\ref{ass::basis functions} and for $N\geq \exp(4C_2)$ the following hold:
\begin{enumerate}
    \item $\mathbb{P}\left(
    \left\|\Psi^{-1/2}\Psi_N\Psi^{-1/2}-I_D\right\|_{\mathrm{op}}
    >\frac{1}{2}
    \right)
    \leq
    \exp\left(
    -\frac{C_{\eta,T}^{-2}N}
    {L^2(D)\left\|\Psi(D)^{-1}\right\|_{\mathrm{op}}^2}
    \right)$.
    \item Under the additional Assumption \ref{ass::growth D Gram matrix},
    \[
    \mathbb{P}\bigl(\Lambda_N(D)^c\bigr)
    \leq
    \mathbb{P}\bigl(\Omega_N(D)^c\bigr)
    \leq N^{-\eta}.
    \]
\end{enumerate}
Here $C_2 = C_q, q=2$ is the moment dependent constant mentioned in Theorem~\ref{Propagation of chaos particles}.
\end{proposition}
\begin{remark}
    This result is very similar to the one in \cite[Proposition~3.1]{nonparametric_IPS_Podolskij}, with the difference that instead of $L^2(D)$ the authors obtain a term of the type
    $\tilde{L} (D) = \sum_{k=1}^D \|\psi_k\|^2_{\infty},$
    which grows much slower in $D$, typically linearly, while in our case it is likely polynomial as in the example considered in Proposition~\ref{prop::bounds L(D),R(D)}. This difference is due to the fundamentally different proof strategy used: Their proof relies on a change of measure argument introduced in \cite[Theorem~18]{DellaMaestraHoffmann2022}, meaning that by 'switching' the underlying probability measure, they could consider the i.i.d. case and use classical matrix concentration inequality as in \cite[Corollary~6.1]{PaulinMackeyTropp2016}. Our proof, presented in Section~\ref{proof::prop concentration empirical Gram matrix}, is based on Malliavin calculus and therefore conceptually closer to the concentration results of \cite[Theorem~2.5]{Varvenne2019}. The price to pay is the heavier constant $L^2(D)$ instead of $\Tilde{L}(D)$ which depends on additional uniform bounds of the derivatives of the basis functions ($\partial_x \psi_k,\partial_{\mu} \psi_k$). The Malliavin based argument has the advantage that it works $\forall H\in(0,1)$ whereas the previously used change of measure argument cannot be directly extended to our context due to the presence of fractional operators (see for example \cite{NualartOuknine2002}). 
\end{remark}

Having sufficiently fast decay of the probability complementary set $\P(\Omega_N^c)$ - the set where empirical and mean field norm are not uniformly equivalent - we are now in the position to formulate the consistency result. Let us therefore introduce the following quantities
\begin{align}
    R(D)
    :=
    2\sqrt{\left(\sum_{k=1}^D \|\partial_x\psi_k\|_\infty^2\right)
    \left(
    \sum_{k=1}^D
    \left(
    \|\partial_x\psi_k\|_\infty
    +
    \|\partial_\mu\psi_k\|_\infty
    +
    L_k
    \right)^2
    \right)},\; \rho(D) := \frac{R(D)}{L(D)},\label{def::R(D)^2}
\end{align}
where $L_k$ comes from Assumptions~\ref{ass::basis functions} and $L(D)$ is as defined in \eqref{def::L(D)^2}.
\begin{theorem} \label{consitency regularized estimator} Under Assumptions~\ref{assumption :: regularity drift}-\ref{ass::growth D Gram matrix} we have the following bound:
    \[\E{\left\|\widetilde{b}^{(D)}_N - b\right\|^2_N}\,\lesssim\,\E{\inf_{f\in \mathcal{S}_D} \|f-b\|^2_N}\,+\, \frac{\operatorname{trace}\left(\Psi(D)^{-1}\Psi_\sigma\right)}{NT^2}
 +\sigma^2\sqrt D\,\frac{T^{2H} + T^{4H}\rho(D)}{NT^{2}},\]
    whereby $ \left(\Psi_{\sigma}\right)_{k\ell} = \sigma^2\E{\left(\int_0^T \psi_k(\Bar{X}_t,\Bar{\mu}_t)\delta B^H_t \int_0^T \psi_\ell(\Bar{X}_t,\Bar{\mu}_t)\delta B^H_t\right)}.$
\end{theorem}
To further understand the variance term, we present the following upper bound:
\begin{proposition}\label{prop::upper bound variance term} Under the same assumptions as of Theorem~\ref{consitency regularized estimator},
we have
\[
\operatorname{trace}\!\left(\Psi(D)^{-1}\Psi_\sigma\right)
\lesssim
\sigma^2 D\left(
T^{2H}
+
T^{4H}\|\Psi(D)^{-1}\|_{\operatorname{op}}
\sum_{k=1}^D \|\partial_x\psi_k\|_\infty^2
\right).
\]
\end{proposition}
\begin{remark}
    Note that, for $H=1/2$, It\^o's isometry yields $ \Psi_{\sigma}=\sigma^2 T\,\Psi(D),$
    and hence
    \[
    \frac{1}{NT^2}\operatorname{trace}\!\left(
    \Psi(D)^{-1}\Psi_\sigma
    \right)
    =\sigma^2\frac{D}{NT}.
    \]
    
    In the small-time regime $T\to 0$ it is important to observe that, for $H>\frac{1}{2}$,
    \[
    \sigma^2
    \frac{D}{NT^{2-2H}}
     + \sigma^2
    \frac{T^{4H-2}D\|\Psi(D)^{-1}\|_{\operatorname{op}}
    \sum_{k=1}^D\|\partial_x\psi_k\|_\infty^2}{N}=
    \sigma^2\frac{D}{NT^{2-2H}}+o(1),
    \]
    which will play an important role in Section~\ref{section:: interaction potential}.  
\end{remark}
Combining Proposition~\ref{prop::upper bound variance term} with
Theorem~\ref{consitency regularized estimator} while assuming $\sum_{k=1}^D \|\partial_x\psi_k\|_\infty^2
\lesssim D\,L(D),$ which for instance holds true for the case presented in the following section,
we obtain the following simplified bound:
\begin{align*}
    \mathbb{E}\!\left[
    \left\|\widetilde b_N^{(D)}-b\right\|_N^2
    \right]
    \lesssim
    \mathbb{E}\!\left[
    \inf_{f\in\mathcal{S}_D}\|f-b\|_N^2
    \right]
    +
    \sigma^2\,D^2\,N^{-1/2}.
\end{align*}

This inequality provides an oracle-type bound for the estimation of
a general measure-dependent drift: up to the stochastic error, the
regularized estimator performs as well as the best approximation of
$b$ in the chosen space $\mathcal{S}_D$. In particular, provided the
stability conditions remain satisfied, consistency follows whenever
the approximation error vanishes as $D=D_N\to\infty$ and
$D_N=o(N^{1/4})$. In the next section, we exploit the convolution
structure of the drift to quantify the approximation error and the
stability of the Gram matrix explicitly, allowing us to derive
concrete choices of the projection dimension and convergence rates
for the estimation of the interaction potential.

\section{Estimating an interaction potential}\label{section:: interaction potential}

\subsection{Model and assumptions}
A typical representation of a measure-dependent drift function is given through an interaction potential as in   \cite{nonparametric_IPS_Podolskij} or \cite{NicklPavliotisRay2025}:
\[
b(x,\mu)
=
(\varphi \star \mu)(x)
:=
\int_{\mathbb{R}} \varphi(x-y)\,\mu(dy),
\]
where
$
\varphi \in \mathcal{C}_b^1(\mathbb{R})
$ and $\varphi' \in \operatorname{Lip(\R)}$.
\begin{remark}\label{remark::regularity assumptions drif satisfied}
    Notice that the specific choice of measure-dependent drift function satisfies Assumption~\ref{assumption :: regularity drift} and \ref{ass::L-cont partial_x b} as we have in particular $\partial_{\mu} b(x,\mu)(v) = -\varphi (x-v)$ and 
    \[|\partial_x b(y_1,\mu)-\partial_xb(y_2,\nu)| = |\varphi' \star \mu(y_1) - \varphi'\star \nu (y_2)| \leq \|\varphi'\|_{\operatorname{Lip}} (|y_1-y_2| + W_1(\mu,\nu)),\]
    $\forall y_1,y_2 \in \R$ and $\mu,\nu \in \mathcal{P}_1(\R)$.
\end{remark}
The resulting interacting particle system as described in \eqref{N IPS} can then be written as
\begin{align}
    X^{i,N}_t = X_0^{i,N}\,+\,\int_0^t \frac{1}{N}\sum_{k=1}^N \varphi\left(X^{i,N}_s-X^{k,N}_s\right)ds\,+\,\sigma B^{i,H}_t,\quad \mathcal{L}(X^{1,N}_0,\dots,X_0^{N,N}) = \rho_0^{\otimes N},
\end{align}
and the resulting mean field process
    \begin{align}
        \bar{X}_t = \bar{X}_0\,+\,\int_0^t \left(\varphi\,\star\,\bar{\mu}_s\right) ( \bar{X}_s)ds\,+\,\sigma B^{H}_t,\quad \mathcal{L}(\bar{X}_0) = \rho_0.\label{mean field process interacting potential}
    \end{align}

With this structural simplification of the drift function we define the  so called $\star$-norm as introduced in \cite{nonparametric_IPS_Podolskij}:
\begin{align}
    \|f\|^2_{\star}\,:=\,\frac{1}{T}\int_0^T\,\left(f \,\star\,\bar{\mu}_t \right)^2(x)\,\bar{\mu}_t(dx) dt.
\end{align}
\begin{remark}
    The $\star$ norm is simply a special case of the mean-field norm as
    for $b(x,\mu) = f \star\mu (x)$ we have that
    \[\|b\|^2_{\bar{\mu}} = \|(x,\mu) \mapsto f\star \mu (x)\|^2_{\bar{\mu}} = \frac{1}{T}\int_0^T (f\star \bar{\mu})^2(x) d\bar{\mu}(x) dt = \|f\|^2_{\star}.\]
\end{remark}

\begin{assumption}\label{ass:potential periodicity + regularity}
The interaction potential $\varphi$ belongs to $H^s(\mathbb{T}),\;s\geq 1$. Moreover, its Fourier coefficients $\widehat{\varphi}_k = \langle \varphi, e_k\rangle_{L^2(\mathbb{T})}$ satisfy
$
\sum_{k\in\mathbb{Z}} (1+|k|)\,|\widehat{\varphi}_k| =:
C_{\varphi}<\infty.
$
\end{assumption}

\begin{assumption}\label{ass::upper lower bound varphi}
    The derivative $\varphi' = \tfrac{d}{dx}\varphi$ is bounded uniformly from above and below such that
    $m \leq \varphi ' \leq M,$
    for some fixed constants $-\infty <m \leq M < \infty.$
\end{assumption}

\begin{assumption}\label{ass::initial_distribution}
    The initial measure $\rho_0$ on $\mathbb{R}$ is centered and symmetric. Moreover, $\rho_0$ admits a Lebesgue density, which we denote by $\rho_0$ as well, satisfying
    $c_{\rho_0}:=\inf_{x\in[-\pi,\pi]}\rho_0(x)>0.$
    Its Fourier coefficients $a_k:=\widehat{\rho}_0(k)$ satisfy
    $a_k\geq a_{k+1}$ for all $k\in\mathbb{N}$.
    Finally, there exists $c_0>0$ such that
    $C_{\rho_0}:=\sup_{x\in\mathbb{R}}\rho_0(x)e^{c_0x^2}<\infty.$
\end{assumption}

\subsection{Construction of the estimators}

The aim of this section is to adapt the projection estimator introduced in
\eqref{def::regularized estimator} to the specific problem of estimating
the interaction potential $\varphi$ and consequently to derive explicit convergence
rates for the resulting estimators in $L^2(\mathbb{T})$. More precisely,
we seek to recover the Fourier coefficients $\hat{\varphi}_k$, for
$k\in\mathbb{Z}$, as the number of particles $N$ tends to infinity.
As discussed in Section~\ref{section::Estimating a measure-dependent drift function},
the quantity $L(D)^2\|\Psi(D)^{-1}\|_{\mathrm{op}}^2$ plays a central role in establishing the stability of the projection-based estimation approach. 
However, the growth of $$\|\Psi(D)^{-1}\|_{\mathrm{op}} = \lambda_{\min}(\Psi(D))^{-1}$$ has so far been controlled only through Assumption~\ref{ass::growth D Gram matrix}, rather than being explicitly quantified. 
The periodicity of the interaction potential $\varphi$, imposed by Assumption~\ref{ass:potential periodicity + regularity}, will allow us to express the mean-field Gram matrix $\Psi(D,T)$ explicitly in Fourier coordinates. 
This representation will enable us to derive sharp and explicit bounds on its smallest eigenvalue and, consequently, on the operator norm of its inverse.
We retain the explicit dependence on the time horizon $T$, since controlling the smallest eigenvalue of $\Psi(D,T)$ will require us to control the smallest (time-averaged) Fourier coefficient of mean field measure process $t\mapsto\bar{\mu}_t$. In order to do so we will rely on the initial distribution through Assumption~\ref{ass::initial_distribution} as well as on the time stability for the Fourier coefficients. We will therefore need to impose a restriction on the time horizon $[0,T]$ which will become itself a central part of our estimation strategy. \begin{remark}
Notice that, throughout this section, multiplicative constants may depend on $\|\varphi\|_{\infty}$, $\|\varphi'\|_{\infty}$ and $\|\varphi'\|_{\mathrm{Lip}}$. Furthermore, these quantities may also enter the construction of our estimators, again as multiplicative constants. Consequently, as long as these quantities are uniformly bounded over a given function class such as
\[\mathcal{S}(a,b,c) = \left\{ f \in \mathcal{C}^1_b\right(\R): \|f\|_{\infty}\leq a, \|f'\|_{\infty}\leq b, \|f'\|_{\mathrm{Lip}}\leq c\},\]
all the following results hold uniformly over this class, unless additional dependencies on the interaction potential, such as Sobolev regularity, are explicitly stated.
\end{remark}
We start by choosing the corresponding Fourier basis for the projection estimation and set the finite dimensional projection space to be: 
\begin{align*}
   \mathcal{S}^D = \operatorname{span}\left\{e_{-D},\dots , e_{+D}\right\} .
\end{align*}
\begin{proposition}\label{prop::bounds L(D),R(D)} For the specific choice of basis functions $\psi_k (x,\mu) = \left(e_k\,\star\,\mu\right)(x),\,|k|\leq D,$ we have for the quantities $L(D)$ and $R(D)$ defined in \eqref{def::L(D)^2} and \eqref{def::R(D)^2}:
    \begin{align*}
        L^2(D) \asymp D^4,\quad R^2(D) \asymp D^8.
    \end{align*}
    Moreover, we have the explicit bounds $\frac{16}{3\pi^2}D^4
    \leq L^2(D)
    \leq \frac{50}{3\pi^2}D^4$ for $D\geq 2$. 
\end{proposition}
The proof is in Section~\ref{proof::prop::bounds L(D),R(D)}.
The limiting Gram matrix $\Psi(D,T) \in \mathbb{C}^{(2D+1)\times(2D+1)}$ as initially defined in \eqref{def:: mean field Gram matrix} can now be written explicitly as
\begin{align}
    \left(\Psi(D,T)\right)_{k\ell}
    = \left\langle e_k,e_\ell\right\rangle_{\star}
    &= \frac{1}{T}\int_0^T\int_{\mathbb{R}}
    \left(e_k\star\bar{\mu}_t\right)(x)
    \overline{\left(e_\ell\star\bar{\mu}_t\right)(x)}
    \,\bar{\mu}_t(dx) \notag\\
    &= \frac{1}{2\pi T}\int_0^T
    \hat{\mu}_t(k)\,\overline{\hat{\mu}_t(\ell)}\,
    \hat{\mu}_t(\ell-k)\,dt.
    \label{eq::gram matrix fourier}
\end{align}
where $\hat{\mu}_t(k)$ denotes the Fourier transform of the mean-field
measure $\bar{\mu}_t$. In the second equality, we have used the
diagonalizing property of the Fourier basis with respect to the
convolution operator, namely
$e_k \star \bar{\mu}_t = \hat{\mu}_t(k)e_k$.\\[1ex]
To control the smallest eigenvalue, recall that for any
$y\in\mathbb{C}^{2D+1}$ and $f=\sum_{|k|\leq D}y_ke_k\in\mathcal{S}^D$,
we have
\begin{align}
    \|f\|^2_{\star}
    = y^*\Psi(D,T)y
    \geq \lambda_{\min}(\Psi(D,T))\|y\|_2^2,
    \label{connection Gram matrix star norm}
\end{align}
while $\|y\|_2^2= \|f\|^2_{L^2(\mathbb{T})}$.
The next result will help us to connect $\star$ and $L^2(\mathbb{T})$ norm: 
\begin{lemma} \label{lemma::upper lower bound star norm}
    Let $f \in L^2(\mathbb{T}) \cap \mathcal{C}_b(\mathbb{R})$. Under Assumption~\ref{ass::upper lower bound varphi} and Assumption~\ref{ass::initial_distribution} we have for every $T>0$,
    \begin{align*}
       \underline{c}_T \,c_{\rho_0} 
        \left(
        \frac{1}{T}\int_0^T
        \|f\star \bar{\mu}_t\|_{L^2(\mathbb{T})}^2\,dt
        \right)
        \leq
        \|f\|_{\star}^2
        \leq
        \overline{C}_T \,C_{\rho_0}
        \left(
        \frac{1}{T}\int_0^T
        \|f\star \bar{\mu}_t\|_{L^2(\mathbb{T})}^2\,dt
        \right).
    \end{align*}
    The explicit definition of the constants $\underline{c}_T$ and $\overline{C}_T$ are given in \eqref{def::c T for density} and \eqref{def::C T for density}.
\end{lemma}

Notice that $\underline{c}_T$ is monotone decreasing and
$\overline{C}_T$ monotone increasing in $T$. We henceforth restrict
ourselves to $0<T\leq 1$, so that these constants satisfy the
uniform bounds
\[
0<c_{\star}\leq \underline{c}_T\leq 1,
\qquad
\overline{C}_T\leq C_{\star}<\infty,
\]
with $c_{\star} = \underline{c}_{T=1}$ and $C_{\star} = \overline{C}_{T=1}$.
This restriction is made for convenience and will be natural
for the subsequent analysis.
 We proceed by defining the time-averaged quantity:
$$\lambda_{\min}(D,T):=\min_{|k|\leq D} \left(\frac{1}{T}\int_0^T |\hat{\mu}_t(k)|^2 dt\right).$$
For any $f = \sum_{|k|\leq D} \hat{f}_k\,e_k \in \mathcal{S}^D$ we have, again by periodicity of the basis functions:
\begin{align}
   \frac{1}{T}\int_0^T\|f \star \bar{\mu}_t\|^2_{L^2(\mathbb{T})} dt =  \sum_{|k|\leq D} | \hat{f}_k|^2\left(\frac{1}{T}\int_0^T|\hat{\mu}_t (k)|^2 dt\right)  \geq \lambda_{min}(D,T) \|f\|^2_{L^2(\mathbb{T})}. \label{lower bound star norm L^2 T}
\end{align}
Hence, by Lemma~\ref{lemma::upper lower bound star norm}, \eqref{connection Gram matrix star norm} and the bound
$\lambda_{\min}(\Psi(D,T)) \leq (\Psi(D,T))_{kk},\,\forall |k|\leq D$,
we obtain for $T\leq 1$,
\begin{align}
    c_{\star}c_{\rho_0}\lambda_{\min}(D,T)
\leq \lambda_{\min}(\Psi(D,T))
\leq (2\pi)^{-1}\lambda_{\min}(D,T). \label{upper lower bound smalles eigenvalue Gram matrix}
\end{align}
Notice that
$
c_{\rho_0}=\min_{x\in[-\pi,\pi]}\rho_0(x)
\leq \frac{1}{2\pi}.
$
Consequently, the problem reduces to understanding
$\lambda_{\min}(D,T)$.
\begin{remark}
    Controlling $\lambda_{\min}(D,T)$ is far from trivial.
    In particular, unlike the density itself, the Fourier coefficients
    do not admit a direct comparison principle. In the non-parametric
    setting, one must therefore be careful with assuming that the
    coefficients $\hat{\mu}_t(k)$, $|k|\leq D$, remain uniformly bounded
    away from zero for $t\in[0,T]$, particularly when seeking bounds
    that remain explicit as the dimension $D$ grows.
    Indeed, for sub-Gaussian measures, a class to which our setting
    belongs, results on the zeros of the extension of the Fourier transform onto the complex plane $z\mapsto\hat{\mu}_t(z)$ can be used to bound those uniformly away from zero up to an arbitrarily small exception set. However, our problem is different: we need to
    control the Fourier coefficients at fixed integer frequencies as
    the measure evolves in time. Consequently, information about the
    size of the exception set alone does not yield the bounds
    required for the projection-based estimation approach.
\end{remark}

To overcome this difficulty, we exploit the local-in-time stability of the Fourier coefficients:
\begin{proposition}\label{proposition::W 1 Lipschitz + stability Fourier}
    Let $t\in[0,1]$. Then, for all $z\in\mathbb{R}$,
    $
    |\hat{\rho}_0(z)-\hat{\mu}_t(z)|\leq C_\sigma |z|t^H,
    $
    where $C_\sigma>0$ is a constant independent of $t$ and $z$ and is explicitly given in the proof (Section~\ref{proof::proposition::W 1 Lipschitz + stability Fourier}).
\end{proposition}

This result, together with Assumption~\ref{ass::initial_distribution}, motivates the following explicit restriction on the time horizon. Let $D\geq 1$ and $\beta\geq 1$, and define
\begin{align}
    \gamma(D) := \min\left\{1,    \left((2C_{\sigma}D)^{-1}|\hat{\rho}_0(D)|\right)^{1/H}\right\}.
    \label{def::T(D)}
\end{align}
By restricting the final time $T\leq \gamma(D)$ together with Proposition~\ref{proposition::W 1 Lipschitz + stability Fourier} we have:
\begin{align}
    \frac{1}{4}|\hat{\rho}_0(D)|^2
    \leq \lambda_{\min}(D,T)
    \leq 4|\hat{\rho}_0(D)|^2.
    \label{bound::lower bound lambda min D}
\end{align}

Defining now $T(D,\beta) := \gamma(D)^\beta$ with $\beta \geq 1$ and $\Psi(D):=\Psi(D,T(D,\beta))$, we obtain from \eqref{upper lower bound smalles eigenvalue Gram matrix} that $\|\Psi(D)^{-1}\|_{\operatorname{op}}\asymp|\hat{\rho}_0(D)|^{-2}$. Moreover, since $L(D)\asymp D^2$, the restricted time horizon satisfies:
\begin{align}   T(D,\beta)\asymp\bigl(L(D)^2\|\Psi(D)^{-1}\|_{\operatorname{op}}^2\bigr)^{-\beta/(4H)}. \label{relation T(D) to L(D)^2 Gram op ^2}
\end{align}
\begin{remark}
    The idea of restricting the time horizon $T$ and exploiting the initial
    conditions to obtain an uniform lower bound on the first $K=2D+1$ Fourier
    coefficients, namely
    $|\hat{\mu}_t(k)|\geq c\,|\hat{\rho}_0(D)|$ for all $|k|\leq D$ and
    $t\in[0,T]$, has previously been proposed in Theorem~2 of
    \cite{NicklPavliotisRay2025}, where the driving noise was given by Brownian motion ($H=1/2$). 
\end{remark}

We introduce the following explicitly computable quantity:
\begin{align}
    A(D)
    := \frac{27}{\pi^2c_{\star}c_{\rho_0}}
     \left(\frac{D}{|\widehat{\rho}_0(D)|}\right)^4.
\end{align}
By the bounds established above, there exists a constant
$1>\mathfrak{c}>0$ such that
\begin{align}
    \mathfrak{c}\,A(D)
    \leq L(D)^2\|\Psi(D)^{-1}\|_{\mathrm{op}}^2
    \leq A(D).
    \label{inequality A(D)}
\end{align}
This provides an explicit quantification of the previously
abstract quantity $L(D)^2\|\Psi(D)^{-1}\|_{\mathrm{op}}^2$
and motivates the following refinement of the set
$\Lambda_N(D)$ defined in \eqref{def::Lambda N D}:
\begin{align}
    \widetilde{\Lambda}_N(D)
    :=
    \left\{
    \omega\in\Omega:
    L(D)^2\|\Psi_N(D)\|_{\mathrm{op}}^2(\omega)
    \leq 4A(D)
    \right\}.
\end{align}

\begin{assumption}\label{growth A(D)}
For $D\geq 2$, we assume that
$
    A(D)\leq C_\eta^{-2}N /\log(N),
$
where
\[
C_\eta^2 := 32\exp(4\|\varphi'\|_\infty )
\left(\left(\frac{1}{2c_0}+2\sigma^2\right)\lor 1\right)\eta.
\]
\end{assumption}

The constant $C^2_{\eta}$ corresponds to the constant $C^2_{\eta,T}$ defined in \eqref{def::C eta T} with $T=1$, upon observing that Remark~\ref{remark::regularity assumptions drif satisfied} implies that for $b(x,\mu) = (\varphi \star \mu) (x)$ we have $\|\partial_x b\|_{\infty}+ \|\partial_\mu b\|_{\infty} = 2\|\varphi'\|_{\infty}$ and that
Assumption~\ref{ass::initial_distribution} implies
Assumption~\ref{sub gaussianity assumption} with
$\lambda^2=1/(2c_0)$.

In view of \eqref{inequality A(D)}, Assumption~\ref{growth A(D)}
implies Assumption~\ref{ass::growth D Gram matrix}. Moreover,
the operator norm bound in
\eqref{bound operator norm empirical mean field} yields
\[
    \Omega_N(D)
    \subset
    \widetilde{\Lambda}_N(D)
    \subset
    \Lambda_N(D).
\]
Consequently, the concentration estimate in point $2$ of
Proposition~\ref{prop::concentration empirical Gram matrix}
remains valid when $\Lambda_N(D)$ is replaced by
$\widetilde{\Lambda}_N(D)$.

The purpose of this refinement is to make the growth condition
and the resulting control of the empirical inverse Gram matrix
explicit. Indeed, while the preceding arguments were formulated
in terms of the abstract quantity
$L(D)^2\|\Psi(D)^{-1}\|_{\mathrm{op}}^2$,
estimate \eqref{inequality A(D)} allows us to express the
corresponding growth condition in terms of the explicitly
computable quantity $A(D)$. The introduction of
$\widetilde{\Lambda}_N(D)$ is particularly important in this
regard, as it provides a quantifiable refinement of the original
good event $\Lambda_N(D)$ while preserving the validity of the
concentration estimate. In this way, although the proof of the
concentration estimate still relies on the original abstract
bounds, the resulting control of the empirical inverse Gram
matrix is formulated in terms of an explicitly computable
quantity.

We are now in a position to define our adapted estimator:
\begin{align}
\widetilde{\varphi}_N(D,\beta)
&:=
\mathbb{1}_{\widetilde{\Lambda}_N(D)}
\sum_{|k|\leq D}\widehat{\theta}_N(k)e_k,
\qquad
\widehat{\theta}_N:=\Psi_N(D)^{-1}Z_N,
\label{def:: regularized estimator interaction}\\
Z_N(k)
&:=
\frac{1}{N^2T(D,\beta)}
\sum_{i,\ell=1}^{N}
\int_0^{T(D,\beta)}
e_k\bigl(X_t^{i,N}-X_t^{\ell,N}\bigr)
\,\delta X_t^{i,N},
\qquad |k|\leq D.
\nonumber
\end{align}
\paragraph{A computable estimator.} The previously established estimator $\widetilde{\varphi}_N(D,\beta)$ is based on the Skorohod integral (\(\int_0^T (\cdot)\delta X^{i,N}_t\)), which is in the case $H\neq \tfrac{1}{2}$ a theoretical quantity rather than directly observable from the particle trajectories. Using the relationship presented in \eqref{identitiy skorohod malliavin}, we have 
\begin{align*}
    \frac{1}{T}\int_0^T \left(e_k\,\star\mu^N_t\right)(X^{i,N}_t)\delta X^{i,N}_t&\,=\, \frac{1}{T}\int_0^T \left(e_k\,\star\mu^N_t\right)(X^{i,N}_t) \circ dX^{i,N}_t\\
    &\,-\,\alpha_H \frac{1}{T}\int_0^T\int_0^t D^i_s \left(e_k\,\star\mu^N_t\right)(X^{i,N}_t) |t-s|^{2H-2}dsdt.
\end{align*}
As previously established in Proposition~3.7 of \cite{AMORINO2026104857} we can approximate
\begin{align*}
    D_s^i \bigl(e_k \star \mu_t^N\bigr)(X_t^{i,N})
    &\approx
    \sigma \bigl(e_k' \star \mu_t^N\bigr)(X_t^{i,N})
    \exp\left(
        \int_s^t
        \bigl(\varphi' \star \mu_r^N\bigr)(X_r^{i,N})\,\mathrm{d}r
    \right),
\end{align*}
which motivated the use of a fixed point approach for the parametric setting. As we are in an infinite dimensional setting, we want to take another, simplified approach by exploiting that by our specific time choice in \eqref{def::T(D)} we have that $T=T(D,\beta) \to 0$ as $D\to \infty$. We proceed by further simplifying the approximation of the Malliavin derivative, replacing the exponential factor by its first-order approximation along the diagonal:
\begin{align*}
    \exp\left(
        \int_s^t
        \bigl(\varphi' \star \mu_r^N\bigr)(X_r^{i,N})\,\mathrm{d}r
    \right)
    = 1 + \mathcal{O}(|t-s|).
\end{align*}
This leads to the following further simplified approximation:
\begin{align}
    D_s^i \bigl(e_k \star \mu_t^N\bigr)(X_t^{i,N})
    \approx \sigma (e_k'\star \mu_t^N)(X^{i,N}_t)\mathbb{1}_{\{s\leq t\}} =
    \frac{\sigma}{N}
    \sum_{\ell=1}^N
    e_k'\bigl(X_t^{i,N}-X_t^{\ell,N}\bigr)
    \mathbb{1}_{\{s\leq t\}}. \label{diagonal approximation Malliavin correction}
\end{align}
We therefore introduce the \textit{mimicking estimator}
\begin{align}
\widetilde{\varphi}_N^*(D,\beta)
&=
\mathbb{1}_{\widetilde{\Lambda}_N(D)}\sum_{|k|\leq D}\widehat{\theta}_N^*(k)e_k
,
\qquad
\widehat{\theta}_N^*=\Psi_N(D)^{-1}Z_N^*(D),
\label{def::mimicking estimator interaction}
\\
Z_N^*(k)
&=\frac{1}{N^2T(D,\beta)}
\sum_{i,\ell=1}^N\int_0^{T(D,\beta)}
\Big[
e_k(X_t^{i,N}-X_t^{\ell,N})\circ\mathrm{d}X_t^{i,N}
-\sigma Ht^{2H-1}e_k'(X_t^{i,N}-X_t^{\ell,N})\,\mathrm{d}t
\Big].
\nonumber
\end{align}

\begin{remark}{\label{rk: limit H}}
    As $H\searrow \frac{1}{2}$, the approximate correction term formally
    converges to the It\^o--Stratonovich correction, namely
    \begin{align*}
        \sigma H \int_0^T t^{2H-1}f'(X_t^H)\,dt
        \longrightarrow
        \frac{\sigma}{2}\int_0^T f'(X_t)\,dt.
    \end{align*}
    Consequently, we formally recover the It\^o integral in the limit:
    \begin{align}
        \int_0^T f(X_t^H)\,\circ\,dB_t^H
        - \sigma H \int_0^T t^{2H-1}f'(X_t^H)\,dt
        \longrightarrow
        \int_0^T f(X_t)\,dW_t,
    \end{align}
    which heuristically justifies the approach.
\end{remark}

\subsection{Main results}

\paragraph{Recovering $L^2$ coefficients.}
Before presenting the main results of this section, we briefly discuss the deterministic approximation problem underlying the projection estimator. Let
\[
\Pi_\star^D\varphi
:=
\arg\min_{f\in\mathcal S^D}
\|\varphi-f\|_\star^2.
\]
We want to understand under which conditions
$\Pi_\star^D\varphi\to\varphi$ in $L^2(\mathbb T)$ as $D\to\infty.$
The main difficulty is that due to \eqref{lower bound star norm L^2 T} the $\star$ norm  restricted to $\mathcal{S}^D$ becomes asymptotically degenerate relative to the $L^2(\mathbb{T})$ norm.
Let
\[
\varphi^D
:=
\arg\min_{f\in\mathcal S^D}
\|f-\varphi\|_{L^2(\mathbb T)}^2
=
\sum_{|k|\leq D} \hat{\varphi}_k\, e_k.
\]
For $$\lambda_{\max}(D,T) := \max_{|k|>D} \frac{1}{T} \int_0^{T} |\hat{\mu}_t(k)|^2 dt,$$
a direct comparison between the two projections gives
\begin{align}
    \|\varphi-\Pi_\star^D\varphi\|_{L^2(\mathbb T)}
    \lesssim
    \left(
    1+\frac{\lambda_{\max}(D,T)}{\lambda_{\min}(D,T)}
    \right)
    \|\varphi-\varphi^D\|_{L^2(\mathbb T)}.
    \label{eq:L2-star-approximation}
\end{align}
Controlling the ratio $\lambda_{\max}(D,T)/\lambda_{\min}(D,T)$ using the time restriction $T\leq T(D,\beta)$ and Proposition~\ref{proposition::W 1 Lipschitz + stability Fourier} is not sufficient, as this approach does not provide uniform control over the high-frequency modes $|k|>D$. We therefore adopt a different strategy, controlling the high-frequency contribution through the Sobolev regularity of the interaction potential $\varphi$.
\begin{proposition}[Recovery of $L^2$ coefficients]
    \label{prop:L2-coefficient-recovery}
    Suppose Assumption~\ref{ass:potential periodicity + regularity} holds with $s \geq 1$ and $T\leq \gamma(D)$. Then
    \begin{align}
    \|\varphi-\Pi_\star^D\varphi\|_{L^2(\mathbb T)}
    \lesssim \sqrt{\tfrac{C_{\rho_0}}{c_{\rho_0}}}\,
    \|\varphi\|_{H^s(\mathbb T)}\,D^{-s},
    \end{align}
    where the implicit constant is independent of $D$. In particular,
    \[
    \Pi_\star^D\varphi\longrightarrow\varphi
    \qquad\text{in }L^2(\mathbb T)\quad\text{as}\,D\to \infty.
    \]
\end{proposition}

\begin{remark}
    The additional regularity imposed on the interaction potential $\varphi$ is used solely to guarantee the asymptotic recovery of its $L^2(\mathbb T)$ coefficients through minimization of the $\star$-norm. More precisely, in the proof of the Proposition in Section~\ref{proof::prop:L2-coefficient-recovery}, we need to control the ratio
    $
   |\widehat{\mu}_t(k)|/|\widehat{\rho}_0(D)|,
    \, |k|>D.
    $
    At time $t=0$, such a control would follow directly from Assumption~\ref{ass::initial_distribution}. However, as follows from \eqref{mean field process interacting potential}, the Fourier modes evolve in a highly nonlinear way. Consequently, the smoothing stemming from the fractional Brownian motion does not by itself guarantee that the initial order of decay of the Fourier coefficients is preserved throughout the evolution.
    
    We therefore compensate for the possible loss of regularity of the evolving measure by imposing additional Sobolev regularity on the interaction potential $\varphi$. This assumption is thus entirely distinct from any regularity conditions required for the existence or well-posedness of the underlying mean-field process.
\end{remark}

\paragraph{Consistency of the estimators.}
We are now in the position to state our main consistency result: 
\begin{theorem}\label{theorem::consistency projection estimator interaction potential}
Under Assumptions~\ref{ass:potential periodicity + regularity}-\ref{growth A(D)} and for every $D\geq2,s,\beta\geq 1$, we have for $\mathcal{A}_D := L(D)^2\|\Psi(D)^{-1}\|_{\mathrm{op}}^2$, that: 
\begin{align*}
    \E{\left\|\widetilde{\varphi}_N(D,\beta)-\varphi\right\|_{L^2(\mathbb{T})}^2}
    \lesssim\;&
  \tilde{C}_{\rho_0}\,D^{-2s}+\frac{1}{N}\left(
\sigma^2\left[
D^{-1}
\mathcal{A}_D^{\frac{1}{2}+\frac{\beta(1-H)}{2H}}
+
\mathcal{A}_D^{1-\frac{\beta(2H-1)}{2H}}
\right]
+C_\varphi^2 D^{-1} \mathcal{A}_D
\right).
\end{align*}
\end{theorem}
\begin{remark}
    Throughout the consistency results in this section, we retain
    the notation $\mathcal{A}_D$ for the theoretical quantity
    arising naturally in our estimates. In contrast, the explicitly
    computable quantity $A(D)$ will be used when formulating the
    growth conditions and defining the estimators and dimension
    selection rules. In view of \eqref{inequality A(D)}, we have
    $\mathcal{A}_D\asymp A(D)$, so this distinction is primarily
    one of presentation, separating the theoretical bounds from
    their explicitly computable counterparts.
\end{remark}
By choosing $\beta=1$, we have for $1/2<H<1$ that $1/2+(1-H)/2H\leq 1$, therefore by choosing the dimension such that
\begin{align}
    D_N^{2s}\, A(D_N)
    \asymp N, \label{optimal dimension choice}
\end{align}
we obtain for the estimator \(\widetilde{\varphi}_N= \widetilde{\varphi}_N(D_N,\beta=1)\) the rate of convergence:
\[
    \mathbb{E}\left[
    \left\|
    \widetilde{\varphi}_N-\varphi
    \right\|_{L^2(\mathbb{T})}^2
    \right]
    \lesssim D_N^{-2s}.
\]

The following result, whose proof is given in Section~\ref{s: proof interaction}, clarifies why we allow $\beta > 1$ rather than restricting to the choice $\beta = 1$.

\begin{lemma}\label{lemma::distance mimicking to fake estimator} By construction of both estimators, their $L^2(\mathbb{T})$ distance is bounded by:
    \begin{align*}
    \E{\|\widetilde{\varphi}_N(D,\beta)-\widetilde{\varphi}_N^*(D,\beta)\|^2_{L^2(\mathbb T)}} \lesssim  (2H-1)^2 D^{-1} \mathcal{A}_D^{1-\beta} + \frac{D\mathcal{A}_D^{1 -  \frac{\beta(2H-1)}{2H}}}{N}.
\end{align*}
\end{lemma}
\begin{remark}
The error bound has two contributions. The first arises from the
difference between the Malliavin derivative of a particle in the
interacting system and that of the corresponding mean-field process.
The second is due to the off-diagonal contribution in the fractional
Malliavin correction. This latter contribution is specific to
$H>\tfrac12$ and vanishes as $H\downarrow\tfrac12$.

For fixed $H>\tfrac12$, the approximation underlying the mimicking
estimator leaves an $H$-dependent bias when $\beta=1$. Choosing
$\beta>1$ makes this bias asymptotically negligible, since the
time horizon $T(D,\beta)=\gamma(D)^\beta$ shrinks faster as
$D\to\infty$. The Brownian case $H=\tfrac12$, in which the
off-diagonal contribution disappears and the theoretical estimator
is directly computable, is discussed separately in
Remark~\ref{rem:brownian-case}.
\end{remark}

We emphasize that \(\widetilde\varphi_N\) is an auxiliary theoretical estimator, based on the Skorohod integral, whereas \(\widetilde\varphi_N^*\) is the corresponding computable estimator obtained through the diagonal approximation of the Malliavin derivative. Theorem~\ref{theorem::consistency projection estimator interaction potential} controls the estimation error of the former, while Lemma~\ref{lemma::distance mimicking to fake estimator} quantifies the approximation error between the two. Combining these estimates allows us to transfer the \(L^2\)-consistency result to the computable estimator.

\begin{align}
    &\E{\left\|\widetilde{\varphi}^*_N(D,\beta)
    -\varphi\right\|_{L^2(\mathbb{T})}^2}
    \lesssim
    \E{\left\|\widetilde{\varphi}^*_N(D)
    -\widetilde{\varphi}_N(D,\beta)\right\|_{L^2(\mathbb{T})}^2}
    +
    \E{\left\|\widetilde{\varphi}_N(D,\beta)
    -\varphi\right\|_{L^2(\mathbb{T})}^2}
    \notag\\
    &\qquad\qquad\qquad\lesssim
    D^{-1}\left(
    D^{-(2s-1)}+\mathcal A_D^{-(\beta-1)}
    \right)
    +\frac{\mathcal A_D}{N}
    \left(
    \frac{\mathcal A_D^{0\lor\frac{\beta(1-H)-H}{2H}}}{D}
    +
    \frac{D}{\mathcal A_D^{\frac{\beta(2H-1)}{2H}}}
    \right).
    \label{consistency mimmicking estimator}
\end{align}
To obtain optimal convergence rates, we balance the two terms
inside the first pair of parentheses by choosing
\[
    \mathcal A_D^{-(\beta-1)}
    \asymp D^{-(2s-1)}.
\]
This leads to the theoretically optimal (asymptotic) choice
\begin{align}
    \beta^*(s)
    =1+(2s-1)\frac{\log(D)}{\log(\mathcal A_D)}.
    \label{optimal choice beta}
\end{align}
Substituting $\beta^*(s)$ back into
\eqref{consistency mimmicking estimator} then gives rise to
the optimal choice of the projection dimension $D_N$.\\
To demonstrate how this can look like, we consider the following examples of initial distribution:
\begin{example}\label{exampel:initial distribution polynomial decay}
Consider the initial measure $\rho_0$ supported on $[-\pi,\pi]\subset\mathbb R$ with density
\[
\rho_0(x)
=
\frac{1}{2\pi}
\mathbb{1}_{[-\pi,\pi]}(x)
\left(
1+\varepsilon
\sum_{n=1}^{\infty}
n^{-a}\cos(nx)
\right),
\qquad a>2,
\]
where $0<\varepsilon<\zeta(a)^{-1}$ and
$\zeta(a)=\sum_{n=1}^{\infty}n^{-a}$ denotes the Riemann zeta function.
Since
\[
1-\varepsilon\zeta(a)
\leq
1+\varepsilon\sum_{n=1}^{\infty}n^{-a}\cos(nx)
\leq
1+\varepsilon\zeta(a),
\]
we have
\[
c_{\rho_0}
:=
\inf_{x\in[-\pi,\pi]}\rho_0(x)
\geq
\frac{1-\varepsilon\zeta(a)}{2\pi}>0.
\]
Moreover, since $\rho_0$ is centered and compactly supported, it is sub-Gaussian. It also satisfies
\[
\rho_0(x)\leq C_{\rho_0}e^{-c_0x^2},
\qquad x\in\mathbb R,
\]
with, for example, $c_0=1/\pi$ and $C_{\rho_0}=e^\pi/\pi$.
Hence, $\rho_0$ satisfies Assumption~\ref{ass::initial_distribution}.
Its Fourier transform at integer frequencies is given by
\[
\widehat{\rho}_0(k)
=
\begin{cases}
1, & k=0,\\[4pt]
\dfrac{\varepsilon}{2}|k|^{-a}, & k\in\mathbb Z\setminus\{0\}.
\end{cases}
\]
\end{example}

This example illustrates a favourable regime for the estimation problem. Indeed, the Fourier coefficients of the initial distribution decay only polynomially:
\[
|\widehat{\rho}_0(D)|\asymp D^{-a}.
\]
Consequently, the quantity controlling the conditioning of the Gram matrix grows polynomially with the projection dimension. As a result, by suitably balancing the approximation and stochastic errors, we can obtain a polynomial convergence rate for the estimation of the interaction potential, as made precise in the following lemma.

\begin{lemma}\label{lemma::optimal choice}
For $\rho_0$ as in Example~\ref{exampel:initial distribution polynomial decay}, suppose that Assumption~\ref{ass:potential periodicity + regularity} holds with $s\geq1$ and $H\in(1/2,1)$. Then the choice of $\beta$ minimizing the resulting upper bound and an approximately optimal choice of the projection dimension $D=D_N$ are given by
\[
\beta_a^*(s)
=
1+\frac{2s-1}{4(a+1)},
\qquad
D_N\asymp N^{\delta_a(s,H)},
\]
where
\[
\delta_a(s,H)
=
\begin{cases}
\displaystyle\frac{1}{2s+4a+5},
& s\leq s_*(a,H),\\[8pt]
\displaystyle\frac{2H}{2s(1+H)+4a+3-H},
& s>s_*(a,H),
\end{cases}
\]
with
\[
s_*(a,H)
=
2(a+1)\frac{2H-1}{1-H}+\frac12.
\]
Consequently, the computable estimator satisfies
\[
\mathbb E\!\left[
\left\|\widetilde{\varphi}_N^*-\varphi
\right\|_{L^2(\mathbb T)}^2
\right]
\lesssim
N^{-2s\delta_a(s,H)}.
\]
\end{lemma}

\begin{proof}
The result follows from $\mathcal A_D\asymp D^{4(a+1)}$, together with
\eqref{optimal choice beta} and \eqref{consistency mimmicking estimator}.
For the stochastic error, we use the simplified, slightly less sharp bound
\[
D_N A(D_N)^{
1\vee\frac{H+\beta_a^*(s)(1-H)}{2H}
}.
\]
The two cases in the definition of $\delta_a(s,H)$ correspond to whether
$\beta_a^*(s)\leq H/(1-H)$ or $\beta_a^*(s)>H/(1-H)$, respectively.
The remaining calculations follow the same balancing argument as in
\eqref{optimal dimension choice}.
\end{proof}
\begin{remark}
For fixed $a>2$ and $H\in(1/2,1)$, we have
$\lim_{s\to\infty}2s\delta_a(s,H)=(2H)/(1+H)$. This can be interpreted as
in the limit of increasing regularity, the $D$-dependent bias term formally
vanishes, and the resulting minimization problem reduces to choosing
$T$ independently of $D$ such that
\[
\mathbb{E}\left[
\left\|\widetilde{\varphi}_N^*(T)-\varphi\right\|_{L^2(\mathbb{T})}^2
\right]
\lesssim
\frac{T^{2H-2}}{N}+T^{4H}
\]
decays fastest in $N$. The optimal choice then is
$T_N\asymp N^{-\frac{1}{2(1+H)}}$,
yielding the rate
$N^{-\frac{2H}{1+H}}$,
which coincides with the limiting rate obtained above.
\end{remark}

\begin{example}\label{example:gaussian initial distribution}
Let $\rho_0$ be a centered Gaussian distribution with variance $\zeta^2>0$.
Its Fourier transform is explicitly given by
\[
\widehat{\rho}_0(z)
=
\exp\left(-\frac{\zeta^2z^2}{2}\right),
\qquad z\in\mathbb R.
\]
\end{example}

The situation is markedly different from the preceding example. Indeed, the Fourier transform of a Gaussian distribution decays exponentially fast:
\[
|\widehat{\rho}_0(D)|^2=e^{-\zeta^2D^2}.
\]
Consequently, the inverse Gram matrix deteriorates exponentially with the projection dimension, making it necessary to choose $D$ of logarithmic order in $N$. This leads to a logarithmic convergence rate in the $L^2$-norm. Such logarithmic behaviour is consistent with the lower bounds for the conventional $L^2$-loss established in \cite{nonparametric_IPS_Podolskij} for a related Brownian interacting particle system, although the statistical settings are different.

\begin{lemma}\label{lemma::L^2 consistency varphi estimator gaussian initial data}
For the Gaussian initial distribution $\rho_0=\mathcal N(0,\zeta^2)$, fix
$\beta^*$ such that
\[
1<\beta^*\leq\frac{H}{1-H}.
\]
Then the theoretical estimator
$\widetilde{\varphi}_N(D,\beta=1)$ and the computable estimator
$\widetilde{\varphi}_N^*(D,\beta^*)$ have the same asymptotic consistency property. Furthermore, for any $\delta\in(0,1)$, let
\[
D_N
=
\left\lfloor
\frac{1-\delta}{2\zeta}\sqrt{\log N}
\right\rfloor.
\]
The computable estimator
$\widetilde{\varphi}_N^*
=
\widetilde{\varphi}_N^*(D_N,\beta^*)$
then satisfies
\[
\mathbb E\left[
\left\|\widetilde{\varphi}_N^*-\varphi\right\|_{L^2(\mathbb T)}^2
\right]
\lesssim
e^{\frac{\pi^2}{\zeta^2}}
\zeta^{2s}
\|\varphi\|_{H^s(\mathbb T)}^2
(\log N)^{-s}.
\]
\end{lemma}
\begin{proof}
    We have that $\mathcal{A}_D \asymp D^4 \exp(\zeta^2D^2)$ and therefore $\log(D)/\log(A_D) = 1/(4\zeta^2D^2) \to 0$ as $D\to \infty$, hence we can, again by \eqref{optimal choice beta} choose $\beta$ only marginally larger than $1$ such that the distance between $\varphi_N^*(D,\beta)$ and $\varphi_N(D,\beta)$ decays faster (in $D$) than the bias term itself. By \eqref{optimal choice beta} we know at the same time $\beta \leq H/(1-H)$ to not unnecessarily increase the stochastic error. The result now follows directly from Theorem \ref{theorem::consistency projection estimator interaction potential}.
\end{proof}

\begin{remark}[The Brownian case]\label{rem:brownian-case}
Although our results are stated for $H\in(1/2,1)$, the general consistency
bound in Theorem~\ref{theorem::consistency projection estimator interaction potential} also applies to
the Brownian case $H=1/2$. In this case, the driving processes are
independent standard Brownian motions, the canonical Hilbert space is
$L^2([0,T])$, and the divergence integral of an adapted integrand
coincides with its It\^o integral. Consequently, the theoretical
estimator $\widetilde\varphi_N(D,1)$ is directly computable from the
observed particle trajectories, and no approximation of the Malliavin
derivative is needed. This is also consistent with Remark \ref{rk: limit H}, where
the fractional correction formally converges to the usual
It\^o--Stratonovich correction as $H\downarrow 1/2$.

In particular, taking $H=1/2$ and $\beta=1$ in
Theorem~\ref{theorem::consistency projection estimator interaction potential} yields
\[
\mathbb E\big[
\|\widetilde\varphi_N(D,1)-\varphi\|_{L^2(\mathbb T)}^2
\big]
\lesssim
D^{-2s}
+\frac{1}{N}\left(
\sigma^2 D A_D+A_D+C_\varphi^2D^{-1}A_D
\right).
\]
For the polynomial Fourier decay of the initial distribution
considered in Example \ref{exampel:initial distribution polynomial decay}, we have
$A_D\asymp D^{4(a+1)}$. Hence, choosing
\[
D_N\asymp N^{1/(2s+4a+5)}
\]
gives the polynomial convergence rate
\[
\mathbb E\big[
\|\widetilde\varphi_N(D_N,1)-\varphi\|_{L^2(\mathbb T)}^2
\big]
\lesssim
N^{-2s/(2s+4a+5)}.
\]
The optimized choices of $\beta>1$, instead, concern the fractional case $H>1/2$.
\end{remark}

\section{On the role of periodicity}{\label{s: periodicity}}

Throughout the previous sections, we have relied heavily on the
assumption that the interaction potential $\varphi$ is periodic. It is
therefore natural to ask whether this assumption can be relaxed, for
instance by considering potentials $\varphi\in H^1(\mathbb R)$.

In classical projection estimation, one typically restricts attention
to a compact domain $B\subset\mathbb R$ and constructs an orthonormal
basis of the corresponding $L^2(B,dx)$-space
(see \cite{comte2020nonparametric}). In our setting, however,
convolution is inherently non-local: even when estimating the
potential on a compact interval, the resulting convolution depends,
in general, on values of the potential outside that interval.
Consequently, restricting the projection space to a compact domain
before applying the convolution introduces boundary effects that
need not vanish as the projection domain grows.

More precisely, if $\Pi_B^D$ denotes the orthogonal projection onto
a finite-dimensional approximation space $\mathcal S_B^D$, then
one cannot generally expect projection and convolution to commute.
In other words, it does not hold in general that
\begin{align}
    (\Pi_B^D\varphi)\star\mu
=
\Pi_B^D(\varphi\star\mu). \label{non commuatativity of projection and convoloution}
\end{align}
This underlines the importance of periodicity in our approach:
When choosing the Fourier basis with the matching period \eqref{non commuatativity of projection and convoloution} commutes, thereby making the projection approach
with sharp bounds on the operator norm of the limiting Gram-matrix particularly tractable.

A natural extension would therefore be to approximate a non-periodic potential $\varphi \in L^2(\R)$ on increasingly large domains with periodic functions, as considered in
\cite{nonparametric_IPS_Podolskij}. Using the tools developed in this
paper, we can establish the following global consistency result in
the $\star$-norm.

\begin{lemma}
\label{lemma::global consistency interaction potential star norm}
Let $\varphi\in H^2(\mathbb R)$ satisfy
$x\mapsto x\varphi'(x),\;
x\mapsto\varphi(x)e^{\frac{b}{4}x}\in L^2(\mathbb R)$
for some $b>0$. Assume further that the initial distribution $\rho_0$
is a centered Gaussian distribution with variance
$\zeta^2\geq 1/(2b)$.

Then there exist increasing sequences
$(D_N)_{N\in\mathbb N}\subset\mathbb N$ and
$(R_N)_{N\in\mathbb N}\subset(0,\infty)$, with
$R_N=q_0\sqrt{D_N}$ for some constant $q_0>0$, such that the
estimator $\widetilde{\varphi}_N
=\widetilde{\varphi}_N(D_N,R_N)$ satisfies, for every
$\epsilon>0$ and all sufficiently large $N$,
\[
\mathbb E\left[
\left\|\varphi-\widetilde{\varphi}_N\right\|_\star^2
\right]
\lesssim
N^{-\frac{1}{4+\epsilon}}.
\]
Here, $\widetilde{\varphi}_N(R,D)$ denotes the estimator defined
in \eqref{def:: regularized estimator interaction} with $\beta=1$,
using the basis functions
\[
e_{R,k}(x)=\frac{1}{\sqrt{2\pi R}}
\exp\left(\frac{ikx}{R}\right).
\]
\end{lemma}

This result is reminiscent of the consistency result in
\cite[p.~14]{nonparametric_IPS_Podolskij}, while avoiding the
assumption of a globally periodic representation of the interaction
potential itself (cf. \cite[Assumption~3]{nonparametric_IPS_Podolskij}).
The next question is whether convergence can also be established in
$L^2(\mathbb R)$. Ideally, one would like to obtain a result analogous
to Proposition~\ref{prop:L2-coefficient-recovery}, without relying on
the periodicity of $\varphi$.
Recall that the proof of this proposition (see
Section~\ref{proof::prop:L2-coefficient-recovery}) relies on a
cancellation occurring in the estimate following
\eqref{bound L^2 projection interaction potential star norm}.
More precisely, the degeneracy of the $\star$-norm with respect to
$L^2(\mathbb T)$ introduces a factor
$|\widehat{\rho}_0(D)|^{-2}$. This is compensated by the corresponding
factor $|\widehat{\rho}_0(D)|^2$ arising from the stability estimate
in Proposition~\ref{proposition::W 1 Lipschitz + stability Fourier},
together with the assumed $H^s(\mathbb T)$-regularity for some
$s\geq 1$. These two contributions therefore cancel, allowing us
to recover the desired $L^2(\mathbb T)$-coefficient estimate.
We apply the same argument as in \eqref{localized H 1 stability}.
However, extending the estimate to the whole real line introduces
an additional difficulty. Indeed, the approximation space
\[
\mathcal S_R^D
:=
\operatorname{span}\{e_{R,-D},\ldots,e_{R,D}\}
\]
and the corresponding interval $B_R:=[-\pi R,\pi R]$ both depend
on the truncation parameters. Consequently, increasing the
approximation domain also requires us to account for the decay of
the underlying density. More precisely, for all
$f\in\mathcal S_R^D$, we have
\[
\|f\|_{L^2(B_R)}^2
\lesssim
\exp\left(
\zeta^2(D/R)^2+\frac{R^2}{2\zeta^2}
\right)\|f\|_\star^2,
\]
where the estimate follows from
Lemma~\ref{lemma::upper lower bound star norm} and the corresponding
adaptations of \eqref{decay operator norm Psi D R}.

Comparing this estimate with \eqref{star norm bias} shows that an
exponentially decaying bias term is necessary to compensate for the
exponential growth of the prefactor. This motivates imposing an
additional Gaussian decay assumption on the Fourier transform,
namely, that there exists $\vartheta>0$ such that
\[
|\widehat{\varphi}(\xi)|
\lesssim e^{-\frac{\vartheta}{2}\xi^2}.
\]

Under this additional assumption, and taking $R=q_0\sqrt D$ for
some $q_0>0$, the resulting bias estimate becomes
\[
\begin{aligned}
\|\varphi_\star^D-\varphi\|_{L^2(B_R)}^2
\lesssim {}&
\exp\left[-D\left(
\frac{\vartheta}{q_0^2}
-\frac{\pi^2q_0^2}{2\zeta^2}
\right)\right]+
\exp\left[-D\left(
\frac{\pi^2q_0^2}{2\zeta^2}
\frac{2b\zeta^2-1}{1+2b\zeta^2}
-\frac{\zeta^2}{q_0^2}
+o(1)
\right)\right].
\end{aligned}
\]

For both terms to decay exponentially, we necessarily require
\[
\frac{2\zeta^4(1+2b\zeta^2)}
{\pi^2(2b\zeta^2-1)}
<q_0^4<
\frac{2\zeta^2\vartheta}{\pi^2},
\]
which, in particular, imposes the following compatibility condition
on the parameters:
\[
\vartheta>
\zeta^2\frac{1+2b\zeta^2}{2b\zeta^2-1},
\qquad
\zeta^2>\frac{1}{2b}.
\]

We now examine whether this additional Fourier decay assumption is
compatible with the spatial decay of $\varphi$. In particular, suppose that the potential satisfies the pointwise
Gaussian bound
$
|\varphi(x)|
\lesssim
\frac{e^{-\frac b4x^2}}{(1+x^2)^\alpha},\alpha>\frac14,
$
implying the $L^2(\R)$ integrability of $x \mapsto\varphi(x) e^{\frac b4 x^2}$.
Hardy's uncertainty, with the Fourier transform convention
$
\widehat f(\xi)=\int_{\mathbb R}f(x)e^{-ix\xi}\,dx,
$
then imposes the constraint
$
b\vartheta\leq 2.
$
Combining this with the preceding lower bound on $\vartheta$ yields
\[
b\zeta^2
\frac{1+2b\zeta^2}{2b\zeta^2-1}<2.
\]
Setting $s=b\zeta^2$, this reduces to
$
2s^2-3s+2<0.
$
However,
\[
2s^2-3s+2
=
2\left(s-\frac34\right)^2+\frac78>0,
\]
which yields a contradiction.
Consequently, despite imposing the rather strong additional
assumption of Gaussian decay of the Fourier transform, we have not
been able, with the tools currently available, to establish
$L^2(\mathbb R)$-consistency in the non-periodic setting. Since our
analysis relies exclusively on upper bounds, however, we cannot
entirely rule out the possibility that such a result might still hold.

Nevertheless, we believe that the proof strategy developed in
Section~\ref{proof::lemma::global consistency interaction potential star norm}
provides valuable insight into the mechanisms underlying the
projection-based estimation approach. In particular, it illustrates
which aspects of the potential can be recovered by minimizing the
distance to $\varphi$ in the $\star$-norm, while also exposing the
limitations of this approach for global approximation in the presence
of convolution.

\section{Technical background}{\label{s: technical}}
\subsection{Preliminaries on Malliavin calculus} \label{prelim::malliavin calculus}

Since we consider an interacting system of $N$ particles, it will be necessary to formulate
Malliavin calculus with respect to an $N$-dimensional fractional Brownian motion as previously done in \cite{AMORINO2026104857}. Most of the results we present in this sections can be found in Chapter 5 of \cite{Nualart2006} or are slight adaptations of such. Let therefore
\[
B^H
=
\left(
    B_t^{1,H},\ldots,B_t^{N,H}
\right)_{t\in[0,T]}
\]
be an $N$-dimensional fractional Brownian motion with Hurst parameter $H> \frac{1}{2}$.
We assume that its coordinates are independent centered Gaussian processes with covariance
\begin{align*}
    \mathbb{E}\left[
        B_t^{i,H}B_s^{j,H}
    \right]
    &=
    \delta_{ij}R_H(t,s),
\end{align*}
where $R_H(t,s)
    :=
    \frac12
    \left(
        t^{2H}+s^{2H}-|t-s|^{2H}
    \right)$
is the covariance function of a one-dimensional fractional Brownian motion and
$\delta_{ij}$ denotes the Kronecker delta.

We work on the canonical probability space $(\Omega^N,\mathcal F^N,\mathbb P^N),
\,
\Omega^N=\mathcal{C}_0([0,T];\mathbb R^N),$
where $\mathcal{C}_0([0,T];\mathbb R^N)$ is equipped with the uniform topology,
$\mathcal F^N$ is its Borel $\sigma$-algebra, and $\mathbb P^N$ is the law of the
$N$-dimensional fractional Brownian motion. Thus, the canonical process
$B_t^H(\omega)=\omega(t)\in \R^N, t\in[0,T],$
is an $N$-dimensional fractional Brownian motion under $\mathbb P^N$.
Let $\mathcal E
:=
\operatorname{span}
\left\{
    \mathbf 1_{[0,t]}:t\in[0,T]
\right\}$
and define $\mathcal E^N:=\mathcal E\times\cdots\times\mathcal E.$
For $h=(h_1,\ldots,h_N),
\,
g=(g_1,\ldots,g_N)
\in\mathcal E^N,$
we equip $\mathcal E^N$ with the inner product $\langle h,g\rangle_{\mathcal H^N}
    :=
    \sum_{i=1}^N
    \langle h_i,g_i\rangle_{\mathcal H},$
where $\mathcal H$ denotes the Hilbert space associated with a one-dimensional
fractional Brownian motion. In particular, $\langle
        \mathbf 1_{[0,s]},
        \mathbf 1_{[0,t]}
    \rangle_{\mathcal H}
    =
    R_H(s,t).$
We denote its closure by $\mathcal H^N
:=
\overline{\mathcal E^N}^{\|\cdot\|_{\mathcal H^N}}$
as the resulting Hilbert space. Thus, $\mathcal{H}^N \simeq \underbrace{\mathcal{H}\oplus\cdots\oplus\mathcal{H}}_{N\text{ times}},  \|h\|_{\mathcal{H}^N}^2 = \sum_{i=1}^N \|h_i\|_{\mathcal{H}}^2.$

For $H>\frac12$, the inner product in $\mathcal H$ admits the explicit representation
\begin{align*}
    \langle \varphi,\psi\rangle_{\mathcal H}
    &= \alpha_H
    \int_0^T\int_0^T
        \varphi(s)\psi(t)
         |t-s|^{2H-2}\,ds\,dt,
\end{align*}
with $\alpha_H := H(2H-1)$ for sufficiently regular functions $\varphi,\psi$.
It can be useful to work instead with the Banach space $|\mathcal H|
:=
\left\{
    \varphi:[0,T]\to\mathbb R:
    \|\varphi\|_{|\mathcal H|}<\infty
\right\},$
where
\begin{align}
    \|\varphi\|^2_{|\mathcal H|}
    &:= \alpha_H       
        \int_0^T\int_0^T
        |\varphi(s)|\,|\varphi(t)|
        \phi(s,t)\,ds\,dt,
    \label{eq:absolute-H-norm}
\end{align}
as the Hilbert space $\mathcal{H}$ also contains distributions (see p.280 in \cite{Nualart2006}) due to the regularizing effect of fractional Brownian motion.
As for $\varphi \in \mathcal{|H|}^N$, we have $\|\varphi\|_{\mathcal{H}} \leq \|\varphi\|_{|\mathcal{H}|}$
and therefore the continuous embedding $|\mathcal H|\subset\mathcal H.$
In the $N$-dimensional setting, we define accordingly $|\mathcal H|^N
:=
|\mathcal H|\times\cdots\times|\mathcal H|$
and equip this space with the norm $\|h\|_{|\mathcal H|^N}^2
    :=
    \sum_{i=1}^N
    \|h_i\|_{|\mathcal H|}^2,
    h=(h_1,\ldots,h_N),$
such that $|\mathcal H|^N\subset\mathcal H^N.$
\paragraph{Isonormal process.} The mapping defined on elementary elements by $(\mathbf 1_{[0,t_1]},\ldots,\mathbf 1_{[0,t_N]})
    \longmapsto
    \sum_{i=1}^N B_{t_i}^{i,H}$
extends by linearity and continuity to an isonormal Gaussian process over
$\mathcal H^N$, which we denote by $B^H:\mathcal H^N\longrightarrow L^2(\Omega).$
More precisely, for $h=(h_1,\ldots,h_N)\in\mathcal H^N$, we write
$B^H(h)
=
\sum_{i=1}^N B^{i,H}(h_i),$
such that this Gaussian process satisfies the isometry relation
\begin{align*}
    \mathbb E\left[
        B^H(h)B^H(g)
    \right]
    =
    \langle h,g\rangle_{\mathcal H^N},
    \qquad
    h,g\in\mathcal H^N.
\end{align*}
\paragraph{Volterra representation.}
For every $H>\frac{1}{2}$, a fractional Brownian motion can be represented in terms
of a standard Brownian motion. More precisely, let $W=(W^1,\ldots,W^N)$
be an $N$-dimensional standard Brownian motion with independent coordinates.
There exists a deterministic Volterra kernel $K_H$ such that
\begin{align*}
    B_t^{i,H}
    =
    \int_0^t K_H(t,s)\,dW_s^i,
    \qquad
    t\in[0,T],\quad i=1,\ldots,N,
\end{align*}
with $K_H(t,s) := c_H \int_s^t (u-s)^{H-\tfrac{3}{2}} u^{H-\tfrac{1}{2}} du.$
Its justification follows from Itô's formula
\[
   \E{ \left(\int_0^t K_H(t,s)\,dW_s^i\right)\left(\int_0^s K_H(t,s)\,dW_s^i\right)} =\int_0^{s\land t} K_H(t,u) K_H(s,u) = R_H(t,s),
\]
and the fact that centered Gaussian processes are completely determined by their covariance function.\\[1ex]
Let us now introduce the linear operator $K_H^*:\mathcal E\longrightarrow L^2([0,T])$, $(K^*_H \varphi)(s) = \int_s^T \varphi(t)\frac{\partial K_H}{\partial t}(t,s) dt,$
and notice that
\begin{align}
    (K_H^*\mathbf 1_{[0,t]})(s)
    =
    K_H(t,s)\mathbf 1_{[0,t]}(s).
    \label{eq:KH-star-indicator}
\end{align}
Due to the previous identity, it defines an isometry: $\langle K_H^*\mathbf 1_{[0,t]}, K_H^*\mathbf 1_{[0,s]}\rangle_{L^2([0.T])} = \langle  1_{[0,t]}, 1_{[0,s]}\rangle_{\mathcal{H}},$
and can be extended to the whole of $\mathcal{H}$.
Furthermore we extend $K_H^*$ component wise to $(K_H^*)^N:
\mathcal H^N
\longrightarrow
L^2([0,T];\mathbb R^N),$
defined by $(K_H^*)^N(h_1,\ldots,h_N)
=
(K_H^*h_1,\ldots,K_H^*h_N).$
Consequently, the isonormal Gaussian process associated with $B^H$ can
equivalently be represented in terms of the underlying Brownian motion as
\begin{align*}
    B^H(h)
    =
    \sum_{i=1}^N
    W^i(K_H^*h_i)
    =
    \sum_{i=1}^N
    \int_0^T
        (K_H^*h_i)(s)\,dW_s^i,
    \qquad
    h=(h_1,\ldots,h_N)\in\mathcal H^N.
\end{align*}
In particular, for $h=(\mathbf 1_{[0,t]},0,\ldots,0),$
we recover $B_t^{1,H}
=
W^1(K_H^*\mathbf 1_{[0,t]})
=
\int_0^t K_H(t,s)\,dW_s^1,$
and analogously for the remaining coordinates.

\paragraph{Malliavin derivative.}
We now introduce the Malliavin derivative with respect to the fractional
Brownian motion $B^H$. For a cylindrical random variable $F
=
f\left(
    B^H_{t_1},\ldots,B^H_{t_n}
\right),
f\in C_b^\infty\left((\mathbb R^N)^n\right),$
where $B^H_{t_i}
=
\left(
    B_{t_i}^{1,H},\ldots,B_{t_i}^{N,H}
\right),$
the $\mathcal H^N$-valued Malliavin derivative $DF
=
\left(
    D^1F,\ldots,D^NF
\right)$
is defined coordinate wise by
\begin{align*}
    D_s^jF
    =
    \sum_{i=1}^n
    \frac{\partial f}{\partial x_i^j}
    \left(
        B^H_{t_1},\ldots,B^H_{t_n}
    \right)
    \mathbf 1_{[0,t_i]}(s),
    \qquad
    j=1,\ldots,N.
\end{align*}
Here, $x_i^j$ denotes the $j$-th coordinate of the $i$-th vector
$x_i\in\mathbb R^N$. We denote by $\mathbb D^{1,2}$ the closure of the
space of such cylindrical random variables with respect to the norm
\begin{align}
    \|F\|_{1,2}^2
    :=
    \mathbb E\left[|F|^2\right]
    +
    \mathbb E\left[
        \|DF\|_{\mathcal H^N}^2
    \right].
\end{align}

The relationship between the Malliavin derivatives with respect to $B^H$
and the underlying Brownian motion $W$ follows directly from the previously introduced Volterra
representation. Indeed, since $B_{t_i}^{j,H}
=
W^j\left(
    K_H^*\mathbf 1_{[0,t_i]}
\right),$
the Malliavin derivative with respect to $W^j$ is given, for a cylindrical
random variable $F$, by
\begin{align*}
    D_s^{W^j}F
    =
    \sum_{i=1}^n
    \frac{\partial f}{\partial x_i^j}
    \left(
        B^H_{t_1},\ldots,B^H_{t_n}
    \right)
    \left(
        K_H^*\mathbf 1_{[0,t_i]}
    \right)(s)=
    \left(
        K_H^*D^jF
    \right)(s).
\end{align*}
Consequently, the Malliavin derivative with respect to the underlying
Brownian motion is related to the Malliavin derivative with respect to
the fractional Brownian motion by $ D^WF
    =
    (K_H^*)^NDF,$
where $D^WF
=
\left(
    D^{W^1}F,\ldots,D^{W^N}F
\right)$
and $(K_H^*)^N$ acts component wise. In particular,
\begin{align}
    D^{W^j}F
    =
    K_H^*(D^jF),
    \qquad
    j=1,\ldots,N.
\end{align}
By an density argument, the Malliavin derivative extends from cylindrical
random variables to all $F\in\mathbb D^{1,2}$.
\paragraph{Clark-Ocone formula.}
Let $\mathcal F_t^W
:=
\sigma\left(
    W_s:s\in[0,t]
\right), t\in[0,T],$
denote the filtration generated by the underlying Brownian motion.
For every $F\in\mathbb D^{1,2}$, the Clark--Ocone formula gives
\begin{align}
    F-\mathbb E[F]
    =
    \int_0^T
        \mathbb E\left[
            D_s^WF
            \,\middle|\,
            \mathcal F_s^W
        \right]
        \cdot dW_s
    &=
    \sum_{j=1}^N
    \int_0^T
        \mathbb E\left[
            D_s^{W^j}F
            \,\middle|\,
            \mathcal F_s^W
        \right]
        dW_s^j
    \nonumber\\
    &=
    \sum_{j=1}^N
    \int_0^T
        \mathbb E\left[
            \left.
            \left(K_H^*D^jF\right)(s)
            \,\right|\,
            \mathcal F_s^W
        \right]
        dW_s^j.
    \label{eq:clark-ocone-fbm}
\end{align}
The next results will be needed to derive concentration results (see Proposition~\ref{prop::concentration empirical Gram matrix}) for functions of the interacting particle trajectories as described in \eqref{N IPS} using Malliavin derivatives. 
\begin{proposition}\cite[Proposition 1.2.4]{Nualart2006}\label{Malliavin bound L-cont}
    Let $g : \R^m \to \R$ be a continuous function such that 
    \[|g(x) - g(y)|\,\leq\,K|x-y|,\]
    for any $x,y\in \R^m$, 
    then for $F^1,\dots,F^m \in \D^{1,2} $ we have that $g(F^1,\dots,F^m) \in \D^{1,2}$ such that
    \[D g(F^1,\dots,F^m) = \sum_{i=1}^m G^i DF^i,\]
    for some random vector $G = (G^1,\dots,G^m)$ which is component wise bounded by K. Consequently, by Cauchy-Schwartz inequality,
    \[\|D g(F^1,\dots,F^m)\|_{\mathcal{H}}\,\leq\,K \left(\sum_{i=1}^m \|D F^i\|^2_{\mathcal{H}}\right)^{1/2}. \]
\end{proposition}

\begin{lemma}{\cite[Lemma 3.6]{BaudoinOuyangTindel2014}}\label{concentration Malliavin}
Let $F \in \mathbb{D}^{1,2}$ and assume that $\|DF\|_{\mathcal H^N}\le C
\;\text{a.s.}$.
Then, for every $\vartheta > 0$,
\begin{align*}
\E{e^{\vartheta F}}
\le
\exp\!\left(
\vartheta \E{F}
+
\frac{\vartheta^2 C^2}{2}
\right),
\end{align*}
and consequently, for every $r>0$,
\begin{align*}
\mathbb P\!\left(F-\E{F}>r\right)
\le
\exp\!\left(
-\frac{r^2}{2C^2}
\right).
\end{align*}
\end{lemma}

\paragraph{Skorohod integral.}
We next introduce the divergence operator, or Skorohod integral, with
respect to the $N$-dimensional fractional Brownian motion $B^H$.
For $j=1,\ldots,N$, let $D^j:\mathbb D^{1,2}
\longrightarrow
L^2(\Omega;\mathcal H)$
denote the Malliavin derivative with respect to the $j$-th coordinate
$B^{j,H}$. A random element $u\in L^2(\Omega;\mathcal H)$
belongs to the domain of $\delta^j$, denoted by
$\operatorname{Dom}(\delta^j)$, if there exists a constant $c_u>0$,
depending only on $u$, such that
\begin{align*}
    \left|
    \mathbb E\left[
        \langle D^jF,u\rangle_{\mathcal H}
    \right]
    \right|
    \leq
    c_u\|F\|_{L^2(\Omega)},
    \qquad
    F\in\mathbb D^{1,2}.
\end{align*}
For $u\in\operatorname{Dom}(\delta^j)$, the divergence operator
$\delta^j(u)$ is defined as the unique element of $L^2(\Omega)$ satisfying
the duality relation
\begin{align*}
    \mathbb E\left[
        F\delta^j(u)
    \right]
    &=
    \mathbb E\left[
        \langle D^jF,u\rangle_{\mathcal H}
    \right],
    \qquad
    F\in\mathbb D^{1,2}.
\end{align*}
The random variable $\delta^j(u)$ is referred to as the divergence, or
Skorohod integral, of $u$ with respect to the $j$-th coordinate
$B^{j,H}$.
For an $\mathcal H^N$-valued random element $u=(u_1,\ldots,u_N),$
we define $\operatorname{Dom}(\delta)
:=
\left\{
    u:
    u_j\in\operatorname{Dom}(\delta^j),
    \ j=1,\ldots,N
\right\},$
and set $ \delta(u)
    =
    \sum_{j=1}^N\delta^j(u_j).
    \label{eq:divergence-N}$
We shall use the notation
\begin{align}
    \delta(u)
    &=
    \int_0^T
        u_t\,\delta B_t^H
    :=
    \sum_{j=1}^N
    \int_0^T
        u_t^j\,\delta B_t^{j,H},
    \label{eq:skorohod-integral}
\end{align}
and refer to $\delta(u)$ as the divergence, or Skorohod, integral of
$u$ with respect to $B^H$.
We shall also use the tensor product $\mathcal H\otimes\mathcal H$.
For sufficiently regular functions $U,V:[0,T]^2\to\mathbb R$, its inner
product is given by
\begin{align}
    \langle U,V\rangle_{\mathcal H\otimes\mathcal H}
    &=
    \alpha_H^2
    \int_{[0,T]^4}
    U(s_1,s_2)V(t_1,t_2)
    |t_1-s_1|^{2H-2}|t_2-s_2|^{2H-2}
    \,ds_1\,ds_2\,dt_1\,dt_2,
    \label{eq:tensor-H-inner-product}
\end{align}
with $\mathcal H\otimes\mathcal H$ understood as the corresponding
Hilbert space completion.
For the $N$-dimensional setting, we identify $\mathcal H^N\otimes\mathcal H^N
\simeq
(\mathcal H\otimes\mathcal H)^{N\times N},$
with the inner product obtained by summing the corresponding
$\mathcal H\otimes\mathcal H$ inner products over the coordinate indices.
The crucial isometry for the divergence operator gives, whenever
$u,v\in\operatorname{Dom}(\delta)$ and $Du,Dv
\in
L^2(\Omega;\mathcal H^N\otimes\mathcal H^N),$
\begin{align}
    \mathbb E\left[
        \delta(u)\delta(v)
    \right]
    &=
    \mathbb E\left[
        \langle u,v\rangle_{\mathcal H^N}
    \right]
    +
    \mathbb E\left[
        \langle Du,Dv\rangle_
        {\mathcal H^N\otimes\mathcal H^N}
    \right].\label{divergence N isometry}
\end{align}
More generally, Meyer's inequality states that, for every $p>1$, there
exists a constant $C_p>0$, depending only on $p$, such that
\begin{align}
    \mathbb E\left[
        |\delta(u)|^p
    \right]
    &\leq
    C_p
    \left(
        \mathbb E\left[
            \|u\|_{\mathcal H^N}^p
        \right]
        +
        \mathbb E\left[
            \|Du\|_{\mathcal H^N\otimes\mathcal H^N}^p
        \right]
    \right),
    \label{eq:meyers-inequality}
\end{align}
whenever the right-hand side is finite.
It will be useful to control the $\mathcal H^N$-norm by the
$L^2([0,T];\mathbb R^N)$-norm. For $H>\frac12$ and $u\in L^2([0,T];\mathbb R^N),$
we have
\begin{align}
    \|u\|_{\mathcal H^N}
    &\leq
    \|u\|_{|\mathcal H|^N}
    \leq
    b_H
    \|u\|_{L^{1/H}([0,T];\mathbb R^N)}
    \leq
    b_H T^{H-\frac12}
    \|u\|_{L^2([0,T];\mathbb R^N)}.
    \label{eq:norm-bounds-H-L2}
\end{align}
Moreover, as a direct consequence, for $U\in
L^2([0,T];\mathbb R^N)
\otimes
L^2([0,T];\mathbb R^N),$
we have
\begin{align}
    \|U\|_{\mathcal H^N\otimes\mathcal H^N}
    &\leq
    b_H^2T^{2H-1}
    \|U\|_{
        L^2([0,T];\mathbb R^N)
        \otimes
        L^2([0,T];\mathbb R^N)
    }.
    \label{eq:norm-bounds-tensor}
\end{align}
Here, $b_H$ depends only on $H$ and is independent of $T$ and $N$.
\paragraph{Density bounds for fractional SDEs.}
Let $b:\R \times [0,T] \to \R$ be such that there is a strong solution $X^{x_0}$ such that: 
\begin{align*}
    X_t^{x_0}
    =
    x_0
    +\int_0^t b(X_s^{x_0},s)\,ds
    +\sigma B_t^H .
\end{align*}
Furthermore, we define the centered process $ X_t^*(x_0)
    :=
    X_t^{x_0}-\E{X_t^{x_0}} .$
For $t>0$, we denote by $\rho_t^*(x;x_0)$ the transition density of the centered process, i.e. $\P\left(X_t^*(x_0)\in dx\right)
    =
    \rho_t^*(x;x_0)\,dx$.     
Let us start by stating some bounds on the transition density that will be useful in the sequel:
\begin{lemma}\label{lemma::upper lower bounds transition density}{\cite[Proposition 2.11]{Comte2025Nonparametric}}  Let $m\leq \partial_xb(x,t) \leq M$, we then have 
    \begin{align*}
        \frac{\E{|X^{*}_t(x_0)|}}{2\Sigma(M,t)^2} \exp\left( -\frac{x^2}{2\Sigma(m,t)^2}\right) \leq\,\rho^*_t(x;x_0) \leq \frac{\E{|X^{*}_t(x_0)|}}{2\Sigma(m,t)^2} \exp\left( -\frac{x^2}{2\Sigma(M,t)^2}\right),
    \end{align*}
    where 
    \[\Sigma(a,t) ^2:= \alpha_H  \sigma^2\int_0^t \int_0^t |v-u|^{2H-2} \,e^{a (2t-u-v)}dudv >0.\]
\end{lemma}
The next result further removes the dependency on $x_0$ of the previous bound and is proved in Section~\ref{proof::lemma::bounds on first moment X t (x 0)}.
\begin{lemma}\label{lemma::bounds on first moment X t (x 0)}
For every $t\geq 0$ we have for $m\leq \partial_xb(x,t)\leq M$,
\[\sigma^2 t^{2H}e^{2mt}\leq \E{\left|X^*_t(x_0)\right|^2} \leq \sigma^2 t^{2H}e^{2Mt}.\]
Furthermore we have the lower bound
\[
\E{\left|X_t^*(x_0)\right|}
\geq
C
\sigma t^H e^{(5m-4M)t},
\]
with $C=2/(3\sqrt{3}\,C_{\mathrm{BDG}}),$
where $C_{\mathrm{BDG}}$ denotes the constant in the
Burkholder--Davis--Gundy inequality for $p=2$.
\end{lemma}

\subsection{Preliminaries for differential calculus on the space of measures}
\label{section::differential calculus on space of measures}

We start by introducing the following definition:
\begin{definition}
For $N\in\mathbb{N}$, we define the empirical measure map
\[
\begin{aligned}
\mu^N:\mathbb{R}^N\to\mathcal{P}_2(\mathbb{R}),\;
(x_1,\ldots,x_N)\mapsto
\frac{1}{N}\sum_{i=1}^N\delta_{x_i}.
\end{aligned}
\]
Given a function $u:\mathcal{P}_2(\mathbb{R})\to\mathbb{R}$,
we define its empirical projection onto $\mathbb{R}^N$ by $u^N:=u\circ\mu^N,$
or, equivalently,
\[
u^N(x_1,\ldots,x_N)
=u\left(\frac{1}{N}\sum_{i=1}^N\delta_{x_i}\right).
\]
\end{definition}
Accordingly, the drift function of the interacting particle system
in \eqref{N IPS} can be viewed as a function
$b^N:\mathbb{R}^N\to\mathbb{R}^N$, whose $i$-th component is given by
\begin{align}
    \big(b^N(x_1,\ldots,x_N)\big)_i
    :=b\big(x_i,\mu^N(x_1,\ldots,x_N)\big),
    \qquad i=1,\ldots,N. \label{drif reformulation}
\end{align}
To apply tools from Malliavin calculus, we first need to make precise
the meaning of the derivative
\[
\partial_{x_j}b\big(x_i,\mu^N(x_1,\ldots,x_N)\big).
\]
This, in turn, requires introducing a differential calculus on the
Wasserstein space $(\mathcal{P}_2(\mathbb{R}),d_{W_2})$
for functionals $u:\mathcal{P}_2(\mathbb{R})\to\mathbb{R}$. To this end, we will use the notion of differentiability introduced by
P.-L. Lions in his lectures at the Collège de France, which is
thoroughly explained in \cite{CarmonaDelarue2018}. In particular,
\cite[Section 5.2]{CarmonaDelarue2018} will serve as the main reference for
the present section.\\
Lions' approach appears to be natural for our setting by lifting the problem to a Hilbert space by defining
\[
U(X) := u(\mathcal{L}(X)),
\qquad
X \in L^2(\Omega,\mathcal{A},\P),
\]
where $\Omega$ is a Polish space, $\mathcal{A}$ its Borel $\sigma$-algebra, and $\P$ an atom-less probability measure, which has been discussed in greater detail in \cite[Remark 5.26]{CarmonaDelarue2018}. 
This leads to the following notion of differentiability.
\begin{definition}
    We say that $u$ is L-differentiable at $\mu_0$ whenever there exists a random variable $X_0 \in L^2(\Omega)$ with $\mathcal{L}(X_0)= \mu_0$ such that $U$ is Fréchet differentiable at $X_0$. Moreover, we say that $u \in C^1$ whenever $U$ is of class $C^1$ in a neighborhood of $X_0$.
\end{definition}

The gradient $DU[X_0]$ is characterized through the duality relation
\[
U'[X_0](Y)
=
\E{\langle DU[X_0], Y\rangle},
\qquad
\forall Y \in L^2(\Omega).
\]

This definition is in fact unambiguous, in the sense that it does not depend on the particular choice of random variable representing $\mu_0$, as summarized in the following proposition which is a version of \cite[Proposition 5.24]{CarmonaDelarue2018}:

\begin{proposition}
    Let $u$ be L-differentiable at $\mu_0$ and let $X_0 \in L^2(\Omega)$ be a random variable with law $\mu_0$. Then the law of $DU[X_0]$ is independent of the particular choice of $X_0$.
\end{proposition}

This admits the following intrinsic formulation, for whose proof we refer to \cite[Proposition 5.25]{CarmonaDelarue2018}:

\begin{proposition}
    Let $u :\mathcal{P}_2(\R)\to \R$ be of class $C^1$ and let $X\in L^2(\Omega)$ satisfy $\mathcal{L}(X)= \mu$. Then there exists a unique element
    \[
    \xi \in L_{\mu}^2(\R;\R)
    \]
    such that
    \[
    DU[X] = \xi(X),
    \qquad
    \P\text{-a.s.}
    \]
\end{proposition}

The equivalence class $\xi \in L_{\mu}^2(\R;\R)$ can therefore be interpreted as an element of the tangent space
\[
T_{\mu}\mathcal{P}_2(\R)
\simeq
L_{\mu}^2(\R;\R).
\]
The Lions derivative of $u$ at $\mu$ is then identified with this tangent vector and denoted by
\[
\partial_{\mu}u(\mu)=\xi,
\]
or, at the level of representatives, $\partial_{\mu}u(\mu)(v)=\xi(v),
\,
\mu\text{-a.e. } v\in\R.$
For $u\in C^1$ and $X,X_0\in L^2(\Omega)$,
with $X\sim\mu$ and $X_0\sim\mu_0$, we have the following
Taylor-like expansion:
\begin{align}
    u(\mu)
    =\, &u(\mu_0)
    +\mathbb{E}\left[
    \partial_{\mu}u(\mu_0)(X_0)\cdot(X-X_0)
    \right]
    +o\left(\|X-X_0\|_2\right), \label{taylor measure expansion}
\end{align}
where $\cdot$ denotes the inner product in the Hilbert space
$L^2(\Omega,\mathcal{F},\mathbb{P})$, and $\|\cdot\|_2$
denotes the associated norm. 
The next result answers the initial question about the meaning of partial derivatives of the drift function as interpreted in \eqref{drif reformulation}. Its proof is a direct consequence of \eqref{taylor measure expansion} and can be further found \cite[Proposition 5.35]{CarmonaDelarue2018}.

\begin{proposition} \label{partial measure empirical derivatives}
    Let $u^N :\R^N \to \R$ be the empirical projection of the functional $u:\mathcal{P}_2(\R)\to \R$ of class $C^1$.
    Then, for every $i\in\{1,\dots,N\}$,
    \begin{align}
        \partial_{x_i}u^N(x_1,\dots,x_N)
        =
        \frac{1}{N}
        \partial_{\mu}u\bigl(\mu^N(x_1,\dots,x_N)\bigr)(x_i).
    \end{align}
\end{proposition}
Finally, we present some practical computations we will use later on and which proof can be found in Section~\ref{proof:CorollaryL-derivative dual paring}: 
\begin{corollary}\label{L-derivative dual paring}
    Let $\tilde{b}\in C^1(\R\times\mathcal{P}_2(\R))$ and define
    $u:\mathcal{P}_2(\R)\to\R$ by
    $u(\mu):=\langle \tilde{b}(\cdot,\mu),\mu\rangle$.
    Then $u\in C^1(\mathcal{P}_2(\R))$ and
    \[
        \partial_\mu u(\mu)(v)
        =\partial_x \tilde{b}(v,\mu)
        +\int_\R \partial_\mu \tilde{b}(y,\mu)(v)\,d\mu(y).
    \]
    In particular, for $f\in C_b^1(\R)$ and
    $\tilde{u}(\mu):=\langle f\star\mu,\mu\rangle$, we have
    \[
        \partial_\mu \tilde{u}(\mu)(v)=\nabla\bar f\star\mu(v),
    \]
    where $\bar f(x):=f(x)+f(-x)$.
\end{corollary}

\subsection{Propagation of chaos}\label{sec::poc}
The proofs of the results presented in this section can be found in Section~\ref{s: proof prop}. We start by introducing the mean-field coupling:
\begin{align}\label{mean-field coupling}
    \bar{X}^i_t\,=\,\bar{X}^i_0\,+\,\int_0^t b\left(\bar{X}^i_s,\bar{\mu}_s\right) ds\,+\,\sigma\,{B}^{i,H}_t,\,1\leq i \leq N,
\end{align}
which are i.i.d. copies of the mean field process introduced in \eqref{describ::mean field process} such that $\bar{X}_0^i = X_0^{i,N}$.
In this paper, propagation of chaos is understood in the pathwise
$L^q(\Omega;\mathcal{C}([0,T]))$ sense, for $q\geq 2$. More precisely,
for each fixed particle index $i$ we will show that,
\[
\lim_{N\to\infty}
\mathbb{E}\left[
\sup_{t\in[0,T]}
\left|X_t^{i,N}-\bar{X}_t^i\right|^q
\right]=0,
\]
where the convergence rate depends on the concentration of the Wasserstein-1 distance: 
\begin{proposition}\label{concentration W_1 distance}
Let $\Bar{\mu}_t^N := \tfrac{1}{N}\sum_{i=1}^N \delta_{\bar{X}^i_t}$ be the empirical measure of the $N$ i.i.d.\ mean-field coupling described in (\ref{mean-field coupling}) and $\Bar{\mu}_t = \mathcal{L}(\bar{X}_t)$. Under Assumption~\ref{assumption :: regularity drift} and \ref{sub gaussianity assumption} there exist constants $C, \mathfrak{c} > 0$, depending on $\sigma, \lambda, \|\partial_xb\|_{\infty}, T$, such that uniformly for $t\leq T$, for all $z>0$:
\begin{align}
    \mathbb{P}\big(W_1(\Bar{\mu}_t^N, \Bar{\mu}_t) > z \big) \le C \exp\big(- \mathfrak{c} N z^2 \big).
\end{align}
\end{proposition}
\begin{remark}
    It is worth mentioning that this concentration inequality holds true in this generality only for the Wasserstein-1 distance. The implications of this concentration inequality are much more than just improved $L^q$ convergence rates as in Theorem~\ref{Propagation of chaos particles}  but are also an integral part of the change of measure argument introduced in \cite[Theorem 18]{DellaMaestraHoffmann2022} and applied in \cite[Proposition 3.1]{nonparametric_IPS_Podolskij}.  
\end{remark}
\begin{theorem}\label{Propagation of chaos particles}
For all $q\geq 2$, there exists a constant $C_q>0$, independent of $N$, such that, for $1\leq i\leq N$,
\begin{align*}
\sup_{t\leq T}\E{W_1(\mu_t^N,\bar{\mu}_t)^q}
\leq 2^{q} C_T^q C_q N^{-q/2},\quad
\E{\sup_{t\leq T}|X_t^{i,N}-\Bar{X}_t^i|^q}
\leq C_T^{2q} C_q N^{-q/2},
\end{align*}
where
$
C_T=\exp\left(2T(\|\partial_xb\|_\infty+
\|\partial_\mu b\|_\infty)\right).
$
\end{theorem}

\textbf{Propagation of chaos for the Malliavin derivatives.} The Malliavin derivatives of the interacting particle system as well as of the mean-field limit, specifically the \textit{propagation of chaos} of those, are the central tool in \cite{AMORINO2026104857}, in particular in the context of their \textit{Central Limit Theorem}. As the \textit{propagation of chaos} of the Malliavin derivatives is the core result we use to prove Proposition \ref{prop::concentration empirical Gram matrix}, we introduce the results here again with slightly improved rates due to Proposition \ref{concentration W_1 distance}.
Observe that
\begin{align}
    D^j_s \Bar{X}^i_t &= \mathbb{1}_{\{i=j\}}\left(\sigma + \int_s^t \partial_x b(\bar{X}^i_r,\bar{\mu}_r)D_s^j\bar{X}^i_r dr\right),\\
    D_s^jX^{i,N}_t &=\mathbb{1}_{\{i=j\}} \sigma +  \int_s^t \left(\partial_x b(X^{i,N}_r,\mu_r^N)D_s^jX^{i,N}_r +\frac{1}{N}\sum_{k=1}^N \partial_{\mu}b(X^{i,N}_r,\mu_r^N)(X^{k,N}_r) D^j_sX^{k,N}_r\right)dr.
    \label{Malliavin derivative IPS}
\end{align}
The following result is a slight modification of \cite[Theorem 2.2]{AMORINO2026104857}, which only differs by the improved propagation of chaos rate in $N$:

\begin{theorem}{(\textit{Propagation of chaos of the Malliavin derivatives.})}\label{thm::poc Malliavin derivatives} Under Assumptions~\ref{assumption :: regularity drift}-\ref{sub gaussianity assumption}, we have for the same constants $C_q, C_T > 0$ as mentioned in Theorem~\ref{Propagation of chaos particles}:
\begin{enumerate}
    \item 
    $\sup_{s\leq t\leq T}|D_s^{j} X_t^{i,N}| \leq\,\sigma C_T\left( \mathbb{1}_{\{i=j\}}+\frac{1}{N}\right),$
    \item
    $\E{\sup_{0\leq s\leq t\leq T}|D_s^{j} X_t^{i,N}-D_s^{j} \bar{X}_t^{i}|^q}\,\leq\,C_q\left(8T C_T^2L(\partial_x b)\exp(2 T\|\partial_xb\|_{\infty})+\mathcal{O}(\tfrac{1}{\sqrt{N}})\right)^q N^{-q/2}.$
    \end{enumerate}
\end{theorem}

\section{Proofs of Section~\ref{section::Estimating a measure-dependent drift function}}\label{section::proof of main results}

\subsection{Proof of Proposition \ref{prop::concentration empirical Gram matrix}}\label{proof::prop concentration empirical Gram matrix}
Before proving the proposition, let us outline the main idea. To quantify how the empirical Gram matrix $\Psi_N(D)$ concentrates around the mean field one $\Psi(D)$, we establish the bound: 
\[\|\Psi_N-\Psi\|_{\operatorname{op}} \leq U(\mathbf{X}^N)   = U\left(\Phi(\mathbf{X}_0; \mathbf{B}^H)\right),\]
where the composition $U\circ\Phi$, defined in \eqref{definition U} and \eqref{definition:: map initial + Brownian paths to N solution} below, is a function of the initial data $\mathbf{X}_0$ and the paths of the $N$-independent fractional Brownian motions $\mathbf{B}^H = (B^{1,H}_t,\dots,B^{N,H}_t)_{0\leq t\leq T}$. We then rely on Lemma~\ref{bound Malliavin derivative + L constant}, which will allow us to
separate the concentration effects stemming from the initial data $\mathbf{X}_0$ and the (fractional) Brownian paths $\mathbf{B}^H$.
Finally we can then deduce the desired concentration inequality by applying Lemma~\ref{concentration Malliavin}. 
\\[1ex]
Before starting with the main proof of this section we  introduce some notation beforehand.

 Let $U_t:\R^N \to \R_+,\,0\leq t\leq T$ be defined by
  \begin{align}U_t(\mathbf{x}) := \|\Psi(\mathbf{x}) - {\Psi}_t\|_{F},\quad\,\Psi_{k\ell}(\mathbf{x}) = \langle \psi_k(\cdot,\mu^N(\mathbf{x}))\psi_{\ell}(\cdot,\mu^N(\mathbf{x})),\mu^N(\mathbf{x}) \rangle, \label{def::U_t and Psi(x)}
  \end{align}
    with $\Psi_t$ as the time snapshot of the mean field Gram matrix $\left({\Psi}_t\right)_{k\ell} = \langle \psi_k(\cdot, \bar{\mu}_t)\psi_\ell(\cdot, \bar{\mu}_t),\bar{\mu}_t \rangle,$
  such that
  \[\quad\frac{1}{T}\int_0^T{\Psi}_t  dt= {\Psi}(D),\]
  $\mu^N(\mathbf{x}) = \frac{1}{N} \sum_{i=1}^N \delta_{x_i}$ and $\|\cdot\|_F$ denotes the Frobenius  norm.
  Furthermore we define $U: \mathcal{C}([0,T];\R^N)\to \R_{+}$ by
  \begin{align}
      U(\gamma) :=\,\frac{1}{T}\int_0^T  U_t(\gamma(t))dt, \label{definition U}
  \end{align}
  and the solution map $\Phi : \R^N \to \left( \Omega,\mathcal{C}([0,T];\R^N)\right)$ by:
  \begin{align}      \Phi_t(\mathbf{x}_0)\,:=\,\mathbf{X}_t^N(\mathbf{x}_0)\, = \,\mathbf{x}_0 + \int_0^t b^N(\mathbf{X}^N_s(\mathbf{x})) ds + \sigma d\mathbf{B}_t^N, \label{definition:: map initial + Brownian paths to N solution}
  \end{align}
  $b^N(\mathbf{x}) = (b(x_1,\mu^N(\mathbf{x})),\dots, b(x_N,\mu^N(\mathbf{x})))$, which maps the initial condition $\mathbf{X}_0 = \mathbf{x_0}$ onto the solution in the path-space of the N dimensional interacting particle system described in \eqref{N IPS}.
   Notice that by interpreting the difference as a Bochner-integral, we can bound
   \begin{align*}
       \|\Psi^N - {\Psi} \|_{op} \leq \frac{1}{T}\int_0^T \|\Psi(\mathbf{X}^N_t)- {\Psi}_t\|_{F}\,dt = \frac{1}{T}\int_0^T U_t(\mathbf{X}^N_t) dt = U(\Phi(\mathbf{X}_0)).
   \end{align*}
\begin{lemma}\label{bound Malliavin derivative + L constant}
Under the Assumptions~\ref{assumption :: regularity drift}-\ref{sub gaussianity assumption} we have that,
\[
\begin{aligned}
\textnormal{(i)}\quad &
\|U(\Phi(\cdot))\|_{\mathrm{Lip}}
\leq
C_T\,L(D)\,N^{-1/2},
\\[2mm]
\textnormal{(ii)}\quad &
\|D U(\Phi(\mathbf{x}))\|_{\mathcal{H}^N}
\leq
\sqrt{2}\,\sigma\,C_T\,T^{H}\,L(D)\,N^{-1/2},
\qquad \forall\,\mathbf{x}\in\mathbb{R}^N,
\\[2mm]
\textnormal{(iii)}\quad &
\mathbb{E}\!\left[U(\Phi(\mathbf{X}_0))\right]
\leq 2\sqrt{C_2}
C_T\,L(D)\,N^{-1/2},
\end{aligned}
\]
where $C_T = \exp(2T(\|\partial_xb\|_{\infty}+\|\partial_\mu b\|_{\infty}))$ and $C_2 = C_q,\,q=2$ is the moment-dependent constant from Theorem~\ref{Propagation of chaos particles}
\end{lemma}
The proof can be found in Section~\ref{proof::bound Malliavin derivative + L constant}.
\begin{proof}{(Proposition \ref{prop::concentration empirical Gram matrix}.)}
   As for any fixed initial condition $\mathbf{x}\in \R^N$ we have by Lemma \ref{bound Malliavin derivative + L constant} (ii) that $U(\Phi(\mathbf{x})) \in \mathbb{D}^{1,2}$ and
   \[\|DU(\Phi(\mathbf{x}))\|_{\mathcal{H}^N} \leq\,\sqrt{2}\sigma\,C_T\,T^H L(D)N^{-1/2}.\]
    Applying Lemma \ref{concentration Malliavin} while conditioning on the initial data $\F_0 := \sigma(\mathbf{X}_0)$ yields
    \begin{align}
        \E{e^{\theta\, U(\Phi(\mathbf{X}_0))}|\mathcal{F}_0} 
        \,\leq \,\E{\exp\left(\theta\, \E{U(\Phi(\mathbf{X}_0))| \F_0} +\frac{ \theta^2 2\sigma^2C_T^2 T^{2H} L^2(D) N^{-1}}{2}\right)}.\label{conditional concentration}
    \end{align}
Again, by Lemma \ref{bound Malliavin derivative + L constant} (i), the (non-random) map
\[
\mathbf{x}\mapsto \E{U(\Phi(\mathbf{x}))\mid \F_0}
\]
is Lipschitz continuous. Combining this with Assumption \ref{sub gaussianity assumption}, which ensures that \(\mathbf{X}_0\) is a vector of \(N\) i.i.d. sub-Gaussian random variables, we can apply a standard concentration inequality (see for example \cite[Equation~(1.3)]{Varvenne2019}) to obtain
\begin{align}
    \E{e^{\theta\E{U(\Phi(\mathbf{X}_0))| \F_0}}}\,\leq\, \exp\left(\theta\, \E{U(\Phi(\mathbf{X}^N_0))} + \frac{\theta^2 \lambda^2 C^2_TL^2(D) N^{-1}}{2}\right). \label{Lipschitz concentration bound}
\end{align}
    This finally yields, by combining (\ref{conditional concentration}) and (\ref{Lipschitz concentration bound}), to
   \begin{align*}\E{\exp(\theta U(\Phi(\mathbf{X}_0))}&\,=\,\E{\E{\exp(\theta U(\Phi(\mathbf{X}_0))| \F_0}}  \\
    &\,\leq\,e^{\tfrac{1}{2}\theta^2 \sigma^2C_T^2 T^{2H} L^2(D) N^{-1}}\, \E{\exp\left({\theta\, \E{U(\Phi(\mathbf{X}_0))| \F_0}}\right)}\\
    &\,\leq\,e^{\tfrac{1}{2}\theta^2 \sigma^2C_T^2 T^{2H} L^2(D) N^{-1}}\exp\left(\theta\, \E{U(\Phi(\mathbf{X}^N_0))} + \frac{\theta^2 \lambda^2 C_T^2L^2(D) N^{-1}}{2}\right)\\
    &\,=\,\exp\left(\theta\, \E{U(\Phi(\mathbf{X}_0))} + \frac{\theta^2 C_T^2L^2(D)N^{-1}(2 \sigma^2 T^{2H}+\lambda^2)}{2}\right).
    \end{align*}

   A standard Chernoff type bound (see \cite{Varvenne2019}, Theorem 2.5) now gives us for $r >0$,
   \begin{align}
       \P\left(U(\mathbf{X}_0) - \E{U(\mathbf{X}_0)} > r\right)\,\leq\,\exp\left(- \frac{r^2N}{2C^2_TL^2(D)(T^{2H}\sigma^2+\lambda^2)} \right). \label{exponential contectration ineq 1}
   \end{align}
   To conclude how (\ref{exponential contectration ineq 1}) implies the final result we bound
     \begin{align*}
        \|I_D-\Psi^{-1/2}\Psi_N\Psi^{-1/2}\|_{op}&= \|\Psi^{-1/2}\Psi \Psi^{-1/2}-\Psi^{-1/2}\Psi_N\Psi^{-1/2}\|_{op}\\
        &=\|\Psi^{-1/2}(\Psi-\Psi_N)\Psi^{-1/2}\|_{op}\\
        &\leq\|\Psi^{-1}\|_{op}\|\Psi-\Psi_N\|_{F}
        \leq\|\Psi^{-1}\|_{op}\frac{1}{T}\int_0^T\|\Psi(t)-\Psi_N(t)\|_{F}\,dt\\
        &=\|\Psi^{-1}\|_{op}U(\Phi(\mathbf{X}_0)).
    \end{align*}
   We finally conclude by centering:
    \begin{align}
    &\P\left(\|{\Psi}^{-1/2}\Psi_N{\Psi}^{-1/2}-I_D\|_{op}>\tfrac{1}{2}\right)
    \leq
    \P\left( U(\Phi(\mathbf{X}_0)) >\frac{1}{2\|{\Psi}^{-1}\|_{op}}\right)\notag
    \\
    &\quad\leq \P\left( U(\Phi(\mathbf{X}_0))-\E{U(\Phi(\mathbf{X}_0))} >\frac{1-2\E{U(\Phi(\mathbf{X}_0))}\|{\Psi}^{-1}\|_{op}}{2\|{\Psi}^{-1}\|_{op}}\right)\notag
    \\
    &\quad\leq \P\left( U(\Phi(\mathbf{X}_0))-\E{U(\Phi(\mathbf{X}_0))} >\frac{1}{4\|{\Psi}^{-1}\|_{op}}\right) \label{ineq::centering concentration}
    \\
    &\quad\leq
    \exp\left(-\frac{N}{32C_T^2(2\sigma^2 T^{2H}+\lambda^2)L^2(D)\|{\Psi}(D)^{-1}\|_{op}^2}\right).\notag
    \end{align}
    Here the inequality in (\ref{ineq::centering concentration}) follows from
\ref{bound Malliavin derivative + L constant}(iii) and Assumption \ref{ass::growth D Gram matrix}, as: 
\[\|{\Psi}^{-1}\|_{op} \E{U(\Phi(\mathbf{X}_0))} \leq 2\sqrt{C_2}C_T \frac{L(D)\|{\Psi}(D)^{-1}\|_{op}}{\sqrt{N}} \leq \sqrt{4C_2}C_T C^{-1}_{\eta,T}\log(N)^{-1/2}. \]
Recall the definition of $C_{\eta,T}$ given in (\ref{def::C eta T}), so that we have
$C_T C^{-1}_{\eta,T} = \left(4 \sqrt{2\eta((\lambda^2 + 2\sigma^2 T^{2H})\lor 1)}\right)^{-1} \geq \tfrac{1}{4}$
and, therefore,
\begin{align*}
    1-2\E{U(\Phi(\mathbf{X}_0))\|}{\Psi}^{-1}\|_{op} \geq 1-\frac{\sqrt{4C_2}}{2\sqrt{\log(N)}} \geq \frac{1}{2},
\end{align*}
as long $N \geq \exp(4C_2)$.
The second point follows now by \eqref{bound operator norm empirical mean field} as for $\omega \in \Omega_N(D)$ we have together with Assumption~\ref{ass::growth D Gram matrix} that
\[L(D)^2 \|\Psi_N(D)^{-1}(\omega) \leq 4 L(D)^2\|\Psi(D)^{-1}\|_{\mathrm{op}}^2 \leq C_{\eta,T}^{-2} \frac{N}{\log(N)},\]
hence $\Omega_N(D) \subset \Lambda_N(D)$ and therefore
\[\mathbb{\mathbb{P}}(\Lambda_N(D)^c) \leq \mathbb{\mathbb{P}}(\Omega_N(D)^c) \leq \exp(-\eta \log(N)) = N^{-\eta}.\]
\end{proof}
\subsection{Proof of Theorem \ref{consitency regularized estimator}}
Before we arrive at the proof of the main result of this section we will rely on a couple of technical results:

\begin{proposition}\label{collection of bounds composition 1}
    Under Assumptions~\ref{assumption :: regularity drift}-\ref{ass::basis functions} there exist constants $c,C>0$ independent of $N$ such that the following estimates hold :
\[
\begin{aligned}
\text{(i)}\quad
&\sup_{t\leq T}\E{\left|
\psi_k(X_t^{i,N},\mu_t^N)
- \psi_k(\bar{X}_t^{i},\bar{\mu}_t)
\right|^2}
\leq C
\left(
\|\partial_x\psi_k\|_{\infty}^2
+\|\partial_\mu\psi_k\|_{\infty}^2
\right)N^{-1},
\\[2mm]
\text{(ii)}\quad
&\sup_{s\leq t\leq T}\E{\left|
D_s^i\!\left(\psi_k(X_t^{i,N},\mu_t^N)\right)
- D_s^i\!\left(\psi_k(\bar{X}_t^{i},\bar{\mu}_t)\right)
\right|^2}\leq
C
\left(
\|\partial_x\psi_k\|_{\infty}^2
+\|\partial_\mu\psi_k\|_{\infty}^2
+L_k^2
\right)N^{-1},
\\[2mm]
\text{(iii)}\quad
&\sup_{s\leq t\leq T}\left|
D_s^i\!\left(\psi_k(\bar{X}_t^i,\bar{\mu}_t)\right)
\right|
\leq
c\|\partial_x\psi_k\|_{\infty},\quad
\sup_{s\leq t\leq T}\left|
D_s^i\!\left(\psi_k(X_t^{i,N},\mu_t^N)\right)
\right|
\leq
c\left(
\|\partial_x\psi_k\|_{\infty}
+N^{-1}\|\partial_\mu\psi_k\|_{\infty}
\right),
\\[2mm]
\text{(iv)}\quad
&\sup_{s\leq t\leq T}\left|
D_s^j\!\left(\psi_k(X_t^{i,N},\mu_t^N)\right)
\right|
\leq
c\left(
\|\partial_x\psi_k\|_{\infty}
+\|\partial_\mu\psi_k\|_{\infty}
\right)N^{-1},
\qquad j\neq i.
\end{aligned}
\]
\end{proposition}

The proof can be found in Section~\ref{proof::proposition collection of bounds composition 1}.

\begin{lemma}\label{decomposition trace 1}
For
\begin{align*}
    (e_N)_k
    :=
    \frac{\sigma}{NT}
    \sum_{i=1}^N
    \int_0^T
    \psi_k(X_t^{i,N},\mu_t^N)\,\delta B_t^{i,H},
\end{align*}
we have under Assumption~\ref{assumption :: regularity drift}-\ref{ass::basis functions} that
\begin{align*}
    \E{(e_N)_k(e_N)_\ell}
    =
    \frac{(\Psi_\sigma)_{k\ell}}{NT^2}
    +
    \frac{\sigma^2}{N T^2} \frac{P_{k\ell}}{\sqrt{N}},
\end{align*}
where $P_{k\ell}=P_{k\ell}(N,T)$ satisfies
\begin{align*}
    |P_{k\ell}| \leq 
T^{2H}(M_{k\ell} + M_{\ell k} )
+
T^{4H}(M'_{k\ell} + M'_{\ell k}),
\end{align*}
with
\begin{align}
    M_{k\ell}
    &:=
    \|\psi_k\|_\infty
    \left(
        \|\partial_x\psi_\ell\|_\infty
        +
        \|\partial_\mu\psi_\ell\|_\infty
    \right),
    \label{eq:Mkl}
\end{align}
and
\begin{align}
    M'_{k\ell}
    :=
        \|\partial_x\psi_k\|_\infty
    \left(
        \|\partial_x\psi_\ell\|_\infty
        +
        \|\partial_\mu\psi_\ell\|_\infty
        +
        L_\ell
    \right),
    \label{eq:Mkl-prime}
\end{align}
where $L_{\ell}$ is the constant from Assumption~\ref{ass::basis functions}.
\end{lemma}
The proof of this result can be found in Section~\ref{proof::decomposition trace 1}.
\begin{lemma} \label{lemma:: 4 th moment bound e N}
Under Assumptions~\ref{assumption :: regularity drift}--\ref{ass::basis functions},
there exists a constant $C>0$, independent of $N$, such that
\begin{align*}
    \E{\|e_N\|^4}
    \leq
    C\,\frac{\sigma^4}{N^2T^4}
    D\left(
        T^{2H}\, \sum_{k=1}^D \|\psi_{k}\|^2_{\infty}+T^{4H}\, \sum_{k=1}^D \|\partial_x\psi_{k}\|^2_{\infty}
    \right)^2.
\end{align*}
\end{lemma}
The proof of this result can be found in Section~\ref{proof::lemma 4 th moment bound e N}.
\begin{proof}{(Theorem \ref{consitency regularized estimator}.)}
We remind ourselves of the empirical projection of the drift:
\begin{align}
    \Pi_N^{(D)} \,b:=\arg\min_{f\in S^D}\|f-b\|_N^2,\label{def:: empirical projection}
\end{align}
and decompose the empirical mean squared error as
\begin{align*}
\E{\left\|\widetilde b^{(D)}_N-b\right\|_N^2}
&\lesssim
\E{\left\|\Pi_N^{(D)} b-b\right\|_N^2}
+
\E{\left\|\widetilde b^{(D)}_N-\Pi_N^{(D)} b\right\|_N^2}.
\end{align*}
Splitting the second term according to $\Lambda_N(D)$ and $\Omega_N(D)$ gives
\begin{align*}
\E{\left\|\widetilde b^{(D)}_N-b\right\|_N^2}
\lesssim{}&
\underbrace{\E{\left\|\Pi_N^{(D)} b-b\right\|_N^2}}_{\text{bias}}
+
\underbrace{\E{\left\|\widetilde b^{(D)}_N-\Pi_N^{(D)} b\right\|_N^2
\mathbb{1}_{\Lambda_N(D)^c}}}_{\mathrm{I}}
\\
&+
\underbrace{\E{\left\|\widetilde b^{(D)}_N-\Pi^{(D)}_N b\right\|_N^2
\mathbb{1}_{\Lambda_N(D)\cap\Omega_N(D)}}}_{\mathrm{II}}
+
\underbrace{\E{\left\|\widetilde b^{(D)}_N-\Pi_N^{(D)} b\right\|_N^2
\mathbb{1}_{\Lambda_N(D)\cap\Omega_N(D)^c}}}_{\mathrm{III}}.
\end{align*}

\noindent
(I): Since $\widetilde b^{(D)}_N=0$ on $\Lambda_N(D)^c$ and $\Pi_N^{(D)}b$ is the orthogonal projection with respect to the empirical norm,
\begin{align*}
\E{\left\|\Pi_N^{(D)} b\right\|_N^2\mathbb{1}_{\Lambda_N(D)^c}}
&\leq
\|b\|_\infty^2\P(\Lambda_N(D)^c)
\lesssim
\|b\|_\infty^2N^{-\eta},
\end{align*}
where the last bound follows from Proposition~\ref{prop::concentration empirical Gram matrix}, point 2.\\
\noindent
(II): On $\Omega_N(D)$, we have
\[
\|f\|_N^2\leq 2\|f\|_{\bar{\mu}},
\qquad \forall f\in S^D.
\]
Furthermore, we recall that
\[
\widetilde b^{(D)}_N-\Pi_N^{(D)} b=\Psi_N(D)^{-1}e_N.
\]
Therefore,
\begin{align*}
\E{\left\|\widetilde b^{(D)}_N-\Pi_N^{(D)}\right\|_N^2
\mathbb{1}_{\Lambda_N(D)\cap\Omega_N(D)}}
&\leq
2\E{e_N^T\Psi(D)^{-1}e_N}
\\
&=
\frac{\sigma^2}{NT^2}
\operatorname{trace}\left(\Psi(D)^{-1}\Psi_\sigma\right)
+
\frac{\sigma^2}{NT^2}
\frac{\operatorname{trace}\left(\Psi^{-1}P\right)}{\sqrt{N}},
\end{align*}
where the last equality follows from Lemma
\ref{decomposition trace 1}, with
$P=P(D,N,T)=(P_{k\ell}(N,T))_{1\leq k,\ell\leq D}\in\mathbb{R}^{D\times D}$.
By the established bound on $P_{k\ell}$, we can bound the Frobenius norm as
\begin{align*}
\|P\|_F
=
\sqrt{\sum_{k,\ell}P_{k,\ell}^2}
\lesssim
\left(
T^{2H}L(D)+T^{4H}R(D)
\right)= L(D)
\left(
T^{2H}+T^{4H}\rho(D)
\right),
\end{align*}
where
\(
\rho(D):=\frac{R(D)}{L(D)}.
\)
Consequently,
\begin{align*}
\operatorname{trace}(\Psi(D)^{-1}P)
&\leq
\|\Psi^{-1}(D)\|_F\|P\|_F
\\
&\leq
\sqrt D\,\|\Psi(D)^{-1}\|_{\mathrm{op}}\|P\|_F
\\
&\lesssim
\sqrt D\,
\|\Psi(D)^{-1}\|_{\mathrm{op}}
L(D)
\left(
T^{2H}+T^{4H}\rho(D)
\right).
\end{align*}
Under the stability assumption
(Assumption \ref{ass::growth D Gram matrix}), $L^2(D)\|\Psi^{-1}(D)\|_{\mathrm{op}}^2\lesssim N,$
and hence
\begin{align*}
\frac{\operatorname{trace}\left(\Psi(D)^{-1}P\right)}{\sqrt{N}}
&\lesssim \sqrt{D}
\left(
T^{2H-2}
+
T^{4H-2}\rho(D)
\right).
\end{align*}
Thus,
\begin{align*}
\E{\|\hat b_N-\Pi^N b\|_N^2
\mathbb{1}_{\Lambda_N\cap\Omega_N}}
\lesssim{}
\frac{1}{NT^2}
\operatorname{trace}\left(\Psi^{-1}\Psi_\sigma\right)
+
\frac{\sigma^2\sqrt D}{N}
\left(
T^{2H-2}
+
T^{4H-2}\rho(D)
\right).
\end{align*}

\noindent
(III): Finally, by Cauchy--Schwarz,
\begin{align*}
\E{\left\|\widetilde b^{(D)}_N-\Pi^N b\right\|_N^2
\mathbb{1}_{\Lambda_N(D)\cap\Omega_N(D)^c}}\leq
\E{
\left\|\Psi_N(D)^{-1}\right\|_{\mathrm{op}}^2
\mathbb{1}_{\Lambda_N(D)}
\|e_N\|^4
}^{1/2}
\P(\Omega_N(D)^c)^{1/2}.
\end{align*}
On $\Lambda_N(D)$, the growth condition $\|\Psi_N(D)^{-1}\|_{\mathrm{op}}^2L^2(D)\lesssim N$
implies $\|\Psi_N^{-1}(D)\|_{\mathrm{op}}
\lesssim
\sqrt N/L(D).$
Together with Proposition~\ref{prop::concentration empirical Gram matrix} and the fourth-moment estimate in Lemma~\ref{lemma:: 4 th moment bound e N}, we get
\begin{align}
\E{\left\|\widetilde b^{(D)}_N-\Pi^N b\right\|_N^2
\mathbb{1}_{\Lambda_N(D)\cap\Omega_N(D)^c}}
&\lesssim
\frac{\sqrt{N}}{L(D)}
\E{\|e_N\|^4}^{1/2}
\P(\Omega_N(D)^c)^{1/2}\notag
\\
&\lesssim
\frac{\sigma^2}{\sqrt{N}L(D)}
\sqrt{D}
\left(
T^{2H-2}\sum_{k=1}^D\|\psi_k\|_\infty^2
+
T^{4H-2}\sum_{k=1}^D
\|\partial_x\psi_k\|_\infty^2
\right)
N^{-\eta/2}\notag
\\
&\lesssim
 \frac{\sigma^2}{N^{(\eta+1)/2}T^2}
\sqrt{D}\left(
T^{2H}
+ \rho(D)
T^{4H}
\right), \label{ineq:: estimator minus projection on Omega N c}
\end{align}
where we have used
\begin{align*}
    \sum_{k=1}^D\|\psi_k\|_\infty^2 \lesssim L(D),\quad
     \sum_{k=1}^D\|\partial_x\psi_k\|_\infty^2 \lesssim R(D).
\end{align*}

Combining the above estimates for (I)--(III) yields
\begin{align*}
\E{\left\|\widetilde b_N^{(D)}-b\right\|_N^2}
\lesssim{}&
\E{\left\|\Pi_N^{(D)}b-b\right\|_N^2}
+
\|b\|_\infty^2N^{-\eta}+
\frac{1}{NT^2}
\operatorname{tr}\left(\Psi(D)^{-1}\Psi_\sigma\right)
\\
&+
\left(1+ N^{(\eta-1)/2}\right)\frac{\sigma^2\sqrt D}{N}
\left(
T^{2H-2}
+
T^{4H-2}\rho(D)
\right).
\end{align*}
Since $\eta\geq 4$ the claim follows.
\end{proof}
\subsection{Proof of Proposition~\ref{prop::upper bound variance term}}
\begin{proof}

We start with a computation presented in \cite[Remark~3.6]{Comte2021}:
\begin{align}
   \operatorname{trace}\left({\Psi}(D)^{-1}{\Psi}_{\sigma} \right)
    &= \operatorname{trace}\left({\Psi}(D)^{-1/2}{\Psi}_{\sigma}{\Psi}(D)^{-1/2} \right)
    \leq D \left\|{\Psi}(D)^{-1/2}{\Psi}_{\sigma}{\Psi(D)}^{-1/2}\right\|_{\operatorname{op}}
   \notag\\
    &=\sigma^2 D\sup_{f\in \mathcal{S}^D:\|f\|_{\bar\mu}=1}
    \E{\left(\int_0^T f\left(\Bar{X}_t,\Bar{\mu}_t\right)\delta B_t^H \right)^2}.
     \label{Variance bound 1/3}
\end{align}

By Meyer's inequality in \eqref{eq:meyers-inequality} and the equalities \eqref{eq:norm-bounds-H-L2} and \eqref{eq:norm-bounds-tensor} we have
    \begin{align}
    \E{\left(\int_0^T f(\Bar{X}_t,\Bar{\mu}_t)\delta B_t^H \right)^2}
    &\lesssim
    T^{2H-1} 
    \E{\int_0^T f(\Bar{X}_t,\Bar{\mu}_t)^2dt}
    +
    T^{4H-2}
    \E{\int_0^T\int_0^T
    D_sf(\Bar{X}_t,\Bar{\mu}_t)^2\,dsdt }\notag\\
    &\lesssim T^{2H}\,\|f\|^2_{\bar{\mu}}\,+\,T^{4H} \|\partial_x f\|^2_{\bar{\mu}},\label{Variance bound 2/3}
\end{align}
where we have also used Theorem~\ref{thm::poc Malliavin derivatives}, which gave us:
\begin{align*}
    T^{4H-2}
    \E{\int_0^T\int_0^T
    D_sf(\Bar{X}_t,\Bar{\mu}_t)^2\,dsdt } &= T^{4H-2}
    \E{\int_0^T
    \partial_xf(\Bar{X}_t,\Bar{\mu}_t)^2 \left(\int_0^T \left(D_s\Bar{X}_t\right)^2\,ds\right)dt }\\
    &\leq T^{4H} \sup_{s\leq t}|D_s\Bar{X}_t|^2 \E{\frac{1}{T}\int_0^T\partial_xf(\Bar{X}_t,\Bar{\mu}_t)^2 dt } \\
    &\leq T^{4H} \sigma^2 c_T^2 \|\partial_xf\|^2_{\bar{\mu}}.
\end{align*}
It remains to control the derivative contribution, for which we define the positive definite matrix $\Psi'_{\sigma} \in \R^{D\times D}$ by:
\[(\Psi'_{\sigma})_{k\ell} := \frac1T\int_0^T\int_{\R}
\partial_x\psi_k(x,\bar\mu_t)
\partial_x\psi_\ell(x,\bar\mu_t)
\,\bar\mu_t(dx)\,dt.\]
We can now write similarly as before
\begin{align}
   \sup_{f\in \mathcal{S}^D:\|f\|_{\bar\mu}=1}\|\partial_xf\|^2_{\bar{\mu}} = \|\Psi^{-1/2} \Psi'_{\sigma} \Psi^{-1/2}\|_{\operatorname{op}}\leq  \|\Psi(D)^{-1/2}\|^2_{\operatorname{op}} \|\Psi'_{\sigma} \|_{\operatorname{op}}\notag \\
   \leq \|\Psi(D)^{-1}\|_{\operatorname{op}} \operatorname{tr}(\Psi'_{\sigma}) \leq \|\Psi(D)^{-1}\|_{\operatorname{op}} \sum_{k=1}^D \|\partial_x\psi_k\|^2_{\infty}, \label{Variance bound 3/3}
\end{align}
where we could bound the operator norm by its trace due to the fact that all eigenvalues of positive definite matrices are positive:
\[\|\Psi'_{\sigma}\|_{\operatorname{op}} = \lambda_{\max} (\Psi'_{\sigma}) \leq \sum_{k=1}^D \lambda_k(\Psi'_{\sigma}) = \operatorname{tr}(\Psi'_{\sigma}).\]

Combining now \eqref{Variance bound 1/3}, \eqref{Variance bound 2/3} and \eqref{Variance bound 3/3} yields:
\[\operatorname{trace}\left({\Psi}(D)^{-1}{\Psi}_{\sigma} \right) \lesssim \sigma^2 D \left(  T^{2H} + T^{4H}\|\Psi^{-1}(D)\|_{\operatorname{op}}\sum_{k=1}^D \|\partial_x\psi_k\|^2_{\infty}\right) . \]
\end{proof}

\section{Proofs of Section~\ref{section:: interaction potential}}{\label{s: proof interaction}}

\subsection{Proof of Proposition~\ref{prop::bounds L(D),R(D)}}
\label{proof::prop::bounds L(D),R(D)}
\begin{proof}
For
$
\psi_k(x,\mu)=(e_k\star\mu)(x),
$
we have
\begin{align}
    \partial_x\psi_k(x,\mu)
    &= (e_k'\star\mu)(x),
    &
    \partial_\mu\psi_k(x,\mu)(v)
    &= -e_k'(x-v),\notag\\
    \partial_{xx}\psi_k(x,\mu)
    &= (e_k''\star\mu)(x),
    &
    \partial_x\partial_\mu\psi_k(x,\mu)(v)
    &= -e_k''(x-v).\label{identities partial derivatives psi k}
\end{align}
Moreover,
\[
    \|e_k\|_\infty
    =\frac{1}{\sqrt{2\pi}},
    \qquad
    \|e_k'\|_\infty
    =\frac{|k|}{\sqrt{2\pi}},
    \qquad
    \|e_k''\|_\infty
    =\frac{|k|^2}{\sqrt{2\pi}}.
\]
Since the supremum is taken over both arguments, these bounds
are attained by choosing a Dirac measure. Consequently,
\begin{align*}
    L^2(D) = 16
    \left(\sum_{|k|\leq D}\|e_k\|_\infty^2\right)
    \left(\sum_{|k|\leq D}\|e_k'\|_\infty^2\right)
    \notag
    =
    \frac{16}{(2\pi)^2}
    \left(\sum_{|k|\leq D}1\right)
    \left(\sum_{|k|\leq D}|k|^2\right) = 16\frac{D(D+1)(2D+1)^2}{3(2\pi)^2}.
\end{align*}
Since for $D\geq 2$, we have
$
    4D^4
    \leq D(D+1)(2D+1)^2
    \leq \frac{75}{8}D^4,
$
we finally have,
\begin{align*}
    \frac{16}{3\pi^2}D^4
    \leq L^2(D)
    \leq \frac{50}{3\pi^2}D^4.
\end{align*}
Recall the role of $L_k$ in Assumption~\ref{ass::basis functions}. By
\begin{align}
|\partial_x\psi_k(y,\nu)-\partial_x\psi_k(x,\mu)|&\leq |(e_k'\star\nu)(y)-(e_k'\star\nu)(x)|
  + |(e_k'\star\nu)(x)-(e_k'\star\mu)(x)|\notag\\
&\leq \|e_k''\|_\infty |y-x|
  + \|e_k''\|_\infty W_1(\mu,\nu)\leq \|e_k''\|_\infty
  \big(|y-x|+W_1(\mu,\nu)\big),\label{eq::Lipschitz partial fourier basis}
\end{align}
we can choose $L_k = \|e_k''\|_\infty$ and so, for \(D>1\), we obtain
\begin{align*}
    R^2(D)
    \asymp
    \left(\sum_{|k|\leq D}\|e_k'\|_\infty^2\right)
    \left(\sum_{|k|\leq D}\|e_k''\|_\infty^2\right)
    \notag
    =
    \frac{1}{(2\pi)^2}
    \left(\sum_{|k|\leq D}|k|^2\right)
    \left(\sum_{|k|\leq D}|k|^4\right)
    \asymp D^8.
\end{align*}
The proof is therefore concluded.
\end{proof}

\subsection{Proof of Lemma~\ref{lemma::upper lower bound star norm}}
{\label{proof::lemma::upper lower bound star norm}}

In order to prove Lemma~\ref{lemma::upper lower bound star norm} we will need upper and lower bounds on the density of the mean field measure:

\begin{lemma}\label{lemma::upper and lower Gaussian bounds mean field density}
Under Assumptions~\ref{ass::upper lower bound varphi} and \ref{ass::initial_distribution}, we have for the density of the mean-field measure $x\mapsto\bar{\mu}_t(x)$ for every $t\in[0,T]$,
    \begin{align*}
          \underline{a}(\sigma,t,m,M)\left(\rho_0 \star  \mathcal{N}\left(
                0,\tfrac{\Sigma(m,t)^2}{2}
            \right)\right)(x)
        \leq \bar{\mu}_t(x)\leq  \overline{A}(\sigma,t,m,M)\left(\rho_0 \star  \mathcal{N}\left(
                0,2\Sigma(M,t)^2
            \right)\right)(x),
        \label{eq:Gaussian-bounds-mean-field-density}
    \end{align*}
where
    \begin{align*}
        \underline{a}(\sigma,t,m,M)&:=
        \frac{C\sqrt{\pi}}{2}
        \exp\!\left\{
        t\bigl(5m-4M+m\wedge0-2(M\vee0)\bigr)
        -\frac{\|\varphi\|_\infty^2}{\sigma^2}
        t^{2-2H}e^{-2t(m\wedge0)}
        \right\},\\
        \overline{A}(\sigma,t,m,M)&:=
        \sqrt{\pi}
        \exp\!\left\{
        t\bigl(M+M\vee0-2(m\wedge0)\bigr)
        +\frac{\|\varphi\|_\infty^2}{2\sigma^2}
        t^{2-2H}e^{-2t(M\wedge0)}
        \right\} .
    \end{align*}
\end{lemma}
The proof of this result can be found in Section~\ref{proof::lemma::upper and lower Gaussian bounds mean field density}.
\begin{proof}(Lemma \ref{lemma::upper lower bound star norm}.)
Set $g_t:=f\star\bar{\mu}_t.$
By the periodicity of $f$, the function $g_t$ is periodic. We start from
\begin{align*}
    \|f\|_\star^2
    =\frac{1}{T}\int_0^T
    \int_{\mathbb R} g_t^2(x)\,\bar{\mu}_t(x)\,dx\,dt.
\end{align*}

By Lemma~\ref{lemma::upper and lower Gaussian bounds mean field density},
\[
\bar{\mu}_t(x)
\geq \underline{a}(\sigma,t,m,M) (\rho_0 \star  \mathcal{N}\left(
        0,\tfrac{\Sigma(m,t)^2}{2}
    \right)(x).
\]
Recall that $c_{\rho_0}= \min_{x\in [-\pi,+\pi]}\rho_0(x)$. For the convolution we have for $x \in [-\pi, +\pi]$:
\begin{align*}
    (\rho_0 \star  \mathcal{N}\left(
        0,\tfrac{\Sigma(m,t)^2}{2}
    \right)(x)
    &= \int_{\mathbb{R}}  \mathcal{N}\left(
        0,\tfrac{\Sigma(m,t)^2}{2}
    \right)(x-y)\rho_0(y)\,dy\\
    &\geq c_{\rho_0}
    \int_{-\pi}^{+\pi}
     \mathcal{N}\left(
        0,\tfrac{\Sigma(m,t)^2}{2}
    \right)(x-y)\,dy\\
    &\geq c_{\rho_0}
    \int_{-2\pi}^{0}
     \mathcal{N}\left(
        0,\tfrac{\Sigma(m,t)^2}{2}
    \right)(y)\,dy= c_{\rho_0}
    \left[
        \Phi\left(\frac{2\pi}{\sqrt{\tfrac{\Sigma(m,t)^2}{2}}}\right)
        -
       \frac{1}{2}
    \right],
\end{align*}
where $\Phi$ denotes the cumulative distribution function of a standard Gaussian random variable.
Together this yields 
\begin{align*}
    \int_{\mathbb R}g_t^2(x)\bar{\mu}_t(x)\,dx\geq
    c_{\rho_0}\underline{c}_T
    \int_{-\pi}^{\pi}g_t^2(x)\,dx,
\end{align*}
with
\begin{align}
    \underline{c}_T := \underline{a}(\sigma,T,m,M)\left[
        \Phi\left(\frac{2\pi}{\sqrt{\tfrac{\Sigma(m,t)^2}{2}}}\right)
        -
       \frac{1}{2}
    \right],\label{def::c T for density}
\end{align}
whereby we could replace $t$ by $T$ as $t\leq T$ and both factors are monotone increasing in $t\leq T$.

For the upper bound, the same lemma gives for \(\overline{A}_t=\overline{A}(t,\sigma,m,M),\,\eta_t = \sqrt{2}\Sigma(M,t)\),
\[
\bar{\mu}_t(x)
\leq
\overline{A} _t (\rho_0 \star \mathcal{N}(0,\eta^2_t))(x).
\]
Relying now on the sub Gaussianity given by Assumption~\ref{ass::initial_distribution}, we have $\rho_0(y) \leq C_{\rho_0} \exp(-c_0 y^2)$. Hence,
\begin{align*}
    (\rho_0 \star \mathcal{N}(0,\eta_t^2))(x)
    &\leq C_{\rho_0}
    \int_{\mathbb R}
    e^{-c_0(x-y)^2}
    \mathcal{N}(0,\eta_t^2)(y)\,dy\\
    &= \frac{C_{\rho_0}}{\sqrt{2\pi\eta_t^2}}
    \int_{\mathbb R}
    \exp\left(
        -c_0(x-y)^2
        -\frac{y^2}{2\eta_t^2}
    \right)\,dy\\
    &= \frac{C_{\rho_0}}{\sqrt{1+2c_0\eta_t^2}}
    \exp\left(
        -\frac{c_0x^2}{1+2c_0\eta_t^2}
    \right)
\end{align*}
which, as $t\mapsto \Sigma(M,t)^2$ is monotone increasing, gives us for $t\leq T$:
$$
    \bar{\mu}_t(x) \leq C_{\rho_0} \overline{A}_T   \exp\left(
        -\frac{c_0\,x^2}
        {1+2c_0\eta_T^2}
    \right).
$$
To conclude the final upper bound from here we define
for $L\in\mathbb N$:\\
$
K_L
=
[-(2L+1)\pi,(2L+1)\pi]
$
and decompose
$
\int_{\mathbb R}g_t^2\,d\bar\mu_t
=
\int_{K_L}g_t^2\,d\bar\mu_t
+
\int_{K_L^c}g_t^2\,d\bar\mu_t.\\
$
For the tail, since
$
|g_t(x)| = |f\,\star\,\bar{\mu}_t|\leq \|f\|_\infty,
$
we have
\begin{align*}
    \int_{K_L^c}g_t^2(x)\bar{\mu}_t(x)\,dx
    &\leq C_{\rho_0} \overline{A}_T \|f\|_\infty^2
    \int_{|x|>(2L+1)\pi}
    \exp\left(
        -\frac{c_0\,x^2}
        {1+2c_0\eta_T^2}
    \right)\,dx\\
    &\leq
    \frac{ C_{\rho_0} \overline{A}_T}{(2L+1)\pi}
    \exp\left(
        -\frac{c_0((2L+1)\pi)^2}
        {1+2c_0\eta_T^2}
    \right)
    \|f\|_\infty^2 \to 0,\,L\to \infty.
\end{align*}
It remains to estimate the contribution from $K_L$. For
$
I_\ell
=
[2\pi\ell-\pi,
 2\pi\ell+\pi],
\, \ell=-L,\ldots,L,
$
we have
$
K_L=\bigcup_{\ell=-L}^L I_\ell.
$
Consequently,
\begin{align*}
    \int_{K_L}g_t^2(x)\bar{\mu}_t(x)\,dx
    &\leq C_{\rho_0} \overline{A}_T
    \sum_{\ell=-L}^L
    \int_{I_\ell}
    g_t^2(x)
    \exp\left(
        -\frac{c_0\,x^2}
        {1+2c_0\eta_T^2}
    \right)\,dx.
\end{align*}
For $\ell=0$,
\[
    \int_{I_0}
    g_t^2(x)
    \exp\left(
            -\frac{c\,x^2}
            {1+\eta_T^2}
        \right)\,dx
    \leq
    \int_{-\pi}^{+\pi}g_t^2(x)\,dx.
    \]
    For $\ell\geq1$, since
    \[
    |x|\geq (2\ell-1)\pi,
    \qquad x\in I_{\pm\ell},
\]
we obtain
\begin{align*}
    \int_{I_{\pm\ell}}
    g_t^2(x)
    \exp\left(
        -\frac{c_0\,x^2}
        {1+2c_0\eta_T^2}
    \right)\,dx
    &\leq\exp\left(
        -\frac{c_0\,(2\ell-1)^2\pi^2}
        {1+2 c_0\eta_T^2}
    \right)
    \int_{I_{\pm\ell}}g_t^2(x)\,dx.
\end{align*}
By periodicity of $g_t$,
\[
    \int_{I_{\pm\ell}}g_t^2(x)\,dx
    =
    \int_{-\pi}^{\pi}g_t^2(x)\,dx.
\]
Hence
\begin{align*}
    \int_{K_L}g_t^2(x)\bar{\mu}_t(x)\,dx
    &\leq
    C_{\rho_0} \overline{A}_T
    \left(
        1+
        2\sum_{\ell=1}^L
      \exp\left(
        -\frac{c_0\,(2\ell-1)^2\pi^2}
        {1+2 c_0\eta_T^2}
    \right)
    \right)
    \int_{-\pi}^{\pi}g_t^2(x)\,dx\\
    &\leq
   C_{\rho_0} \overline{A}_T
    \left(
        1+
        2\sum_{\ell=1}^\infty
        \exp\left(
        -\frac{c_0\,(2\ell-1)^2\pi^2}
        {1+2 c_0\eta_T^2}
    \right)
    \right)
    \int_{-\pi}^{\pi}g_t^2(x)\,dx.
\end{align*}
Observe that
\begin{align*}
    \sum_{\ell=1}^\infty
        \exp\left(
        -\frac{c_0(2\ell-1)^2\pi^2}
        {1+2c_0\eta_T^2}
    \right)
    &\leq
    \sum_{\ell=1}^\infty
        \exp\left(
        -\frac{c_0\ell\pi^2}
        {1+2c_0\eta_T^2}
    \right)= \frac{
        \exp\left(
        -\frac{c_0\pi^2}
        {1+2c_0\eta_T^2}
        \right)}
        {1-\exp\left(
        -\frac{c_0\pi^2}
        {1+2c_0\eta_T^2}
        \right)}.
\end{align*}
Combining the estimates for $K_L$ and $K_L^c$ and letting $L\to\infty$, we obtain
\begin{align*}
    \int_{\mathbb R}g_t^2(x)\bar{\mu}_t(x)\,dx
    &\leq
    C_{\rho_0} \overline{C}_T
    \int_{-\pi}^{\pi}g_t^2(x)\,dx,
\end{align*}
where
\begin{align}
    \overline{C}_T :=\overline{A}(T,\sigma,m,M)\left(\frac{
        \exp\left(
        -\frac{c_0\pi^2}
        {1+2c_0\eta_T^2}
        \right)}
        {1-\exp\left(
        -\frac{c_0\pi^2}
        {1+2c_0\eta_T^2}
        \right)}\right) \label{def::C T for density}.
\end{align}
Taking finally the average over $t\in[0,T]$ yields the claim.
\end{proof}

\subsection{Proof of Proposition~\ref{proposition::W 1 Lipschitz + stability Fourier}}\label{proof::proposition::W 1 Lipschitz + stability Fourier}
\begin{proof}
    Let $m_0:=\mathbb{E}[|(\varphi\star\rho_0)(\bar X_0)|]=\int_{\mathbb{R}}|(\varphi\star\rho_0)(x)|\,\rho_0(dx)$. We have
    \[
    |(\varphi\star\bar\mu_s)(\bar X_s)-(\varphi\star\rho_0)(\bar X_0)|\leq\|\varphi'\|_\infty\bigl(|\bar X_s-\bar X_0|+W_1(\bar\mu_s,\rho_0)\bigr).
    \]
    Hence, by Grönwall's lemma and $W_1(\bar\mu_s,\rho_0)\leq\mathbb{E}[|\bar X_s-\bar X_0|]$, for $t\leq1$,
    \[
    W_1(\bar\mu_t,\rho_0)\leq\mathbb{E}[|\bar X_t-\bar X_0|]\leq e^{2\|\varphi'\|_\infty t}\left(tm_0+\sigma\sqrt{\frac{2}{\pi}}\,t^H\right)\leq C_\sigma t^H,
    \]
    where $C_\sigma:=e^{2\|\varphi'\|_\infty}(m_0+\sigma\sqrt{2/\pi})$. Thus, for $f(x)=e^{izx}$,
    \[
    |\hat\mu_t(z)-\hat\rho_0(z)|=|\mathbb{E}[f(\bar X_t)]-\mathbb{E}[f(\bar X_0)]|\leq |z|W_1(\bar\mu_t,\rho_0)\leq C_\sigma|z|t^H,
    \]
    which proves the claim.
\end{proof}

\subsection{Proof of Proposition \ref{prop:L2-coefficient-recovery}}\label{proof::prop:L2-coefficient-recovery}

\begin{proof}
    By the triangle inequality and \eqref{upper lower bound smalles eigenvalue Gram matrix} we have:
    \begin{align}
    \|\varphi-\Pi_\star^D\varphi\|_{L^2(\mathbb T)}
    &\leq \|\varphi-\varphi^D\|_{L^2(\mathbb T)}
    + \|\varphi^D-\Pi_\star^D\varphi\|_{L^2(\mathbb T)}\notag\\
    &\leq \|\varphi-\varphi^D\|_{L^2(\mathbb T)}
    +\lambda_{\min}(\Psi(D,T))^{-1/2}
    \|\varphi^D-\Pi_\star^D\varphi\|_\star \notag\\
    &\leq \|\varphi-\varphi^D\|_{L^2(\mathbb T)}
    + 2(\underline{c}_T c_{\rho_0})^{-1/2}\lambda_{\min}(D,T)^{-1/2}
    \|\varphi-\varphi^D\|_\star,
    \label{decomposition L^2 distance star projection}
\end{align}
    where the last inequality follows from the minimizing property of
    $\Pi_\star^D\varphi$. We first control the $L^2$-projection error. Since
    $
        \varphi-\varphi^D
        =
        \sum_{|k|>D}\hat\varphi_k e_k,
    $
    the $H^s$-regularity of $\varphi$ gives:
    \begin{align}
        \|\varphi-\varphi^D\|_{L^2(\mathbb T)}^2
        =
        \sum_{|k|>D}|\hat\varphi_k|^2 
        \leq
        D^{-2s}
        \sum_{|k|>D}(1+|k|^2)^s|\hat\varphi_k|^2
        \leq
        D^{-2s}
        \|\varphi\|_{H^s(\mathbb T)}^2.\label{ineq::varphi L2 D projection bound H s}
    \end{align}
    Next, by Proposition~\ref{proposition::W 1 Lipschitz + stability Fourier} and Assumption~\ref{ass::initial_distribution}, for $t\leq \gamma(D)$ as defined in \eqref{def::T(D)} and $|k|>D$ we have:
    \begin{align}
        \left|\hat{\mu}_t(k)\right|
        &\leq \left|\hat{\rho}_0(k)\right|
        + \left|\hat{\mu}_t(k)-\hat{\rho}_0(k)\right|\leq \left|\hat{\rho}_0(D)\right|
        \left(\frac{|\hat{\rho}_0(k)|}{|\hat{\rho}_0(D)|}
        + \gamma(D)^{1/H}C_{\sigma}|k|\right) \notag\\
        &\leq \left|\hat{\rho}_0(D)\right|
        \left(1+\frac{|k|}{D}\right)
        \lesssim \frac{|k|}{D}\left|\hat{\rho}_0(D)\right|.\label{bound::upper bound fourier transform}
    \end{align}
    This yields together with Lemma~\ref{lemma::upper lower bound star norm} and Fubini's Theorem:
    \begin{align}
        \|\varphi-\varphi^D\|_{\star}^2
        &\leq \overline{C}_{T}C_{\rho_0}
        \frac{1}{T}\int_0^T
        \|(\varphi-\varphi^D)\star\bar{\mu}_t\|_{L^2(\mathbb T)}^2\,dt
        = \overline{C}_{T}C_{\rho_0}
        \sum_{|k|>D}|\hat{\varphi}_k|^2
        \frac{1}{T}\int_0^T|\hat{\mu}_t(k)|^2\,dt \notag\\
        &\leq \overline{C}_{T}C_{\rho_0}
        \frac{|\hat{\rho}_0(D)|^2}{D^2}
        \sum_{|k|>D}|k|^2|\hat{\varphi}_k|^2 \leq  \overline{C}_{T}C_{\rho_0} |\hat{\rho}_0(D)|^2 D^{-2s} \|\varphi\|^2_{H^s(\mathbb{T})}. \label{bound L^2 projection interaction potential star norm}
    \end{align}
    Finally, by the same time restriction we have the lower bound
    $
        \lambda_{\min}(D,T)
        \geq
        \frac{\underline{c}_{T} c_{\rho_0}}{4}
        \left|
        \widehat\rho_0\left(D\right)
        \right|^2,
    $
    hence using this bound together with \eqref{decomposition L^2 distance star projection}, \eqref{ineq::varphi L2 D projection bound H s} and \eqref{bound L^2 projection interaction potential star norm} yields:
    \begin{align*}
        \|\varphi-\Pi_\star^D\varphi\|^2_{L^2(\mathbb T)} \lesssim D^{-2s} \left(1 + \frac{C_{\rho_0}\overline{C}_T}{c_{\rho_0} \underline{c}_T} \right)  \lesssim  D^{-2s} \frac{C_{\rho_0}}{c_{\rho_0}},
    \end{align*}
   where the ratio $\overline{C}_T/\underline{c}_T \leq C$ remains uniformly bounded for all $T\leq \gamma(D)$, as follows directly from the definitions of the constants given in \eqref{def::c T for density} and \eqref{def::C T for density}.
\end{proof}

\subsection{Proof of Theorem~\ref{theorem::consistency projection estimator interaction potential}.}

Before turning to the main proof, we establish the following result, which provides uniform bounds on the projection $\Pi^D_{\star}\varphi$. These bounds will be used later to bridge the gap between the $\star$-norm and the empirical norm.

\begin{proposition}\label{prop::upper bound sup norm star projection}
Assume that $\varphi\in L^2(\mathbb{T})$,
$C_\varphi:=\sum_{k\in\mathbb{Z}}(1+|k|)|\hat\varphi_k|<\infty$ and $T\leq\gamma(D)$.
Then
\[
\|\Pi_\star^D\varphi\|_\infty\lesssim C_\varphi,
\qquad
\|(\Pi_\star^D\varphi)'\|_\infty\lesssim \sqrt{D}\,C_\varphi.
\]
\end{proposition}
The proof of this result can be found in Section~\ref{proof::proposition sup norm bound projection}. \\

The following result is a key step in the proof of the main theorem of this section. We state it separately as an intermediate result, since it will also be used in a subsequent section, where it directly yields consistency in the $\star$-norm.

\begin{lemma}\label{lemma::distance star norm estimator projection} Under the same assumptions as stated in Proposition~\ref{prop::upper bound sup norm star projection}, we have that,
\begin{align*}
    \E{
    \|\widetilde{\varphi}_N(D,\beta)-\Pi_{\star}^D\varphi\|_\star^2}
    \lesssim\frac{1}{N}\Bigg\{
&\sigma^2\left[
D\,T(D,\beta)^{2H-2}
+\|\Psi(D)^{-1}\|_{\mathrm{op}}D^4 T(D,\beta)^{4H-2}
\right]\notag\\
&+C_\varphi^2\|\Psi(D)^{-1}\|_{\mathrm{op}}D^3
\Bigg\}.
\end{align*}    
\end{lemma}

\begin{proof}
Let
$
g:=\varphi-\Pi_\star^D\varphi.
$
We start by decomposing according to $\widetilde{\Lambda}_N(D)$:
\[
\begin{aligned}
\|\widetilde{\varphi}_N(D,\beta)-\Pi^D_\star\varphi\|_\star^2
&=
\|\widetilde{\varphi}_N(D,\beta)-\Pi^D_\star\varphi\|_\star^2\mathbb{1}_{\widetilde{\Lambda}_N(D)}
+
\|\Pi^D_\star\varphi\|_\star^2\mathbb{1}_{\widetilde{\Lambda}_N(D)^c}.
\end{aligned}
\]
Since $\widetilde{\varphi}_N(D,\beta)=0$ on $\Lambda_N(D)^c$,
\[
\E{\|\Pi_\star^D\varphi\|_\star^2\mathbb{1}_{\widetilde{\Lambda}_N(D)^c}}
\leq
\|\varphi\|^2_{\star}\,\mathbb{P}\left(\widetilde{\Lambda}_N(D)^c\right)
\leq
\|\varphi\|^2_{\infty}N^{-\eta},
\qquad \eta\geq4,
\]
which follows from Proposition~\ref{prop::concentration empirical Gram matrix}, point 2. On $\widetilde{\Lambda}_N(D)$, we insert the empirical projection $\Pi^D_N \varphi$ defined in \eqref{def:: empirical projection}
and bound
\begin{align*}
\|\widetilde{\varphi}_N(D,\beta)-\Pi_\star^D\varphi\|_\star^2
&\leq
2\|\widetilde{\varphi}_N(D,\beta)-\Pi_N^D\varphi\|_\star^2
+
2\|\Pi_N^Dg\|_\star^2.
\end{align*}

We split the first term according to $\Omega_N(D) \subseteq \widetilde{\Lambda}_N(D)$:
\[
\begin{aligned}
\|\widetilde{\varphi}_N(D)-\Pi_N^D\varphi\|_\star^2\mathbb{1}_{\widetilde{\Lambda}_N(D)}
=
\|\widetilde{\varphi}_N(D)-\Pi_N^D\varphi\|_\star^2
\mathbb{1}_{\Omega_N(D)}+
\|\widetilde{\varphi}_N(D)-\Pi_N^D\varphi\|_\star^2
\mathbb{1}_{\widetilde{\Lambda}_N(D)\cap\Omega_N(D)^c}.
\end{aligned}
\]
For the contribution on $\Omega_N$, we have by its definition and
Theorem~\ref{consitency regularized estimator}, which applies since Assumptions~\ref{assumption :: regularity drift}-\ref{ass::growth D Gram matrix} hold true due to Remark~\ref{remark::regularity assumptions drif satisfied}, Assumption~\ref{ass::initial_distribution}, \eqref{eq::Lipschitz partial fourier basis} and Assumption~\ref{growth A(D)}:
\begin{align*}
\mathbb{E}\left[
\|\widetilde{\varphi}_N(D,\beta)-\Pi_N^D\varphi\|_\star^2
\mathbb{1}_{\Omega_N}
\right]
&\leq
4\mathbb{E}\left[
\|\widetilde{\varphi}_N(D)-\Pi_N^D\varphi\|_N^2
\right]\\
&\lesssim
\frac{1}{NT^2}
\operatorname{trace}\left(\Psi^{-1}\Psi_\sigma\right)
+\sigma^2\frac{\sqrt D}{N}
\left(
T^{2H-2}+\rho(D)T^{4H-2}
\right),
\end{align*}
with $T=T(D,\beta)$.
The contribution on $\Omega_N(D)^c$ is controlled by
\eqref{ineq:: estimator minus projection on Omega N c}:
\begin{align}
\mathbb{E}\left[
\|\widetilde{\varphi}_N(D)-\Pi_N^D\varphi\|_\star^2
\mathbb{1}_{\Omega_N^c\cap\Lambda_N(D)}
\right]
\lesssim
\sigma^2N^{-(\eta-1)/2}\sqrt D
\left(
T^{2H-2}+\rho(D)T^{4H-2}
\right).
\end{align}
Since $\eta\geq 4$, this term has a strictly faster decay in $N$ and is
therefore negligible.

By Proposition~\ref{prop::upper bound variance term}, we can further bound
\begin{align*}
\frac{1}{NT^2}
\operatorname{trace}\left(\Psi^{-1}\Psi_\sigma\right)
&\lesssim
\sigma^2\frac{D}{N}
\left(
T^{2H-2}
+\|\Psi(D)^{-1}\|_{\mathrm{op}}
D^3 T^{4H-2}
\right)=: \sigma^2\frac{D}{N}\Xi(D).
\end{align*}

Moreover, since $\rho(D)\lesssim D^2$, the preceding estimates
imply
\[
\sqrt D\left(
T^{2H-2}+\rho(D)T^{4H-2}
\right)
\lesssim D\,\Xi(D).
\]
Thus, all contributions on $\Omega_N$ are controlled by the same
quantity. Together with the contribution on $\Omega_N^c$, we obtain
\[
\mathbb{E}\left[
\|\widetilde{\varphi}_N(D,\beta)-\Pi_N^D\varphi\|_\star^2
\mathbb{1}_{\widetilde{\Lambda}_N(D)}
\right]
\lesssim
\sigma^2\frac{D}{N}\Xi(D).
\]

It remains to control $\|\Pi_N^Dg\|_\star^2$, again first on $\Omega_N(D)$ and then on its complement. We note that
$
\langle e_j,g\rangle_\star=0,|\forall j|\leq D,
$
and so we have
\[
\begin{aligned}
\|\Pi_N^Dg\|_\star^2 \mathbb{1}_{\Omega_N}
&\leq
4\|\Psi(D)^{-1}\|_{\mathrm{op}}
\sum_{|j|\leq D}
\left|
\langle e_j,g\rangle_N
-
\langle e_j,g\rangle_\star
\right|^2
\\
&\lesssim 4\|\Psi(D)^{-1}\|_{\mathrm{op}}
\left(\|g'\|^2_{\infty}\sum_{|j|\leq D} \|e_j\|^2_{\infty} + \|g\|^2_{\infty}\sum_{|j|\leq D}\|e_j'\|^2_{\infty}
\right)\left(\frac{1}{T}\int_0^T W_1^2(\mu_t^N,\bar\mu_t) dt\right)
\\
&\lesssim
\|\Psi(D)^{-1}\|_{\mathrm{op}}
\left(\|g'\|_\infty^2\,D
+\|g\|_\infty^2 D^3
\right)
\left(\frac{1}{T}\int_0^T W_1^2(\mu_t^N,\bar\mu_t) dt\right).
\end{aligned}
\]
We have used, with $\tilde{u}_j(\mu) = \int_{\R} (e_j \star \mu) (g\star \mu) (y) \mu(dy)$, Jensen's inequality:
\[\left|
\langle e_j,g\rangle_N
-
\langle e_j,g\rangle_\star
\right|^2= \left|\frac{1}{T}\int_0^T
\tilde{u}_j (\mu_t^N)- \tilde{u}_j(\bar{\mu}_t)dt
\right|^2 \leq \frac{1}{T}\int_0^T |\tilde{u}_j (\mu_t^N)- \tilde{u}_j(\bar{\mu}_t)|^2 dt, \]
 together with Corollary~\ref{L-derivative dual paring} which gave that $\|\partial_{\mu}\tilde{u}\|_{\infty} \lesssim \|g\|_{\infty} \|e_j'\|_{\infty}+\|g'\|_{\infty} \|e_j\|_{\infty}$.
By Proposition \ref{prop::upper bound sup norm star projection}
$
\|g\|^2_\infty
\lesssim
C^2_{\varphi},
\|g'\|^2_\infty
\lesssim
C_{\varphi}^2 D,
$
together with Theorem~\ref{Propagation of chaos particles} this yields
\[
\E{\|\Pi_N^D g\|_\star^2 \mathbb{1}_{\Omega_N(D)}} 
\lesssim C^2_{\varphi}\|\Psi(D)^{-1}\|_{\mathrm{op}} D^3 N^{-1}.
\]
To bound $\|\Pi_N^D g\|_\star^2$ on
$\Omega_N(D)^c\cap\widetilde{\Lambda}_N(D)$, we first establish
a bound on its supremum norm. To this end, let
\[
\mathbf e(x)=(e_{-D}(x),\ldots,e_D(x))^\top
\in\mathbb C^{2D+1}.
\]
We have
\begin{align*}
\|\Pi_N^D g\|_\infty^2
&=\sup_x\left|
\mathbf e(x)^\top\Psi_N(D)^{-1}
\langle g,\mathbf e\rangle_N
\right|^2\\
&\leq
\left(\sum_{|j|\leq D}\|e_j\|_\infty^2\right)
\|\Psi_N(D)^{-1}\|_{\mathrm{op}}^2
\sum_{|j|\leq D}|\langle g,e_j\rangle_N|^2\\
&\lesssim L(D)^2
\|\Psi_N(D)^{-1}\|_{\mathrm{op}}^2
\|g\|_\infty^2.
\end{align*}
Consequently, applying the above bound inside the expectation and
then using the previous assumption that
$L(D)^2\|\Psi_N(D)^{-1}\|_{\mathrm{op}}^2\lesssim N$
on $\widetilde{\Lambda}_N(D)$, we obtain
\begin{align*}
 \E{\mathbbm{1}_{\Omega_N(D)^c\cap\widetilde{\Lambda}_N(D)}}&\leq
\mathbb E\left[
\|\Pi_N^D g\|_\infty^2
\mathbbm{1}_{\Omega_N(D)^c\cap\widetilde{\Lambda}_N(D)}
\right]\\
&\quad\lesssim
\|g\|_\infty^2
 \E{
L(D)^2\|\Psi_N(D)^{-1}\|_{\mathrm{op}}^2
\mathbbm{1}_{\Omega_N(D)^c\cap\widetilde{\Lambda}_N(D)}
}\\
&\quad\lesssim
N\|g\|_\infty^2\mathbb P(\Omega_N(D)^c)
\lesssim C^2_{\varphi}N^{-(\eta-1)}
.
\end{align*}
This shows that such contribution is negligible as well.
Altogether this gives us
\begin{align}
\E{\left[
\|\widetilde{\varphi}_N(D,\beta)-\Pi_N^D\varphi\|_\star^2
\right]}
\lesssim \frac{1}{N}\Bigg\{
&\sigma^2\left[
D\,T(D,\beta)^{2H-2}
+\|\Psi(D)^{-1}\|_{\mathrm{op}}D^4 T(D,\beta)^{4H-2}
\right]\notag\\
&+C_\varphi^2\|\Psi(D)^{-1}\|_{\mathrm{op}}D^3
\Bigg\}.
\end{align}
The proof is therefore concluded.

\end{proof}
\begin{proof}(Theorem~\ref{theorem::consistency projection estimator interaction potential}.)
For the $L^2$ convergence, we use a decomposition through the finite-dimensional $\star$-projection $\Pi_{\star}^D\varphi$ and Proposition~\ref{prop:L2-coefficient-recovery} to obtain
\begin{align*}
    \E{\|\widetilde{\varphi}_N(D,\beta)-\varphi\|_{L^2(\mathbb{T})}^2}
    &\lesssim \|\varphi-\Pi^D_{\star}\varphi\|^2_{L^2(\mathbb{T})}
    +\E{\|\widetilde{\varphi}_N(D,\beta)-\Pi_{\star}^D\varphi\|_{L^2(\mathbb{T})}^2}\\
    &\lesssim \frac{C_{\rho_0}}{c_{\rho_0}}D^{-2s}
    +\|\Psi(D)^{-1}\|_{\mathrm{op}}\,
    \E{\|\widetilde{\varphi}_N(D,\beta)-\Pi_{\star}^D\varphi\|_{\star}^2},
\end{align*}
where the last inequality follows from \eqref{connection Gram matrix star norm}. Recall that by \eqref{relation T(D) to L(D)^2 Gram op ^2} we have $T(D,\beta) \asymp (L(D)^2 \|\Psi(D)\|^2_{\mathrm{op}})^{-\beta/4H}$,
combining this with Lemma~\ref{lemma::distance star norm estimator projection} finally yields,
\begin{align*}
    \E{\|\widetilde{\varphi}_N(D,\beta)-\varphi\|_{L^2(\mathbb{T})}^2}
    &\lesssim \frac{C_{\rho_0}}{c_{\rho_0}}D^{-2s}
    +\frac{1}{N}\Bigg\{\sigma^2\Bigg[
    D^{-1}\big(L(D)^2\|\Psi(D)^{-1}\|_{\mathrm{op}}^2\big)^{\frac{1}{2}+\frac{\beta(1-H)}{2H}}\\
    &\qquad\qquad\qquad
    +\big(L(D)^2\|\Psi(D)^{-1}\|_{\mathrm{op}}^2\big)^{1-\frac{\beta(2H-1)}{2H}}
    \Bigg]
    +C_\varphi^2D^{-1}\big(L(D)^2\|\Psi(D)^{-1}\|_{\mathrm{op}}^2\big)
    \Bigg\},
\end{align*}
where we used $L(D)\asymp D^2$ (see Proposition~\ref{prop::bounds L(D),R(D)}) to regroup the terms.
\end{proof}

\subsection{Proof of Lemma~\ref{lemma::distance mimicking to fake estimator}}

We will need the following result which bounds the $L^2(\Omega)$-error of the approximated Malliavin correction term to the exact Malliavin correction term as described in \eqref{diagonal approximation Malliavin correction}.

\begin{proposition}\label{prop:: distance mimmicking estimator part 1}
    \begin{align*}
       \E{ \left|\frac{\alpha_H}{NT} \sum_{i=1}^N  \int_0^T\int_0^t \left(D^i_s (e_k\star\mu_t^N)(X^{i,N}_t)- (e'_k\star\mu_t^N)(X^{i,N}_t)\sigma\, \mathbb{1}_{s\leq t} \right) |t-s|^{2H-2} \right|^2 } \\\lesssim T^{4H-2} (\|e'_k\|^2_{\infty}+\|e''_k\|^2_{\infty}) N^{-1} +  \|e'_k\|^2_{\infty}\frac{(2H-1)^2}{4(2H+1)^2}T^{4H}.
    \end{align*}
\end{proposition}

The proof of this result is given in Section~\ref{proof:: Proposition distance malliavin correction}. 

\begin{proof} (Lemma~\ref{lemma::distance mimicking to fake estimator}.)
Let \(B= (B_{-D},\dots,B_D)\in\mathbb C^{2D+1}\) be defined by
\[
B_k
=
\frac{\alpha_H}{NT} \sum_{i=1}^N  \int_0^T\int_0^t \left(D^i_s (e
_k\,\star\,\mu_t^N)(X^{i,N}_t)- (e_k\,\star\,\mu_t^N)(X^{i,N}_t)\sigma \mathbb{1}_{s\leq t} \right) |t-s|^{2H-2}dsdt.
\]
We can now bound the distance
\[
\|\widetilde{\varphi}_N(D,\beta)-\widetilde{\varphi}_N^*(D,\beta)\|^2_{L^2(\mathbb T)}
=
\|\mathbb{1}_{\Lambda_N(D)}\Psi_N(D)^{-1}B\|_2^2
\leq
4\|\Psi(D)^{-1}\|_{\mathrm{op}}^2
\|B\|_2^2,
\]
by definition of $\Lambda_N(D)$ in \eqref{def::Lambda N D}.
For the squared expectation of the euclidean norm we have by Proposition~\ref{prop:: distance mimmicking estimator part 1},
\begin{align*}
    \E{\|B\|^2_2} = \sum_{|k|\leq D} \E{|B_k|^2} &\lesssim T(D,\beta)^{4H-2}\sum_{|k|\leq D} (\|e'_k\|^2_{\infty}+\|e''_k\|^2_{\infty}) N^{-1} \\
    &+ \frac{(2H-1)^2}{4(2H+1)^2}T(D,\beta)^{4H} \sum_{|k|\leq D}\|e'_k\|^2_{\infty}\\
   & \lesssim T(D,\beta)^{4H-2} D^3 N^{-1} + \frac{(2H-1)^2}{4(2H+1)^2}T(D,\beta)^{4H} D^5,
\end{align*}
where the final inequality follows from \eqref{identities partial derivatives psi k}.
By Proposition~\ref{prop::bounds L(D),R(D)} we have $D^4 \|\Psi(D)^{-1}\|_{\mathrm{op}}^2 \asymp A_D$ and by \eqref{relation T(D) to L(D)^2 Gram op ^2} we have that $T(D,\beta)\asymp A^{-\beta/4H}_D$, hence,
\begin{align*}
    \E{\|\widetilde{\varphi}_N(D,\beta)-\widetilde{\varphi}_N^*(D,\beta)\|^2_{L^2(\mathbb T)}} \lesssim  \frac{(2H-1)^2}{4(2H+1)^2} D^{-1}A^{1-\beta}_D+ \frac{DA^{1-\frac{\beta (2H-1)}{2H}}_D}{N}.
\end{align*}
\end{proof}

\section{Proof of technical results}{\label{s: proof technical}}
\subsection{Proof of Lemma~\ref{lemma::global consistency interaction potential star norm}} \label{proof::lemma::global consistency interaction potential star norm}
\begin{proof}
The idea is to approximate $\varphi$ by periodic functions on increasingly large domains, and then use the Fourier basis to obtain a finite-dimensional approximation.

For $R>0$, let $\mathbb T_R$ denote the torus associated with $B_R=[-\pi R,\pi R]$, and define 
\[\widetilde{\varphi}_R:= \sum_{k\in \mathbb{Z}} \varphi(x+k 2\pi R),\]
to be its periodic extension.
Notice that for $
e_{R,k}(x)
=
(1/\sqrt{2\pi R})
\exp\left(ikx/R\right)$, $|k|\leq D,
$ we have that
\begin{align}
    \widehat{\varphi}_{R,k} :=\langle \widetilde{\varphi}_R,e_{R,k}\rangle_{L^2(\mathbb{T}_R)} = \frac{1}{\sqrt{2\pi R}}\hat{\varphi}(k/R).\label{Fourier coefficients periodic version}
\end{align}
For a function $h \in W^{1,1}(\R)$ by the Riemann-sum estimate,
\[\frac{1}{R}\sum_{k\in \mathbb{Z}}h(k/R) \leq \int_{\R} h(\xi)d\xi + \frac{1}{R} \int_{\R} |h'(\xi)| d\xi.\]
We therefore have, by \eqref{Fourier coefficients periodic version} and the assumed regularity of $\varphi$,
\begin{align*}
    \|\widetilde{\varphi}_R\|^2_{H^1(\mathbb T_R)}
    &= \sum_{k\in \mathbb{Z}} \left(1+|k/R|^2 \right) |\hat{\varphi}_{R,k}|^2\\
    &= \frac{1}{2\pi R} \sum_{k\in \mathbb{Z}} \left(1+|k/R|^2 \right) |\hat{\varphi}(k/R)|^2\\
    &\leq \frac{1}{2\pi} \left(
    \int_{\mathbb R}(1 + |\xi|^2)|\hat{\varphi}(\xi)|^2\,d\xi
    +\frac{1}{R}\int_{\mathbb R}
    \left|\frac{d}{d\xi}\left[(1 + |\xi|^2)|\hat{\varphi}(\xi)|^2\right]\right|\,d\xi
    \right)\\
    &\lesssim \|\varphi\|^2_{H^1(\mathbb R)}
    +\frac{1}{R}\left(
    \|\varphi\|^2_{H^1(\mathbb R)}
    +\|\varphi\|_{H^2(\mathbb R)}
    \|x\varphi\|_{L^2(\mathbb R)}
    \right)\\
    &\lesssim C_\varphi,
\end{align*}
where the implicit constant is independent of $R$. Furthermore, we have used
\begin{align*}
    \left|\frac{d}{d\xi}\left[(1 + \xi^2)|\hat{\varphi}(\xi)|^2\right]\right|
    &= \left|2\xi |\hat{\varphi}(\xi)|^2
    +(1+\xi^2)2\operatorname{Re}\left(
    \overline{\hat{\varphi}(\xi)}\hat{\varphi}'(\xi)
    \right)\right|\\
    &\leq (1 + \xi^2)|\hat{\varphi}(\xi)|^2
    +(1+\xi^2)|\hat{\varphi}(\xi)|\,|\hat{\varphi}'(\xi)|,
\end{align*}
together with the Cauchy--Schwarz inequality and Plancherel's identity, which yield
\[
    \|\hat{\varphi}'\|_{L^2(\mathbb R)}
    = \sqrt{2\pi}\,\|x\varphi\|_{L^2(\mathbb R)},
\]
under our Fourier transform convention.
Similarly, we have
\begin{align*}
\sum_{k\in \mathbb{Z}}
\left(1+\left|\frac{k}{R}\right|\right)
|\widehat{\varphi}_{R,k}|\|e_{R,k}\|_{\infty}
&\leq \frac{1}{2\pi}
\int_{\mathbb{R}}
\left[
(2+|\xi|)|\widehat{\varphi}(\xi)|
+(1+|\xi|)|\widehat{x\varphi}(\xi)|
\right]\,d\xi\\
&=:C_{\varphi}<\infty.
\end{align*}
These two inequalities guarantee that Assumption~\ref{ass:potential periodicity + regularity} holds true, uniformly in $R>1$ for $\widetilde{\varphi}_R$.
Let $\Pi_R^D$ denote the orthogonal projection onto the Fourier space $\mathcal S_R^D$ generated by the functions
and set $f=\Pi_R^D(\widetilde\varphi_R)$, where the projection is taken with respect to $L^2(\mathbb{T}_R)$. By the definition of the projection and the triangle inequality, we obtain
\[
\inf_{g\in\mathcal S_R^D}
\|g-\varphi\|_\star^2
\lesssim
\|f-\widetilde\varphi_R\|_\star^2
+
\|\widetilde\varphi-\varphi_R\|_\star^2.
\]

We first control the Fourier truncation error. Using the time restriction and the corresponding bound on the Fourier transform of the interaction law, we obtain
\begin{align}
\|f-\varphi_R\|_\star^2
&\lesssim
\frac{1}{T}\int_0^T
\|(f-\varphi_R)\star\bar\mu_t\|_{L^2(\mathbb{T}_R)}^2\,dt \notag\\
&\leq
\frac{|\widehat{\rho}_0(D/R)|^2}{(D/R)^2}
\sum_{|k|>D}\frac{|k|^2}{R^2}
|\widehat{\varphi}_{R,k}|^2\notag\\
&\leq
|R/D|^2
|\widehat{\rho}_0(D/R)|^2 C_{\varphi},\label{localized H 1 stability}
\end{align}
where the last inequality follows from the Fourier characterization of the $H^1$-norm. This is precisely the argument used in \eqref{bound L^2 projection interaction potential star norm}, with the only adaptation being the restriction $T\leq\gamma(D/R)$, as defined in \eqref{def::T(D)}.

It remains to control the $\star$-norm-error introduced by periodization. We start by defining $h_R  (x) := (\varphi - \widetilde{\varphi}_R) (x)= \sum_{|k|\geq 1}\varphi(x+2\pi R k)$. By Jensen's inequality and Lemma~\ref{lemma::upper and lower Gaussian bounds mean field density} we can bound,
\begin{align*}
\int_{\mathbb R}
\left[h_R\star\bar\mu_t(x)\right]^2
\bar\mu_t(dx) &\leq
\int_{\mathbb R}\int_{\mathbb R}
|h(x-y)|^2
\bar\mu_t(dy)\bar\mu_t(dx)  \\
&\lesssim \int_{\R} |h(v)|^2\left(\int_{\R} e^{-a(x^2+(x-v)^2)}dx\right)dv\\ &\lesssim \int_{\R} |h(v)|^2 e^{-\tfrac{a}{2}v^2} dv =: \|h\|^2_{L^2(\gamma)},
\end{align*}
where $a= 1/2(\zeta^2+2\Sigma(M,\gamma(D/R))^2)$ and is for now treated as a constant. Notice that the convolution is effectively responsible for the $a/2$ in the Gaussian decay. We continue by setting $h^{(k)}_R(x) := \varphi(x +2\pi R k)$ and bound,
\begin{align*}
     \|h^{(k)}_R\|^2_{L^2(\gamma)} &= \int_{\R} |\varphi(v + 2\pi R k)|^2e^{\frac{b}{2} (v + 2\pi R k)^2} e^{-\left(\frac{a}{2}v^2 + \frac{b}{2}(v + 2\pi R k)\right)^2} dv\\
     &\leq \left(\int_{\R} \varphi(x)^2 e^{\frac{b}{2} x^2} dx \right) \exp\left(-2c  R^2\pi^2k^2 \right)\\
     &\leq C_b \exp\left(-2c  R^2\pi^2k^2 \right),
\end{align*}
where we used Hölder's inequality with $L^1$ and $L^{\infty}$ together with the translation invariance of the Lebesgue measure and $c =a b/(a+b)$. Finally, this yields
\begin{align*}
   \|h\|^2_{L^2(\gamma)} \leq \left( \sum_{|k|\geq 1}  \|h^{(k)}_R\|_{L^2(\gamma)}\right)^2\lesssim \left(\sum_{|k|\geq 1} \exp\left(-c  R^2\pi^2k^2 \right)\right)^2\lesssim  \exp(-2c\pi^2 R^2),
\end{align*}
by choosing $R = q_0 \sqrt{D}$ for some $q_0>0$ yields that $a = 1/2\zeta^2 + o(1)$ which implies that $c = 1/2\zeta^2 (2 b\zeta^2/(1+2b\zeta^2))+ o(1)$.

Combining the two error estimates and using
$|\widehat{\rho}_0(D/R)|^2=\exp(-\zeta^2D^2/R^2)$, we arrive at
\begin{align}
    \inf_{g\in\mathcal S_R^D}
\|g-\varphi\|_\star^2
\lesssim{}
\frac{q_0^2}{D}
\exp\left(-D\frac{\zeta^2}{q_0^2}\right) + \exp  \left(
-D\left(\frac{\pi^2q_0^2}{2\zeta^2}\frac{4b\zeta^2}{1+2b\zeta^2} + o(1)
\right)\right).\label{star norm bias}
\end{align}
Under the simplifying condition $\zeta^2 \geq 1/2b$ we have
$\frac{4b\zeta^2}{1+2b\zeta^2} \geq 1$ and hence the (approximate) optimal choice becomes to choose $q_0>0$ such that 
\[\gamma^* :=\frac{\zeta^2}{q_0^2} = \frac{\pi^2q_0^2}{2\zeta^2}.\] 

Finally, recall that, by \eqref{upper lower bound smalles eigenvalue Gram matrix}, using
$c_{\rho_0}(R):=\inf_{x\in A_R}\rho_0(x)
\lesssim\exp(-R^2\pi^2/(2\zeta^2))$
and a slight adaptation of Proposition~\ref{prop::bounds L(D),R(D)}, we have
\begin{align}
    L^2(D)\|\Psi(D)^{-1}\|_{\mathrm{op}}^2
\asymp
\left(\frac DR\right)^4
\exp\left(2\zeta^2\frac{D^2}{R^2}\right)
\exp\left(\frac{\pi^2R^2}{\zeta^2}\right). \label{decay operator norm Psi D R}
\end{align}
Substituting the preceding choice of $R(D) = q_0 \sqrt{D}$ gives
\begin{align*}
   L^2(D)\|\Psi(D)^{-1}\|_{\mathrm{op}}^2
\asymp
D^2\exp\left(4D \gamma^*\right),
\end{align*}
To comply with Assumption~\ref{ass::growth D Gram matrix}, we fix an arbitrary small $\epsilon>0$ and choose for $0 < \delta(\varepsilon) < 1$,
\begin{align*}
    D_N = \frac{1-\delta(\epsilon)}{4\gamma^*} \log(N),
\end{align*}
which by substituting this choice into \eqref{star norm bias} yields
\begin{align*}
   \inf_{g\in\mathcal S_R^D}
\|g-\varphi\|_\star^2
\lesssim
N^{\frac{1}{4+\varepsilon}},
\end{align*}
for $N$ sufficiently large.

It remains to control the stochastic (or mean-field) error of our estimator
$\widetilde{\varphi}_N
=
\widetilde{\varphi}_N(D_N,R_N)$, with $R_N = q_0 \sqrt{D_N}$.
By Lemma~\ref{lemma::distance star norm estimator projection}, we have
\begin{align*}
\|\Pi^D_{R,\star}\varphi-\widetilde{\varphi}_N\|_\star^2
&\lesssim
c_{\rho_0}(R)C_\varphi^2 D_N N^{-1/2}\lesssim
\frac{D_N}{\sqrt N}
\exp\left(
\frac{\pi^2R(D_N)^2}{2\zeta^2}
\right)\\
&\lesssim
\frac{D_N}{\sqrt N}
\exp\left(
\gamma^* D_N  
\right) \leq \frac{D_N}{\sqrt N}
\exp\left(
\gamma^* \frac{1}{4 \gamma^*}  
\log(N)\right) = \frac{D_N}{N^{1/4}} \lesssim N^{1/(4+\epsilon)}.
\end{align*}

\end{proof}
\subsection{Proof of Lemma~\ref{bound Malliavin derivative + L constant}}
\label{proof::bound Malliavin derivative + L constant}
\begin{proof}
    We start by defining $u^{k\ell} :\mathcal{P}_2(\R)\to \R,\,1\leq k,\ell\leq D,$ with 
   \begin{align}
       u^{k\ell} (\mu) := \langle \psi_k(\cdot,\mu) \psi_{\ell}(\cdot,\mu),\mu\rangle = \int_{\R} \psi_k(x,\mu) \psi_{\ell}(x,\mu) \mu(dx), \label{def u k l}
    \end{align}
    which allows us to write
    \begin{align}
       \|\Psi(\mathbf{x}) - \Psi(\mathbf{y})\|^2_F = \sum_{k,\ell=1}^D |u^{k\ell}(\mu^N(\mathbf{x}))-u^{k\ell}(\mu^N(\mathbf{x}))|^2, \label{eq:: identity F-norm}
    \end{align}
    where $\Psi(\mathbf{x})$ is defined in (\ref{def::U_t and Psi(x)}).
     By Corollary \ref{L-derivative dual paring}, the L-derivative is given by
    \begin{align}
        \partial_{\mu}u^{k,\ell}(\mu_0)(v) &= \partial_x \left(\psi_k \psi_{\ell}\right)(v,\mu)  + \int_{\R} \partial_{\mu}\left(\psi_k \psi_{\ell} \right)(y,\mu)(v) d\mu_0(y) \label{measure differential 1}\\
        &= \psi_k(v,\mu)\partial_x\psi_{\ell}(v,\mu) + \psi_\ell(v,\mu)\partial_x\psi_{k}(v,\mu)\notag\\&\quad + \int_{\R}\psi_k(y,\mu)\partial_\mu\psi_{\ell}(y,\mu)(v) + \psi_\ell(y,\mu)\partial_\mu\psi_{k}(y,\mu)(v) d\mu_0(y). \notag
    \end{align}
    (i):
       By the reverse triangle inequality, we have that 
    \begin{align*}
        |U_t(\mathbf{x})-U_t(\mathbf{y})| = |\|\Psi(\mathbf{x})-\Psi_t\|_F -\|\Psi(\mathbf{y})-\Psi_t\|_F|
        \leq \|\Psi(\mathbf{x}) - \Psi(\mathbf{y})\|_F \leq \,L(D) N^{-1/2} \|\mathbf{x}-\mathbf{y}\|_N,
    \end{align*}
    which follows from
    (\ref{eq:: identity F-norm}), (\ref{measure differential 1}) and 
    \begin{align}
        |u^{k\ell}(\mu^N(\mathbf{x}))-u^{k\ell}(\mu^N(\mathbf{y}))|^2 \leq \|\partial_{\mu}u^{k\ell}\|^2_{\infty} W^2_1(\mu^N(\mathbf{x}),\mu^N(\mathbf{y}))
        \leq (M_{k\ell}+M_{\ell k})^2 \,\frac{1}{N}\,\|\mathbf{x}-\mathbf{y}\|^2_N,\label{L-bound u}
    \end{align}
    with $M_{k\ell}$ defined in \eqref{eq:Mkl} and 
    \[\sum_{k,\ell} (M_{k\ell}+M_{\ell k})^2 \le 4 \sum_{k, \ell } \|\psi_k\|^2_{\infty}\left(\|\partial_x \psi_{\ell}\|_{\infty}+ \|\partial_{\mu} \psi_\ell\|_{\infty}\right)^2 = L^2(D).\]
   Furthermore, since by Assumption \ref{assumption :: regularity drift} and Remark~\ref{remark:: resulting L-cont of drift b}, we have that 
\[
\sum_{i=1}^N
|b(x_i,\mu^N(\mathbf{x}))
    -b(y_i,\mu^N(\mathbf{y}))|^2
\leq
2\,L_b^2\,\sum_{i=1}^N |x_i-y_i|^2
+
2L_b^2N\,
W_1^2(\mu^N(\mathbf{x}),\mu^N(\mathbf{y})) \leq 4L_b^2\|\mathbf{x}-\mathbf{y}\|_N^2,
\]
with $L_b = \|\partial_xb\|_{\infty}\lor \|\partial_{\mu} b\|_{\infty}$.
Therefore, for the euclidean norm $\|\cdot\|_N$ on $\R^N$ we have
\[ \|\Phi_t(\mathbf{x})- \Phi_t(\mathbf{y})\|_N =
\|\mathbf{X}_t^N(\mathbf{x})-\mathbf{X}_t^N(\mathbf{y})\|_N
\leq
\|\mathbf{x}-\mathbf{y}\|_N
+
2L_b\int_0^t
\|\mathbf{X}_s^N(\mathbf{x})
    -\mathbf{X}_s^N(\mathbf{y})\|_N\,ds,
\]
having also used the definition of $\Phi_t$ as in \eqref{definition:: map initial + Brownian paths to N solution}.
Hence, by Gronwall's inequality, $\|\Phi_t(\mathbf{x})-\Phi_t(\mathbf{y})\|_N
\leq
e^{2L_b t}\|\mathbf{x}-\mathbf{y}\|_N$.
   Finally, from the definition of $U$ as in \eqref{definition U} and the bounds above, we get
   \begin{align*}
       |U(\Phi(\mathbf{x}))-U(\Phi(\mathbf{y}))|&\,=\,\frac{1}{T} \left|\int_0^T \left[U_t(\Phi_t(\mathbf{x})) - U_t(\Phi_t(\mathbf{y}))\right] dt\right|\\
       &\leq \frac{1}{T}\int_0^T |U_t(\Phi_t(\mathbf{x}))-U(\Phi_t(\mathbf{y}))| \leq L(D)N^{-1/2} \left(\frac{1}{T}\int_0^T e^{2L_bt}dt\right)\,\|\mathbf{x}-\mathbf{y}\|_N\\
       &\leq C_T L(D)N^{-1/2}\|\mathbf{x}-\mathbf{y}\|_N.
   \end{align*}
  (ii) : Let us fix the initial conditions by writing $\mathbf{X}^N = \Phi(\mathbf{x})$ for a fixed $\mathbf{x}\in \R^N$. To apply the results from Malliavin calculus presented in Section~\ref{prelim::malliavin calculus} more directly, we identify $\mathbb{R}^{D\times D}$ with $\mathbb{R}^{D^2}$ via the vectorization map
\[
    \operatorname{vec} : (\mathbb{R}^{D\times D},\|\cdot\|_F)
    \longrightarrow (\mathbb{R}^{D^2},\|\cdot\|_2).
\]
This map is an isometry, since the Frobenius norm of a matrix coincides with the Euclidean norm of its vectorization, that is,$ \|A\|_F = \|\operatorname{vec}(A)\|_2, A\in\mathbb{R}^{D\times D}.$ Defining \[ G(z) := \|z-\operatorname{vec}(\Psi_t)\|_2, z\in\mathbb{R}^{D^2},\]
    and omitting the $\operatorname{vec}$ notation from now on for notational convenience, we can rewrite
    \[U_t(\mathbf{X}^N_t) = G(\operatorname{vec}(\Psi(\mathbf{X}^N_t))).\]
    By Proposition \ref{Malliavin bound L-cont} we can bound, since $\|G\|_{\mathrm{Lip}}=1$, 
   \begin{align}    \|DU_t(\mathbf{X}^N_t)\|^2_{\mathcal{H}^N}&\,=\,\|DG(\Psi(\mathbf{X}^N_t))\|^2_{\mathcal{H}^N}\notag\\ &\leq \|G\|_{\operatorname{Lip}}\sum_{k,\ell=1}^D\|D\Psi_{k\ell}(\mathbf{X}^N_t)\|^2_{\mathcal{H}^N}\,=\,\sum_{i=1}^N \sum_{k,\ell=1}^D \|D^i \Psi_{k\ell}(\mathbf{X}^N_t)\|^2_{\mathcal{H}}.\label{bound Malliavin derivative Ut}
   \end{align}
   Now by the chain rule for the Malliavin derivative we have
   \begin{align}
       D^i \Psi_{k\ell}(\mathbf{X}^N_t) = \nabla \Psi_{k\ell}(\mathbf{X}^N_t)\,\cdot\,D^i \mathbf{X}^N_t
       = \sum_{j=1}^N \partial_j   \Psi_{k\ell}(\mathbf{X}^N_t) D^iX_t^{j,N}.\label{chain rule Malliavin derivative}
   \end{align}
  For its partial derivatives we have by Proposition \ref{partial measure empirical derivatives}, that,
   \begin{align*}
       \partial_j \Psi_{k\ell} (\mathbf{x}) = \partial_j \langle \psi_k(\cdot,\mu^N(\mathbf{x}))\psi_{\ell}(\cdot,\mu^N(\mathbf{x})),\mu^N(\mathbf{x}))\rangle
       = \frac{1}{N} \partial_{\mu}u^{k\ell} (\mu^N(\mathbf{x}))(x_i),
   \end{align*}
   where $u^{k\ell}$ is defined as in \eqref{def u k l}.
    We can then bound, using again (\ref{measure differential 1}),
    \begin{align}
    \|\partial_j \Psi_{k\ell}(\mathbf{x})\|_{\infty}
    \leq \frac{M_{k\ell}+M_{\ell k}}{N}.\label{partial derivative bound 1}
     \end{align}
    Using now Theorem \ref{thm::poc Malliavin derivatives} we have $|D_s^i X_t^{j,N}|\leq \sigma C_T(\mathbb{1}_{i=j}+\tfrac{1}{N})\mathbb{1}_{s\leq t}$, $\P$ a.s..
    We conclude by the previous computations in (\ref{chain rule Malliavin derivative}) and (\ref{partial derivative bound 1})  that 
    \begin{align}
        |D_s^i \Psi_{k\ell}(\mathbf{X}^N_t)|\leq\frac{2\sigma C_T}{N} (M_{k\ell}+M_{\ell k})\,\mathbb{1}_{s\leq t} . \label{Malliavin derivative bound Psi X}
    \end{align}
    This finally yields by linearity of the Malliavin derivative, Jensen's inequality and combining (\ref{bound Malliavin derivative Ut}) with (\ref{Malliavin derivative bound Psi X}),
    \begin{align}
      \|DU(\Phi(\mathbf{x}))\|^2_{\mathcal{H}^N} &=  \left\|D\left(\frac{1}{T}\int_0^T U_t(\Phi_t(\mathbf{x}))dt\right)\right\|^2_{\mathcal{H}^N} \leq \frac{1}{T}\int_0^T \| DU_t(\Phi_t(\mathbf{x}))\|^2_{\mathcal{H}^N}dt\\
     &\leq\frac{4\sigma^2 C^2_T}{N}\,\left(\sum_{k,\ell=1}^D\,(M_{k\ell}+M_{\ell k})^2\right) \,\frac{1}{T}\left(\int_0^T \|\mathbf{1}_{[0,t]}\|^2_{\mathcal{H}} dt\right)\leq\frac{2\sigma^2 C^2_T T^{2H}}{N } L^2(D).\notag
    \end{align}

    (iii): We remind ourselves that $\Phi(\mathbf{X}_0) = \{\mathbf{X}^N_t(\mathbf{X_0})\}_{t\in [0,T]}$ is simply the solution of (\ref{N IPS}) with stochastic initial conditions. By a previously used Jensen argument, together with (\ref{L-bound u}) and Theorem \ref{Propagation of chaos particles} we can conclude:
    \begin{align*}
        \mathbb{E}\!\left[U(\Phi(\mathbf{X}_0))^2\right] &\leq \frac{1}{T}\int_0^T\E{\|\Psi(\Phi_t(\mathbf{X}_0)) -{\Psi}_t \|^2_F} dt\\
        &\,=\,\sum_{k,\ell=1}^D\, \frac{1}{T}\int_0^T\E{|\Psi_{kl}(\Phi_t(\mathbf{X}_0))-({\Psi}_t)_{k\ell}|^2}dt = \sum_{k,\ell=1}^D \E{|u^{k\ell}(\mu_t^N)-u^{k,\ell}(\bar{\mu}_t)|^2}\\
        &\leq \left(\sum_{k,\ell=1}^D (M_{k\ell}+M_{\ell k})^2\right) \,\frac{1}{T}\int_0^T\E{W^2_1(\mu_t^N,\bar{\mu}_t)}dt\leq\,4 C_2 C^2_T\frac{L^2(D)}{N},
    \end{align*}
    where $C_2 = C_{q=2}$ is the moment dependent constant mentioned in Theorem~\ref{Propagation of chaos particles}. 
\end{proof}
\subsection{Proof of Proposition \ref{collection of bounds composition 1}} \label{proof::proposition collection of bounds composition 1}
    \begin{proof} We begin by proving (i), followed by (iii) and (iv), and conclude with (ii). \\
    (i):
    By the Lipschitz continuity of $\psi_k$ 
    we have,
    \begin{align*}
        \sup_{t\leq T}\E{
        \left|\psi_k(X_t^{i,N},\mu_t^N)
        -\psi_k(\bar{X}_t^i,\bar{\mu}_t)\right|^2}&\leq
        2\|\partial_x\psi_k\|_{\infty}^2
        \E{\sup_{t\leq T}|X_t^{i,N}-\bar{X}_t^i|^2}
        +
        2\|\partial_\mu\psi_k\|_{\infty}^2
        \sup_{t\leq T}\E{W_1^2(\mu_t^N,\bar{\mu}_t)}
        \\
        &\leq
        2C_{\mathrm{PoC}}
        \left(
        \|\partial_x\psi_k\|_{\infty}^2
        +
        \|\partial_\mu\psi_k\|_{\infty}^2
        \right)N^{-1},
    \end{align*}
    where we have used Theorem \ref{Propagation of chaos particles} (with $C_{PoC} = C_q (2^q C^q_T \lor C^{2q}_T), q=2$) in the
    last inequality. \\
    (iii) and (iv):
    Using the chain rule for Malliavin derivatives, for $j\in\{1,\dots,N\}$,
    \begin{align}\label{decomposition}
        D_s^j\psi_k(X_t^{i,N},\mu_t^N)
        &=    \partial_x\psi_k(X_t^{i,N},\mu_t^N)D_s^jX_t^{i,N}+
        \frac{1}{N}\sum_{m=1}^N
        \partial_\mu\psi_k(X_t^{i,N},\mu_t^N)(X_t^{m,N})
        D_s^jX_t^{m,N},
        \\
        D_s^i\psi_k(\bar{X}_t^i,\bar{\mu}_t)
        &=        \partial_x\psi_k(\bar{X}_t^i,\bar{\mu}_t)D_s^i\bar{X}_t^i.
    \end{align}
    By Theorem \ref{thm::poc Malliavin derivatives} point $1$,
    \begin{align*}
        \sup_{s\leq t\leq T}        \left|D_s^j\psi_k(X_t^{i,N},\mu_t^N)\right|&\leq
        \|\partial_x\psi_k\|_{\infty}
        \sup_{s\leq t\leq T}|D_s^jX_t^{i,N}|
        +
        \frac{\|\partial_\mu\psi_k\|_{\infty}}{N}
        \sum_{m=1}^N
        \sup_{s\leq t\leq T}|D_s^jX_t^{m,N}|
        \\
        &\quad\leq
        \sigma C_T
        \left[
            \|\partial_x\psi_k\|_{\infty}
            \left(
            \mathbbm{1}_{\{i=j\}}+\frac{1}{N}
            \right)
            +
            \frac{2}{N}\|\partial_\mu\psi_k\|_{\infty}
        \right],
    \end{align*}
    as well as, $\sup_{s\leq t\leq T}   \left|D_s^i\psi_k(\bar{X}_t^i,\bar{\mu}_t)\right|
        \leq       \sigma\exp(T\|\partial_xb\|_{\infty}) \|\partial_x\psi_k\|_{\infty} \leq \sigma C_T \|\partial_x\psi_k\|_{\infty}.$
    For $j=i$, the diagonal Malliavin derivative is of order one, whereas
    for $j\neq i$ all contributions are of order $N^{-1}$. Hence, after
    absorbing $\sigma C_T$ into the constant $c$, we obtain (iii) and (iv). \\
    (ii):
    Using \eqref{decomposition} we bound for $0\leq s\leq t\leq T$ with \eqref{bound mean Malliavin derivatives},
    \begin{align*}
        \left|
        D_s^i\psi_k(X_t^{i,N},\mu_t^N)
        -
        D_s^i\psi_k(\bar{X}_t^i,\bar{\mu}_t)
        \right|&\leq
        \Bigl|
        \partial_x\psi_k(X_t^{i,N},\mu_t^N)D_s^iX_t^{i,N}
        -   \partial_x\psi_k(\bar{X}_t^i,\bar{\mu}_t)D_s^i\bar{X}_t^i
        \Bigr|
        \\
        &+
        \|\partial_\mu\psi_k\|_{\infty} \left(\frac{1}{N}
        \sum_{m=1}^N |D_s^iX_t^{m,N}|\right)\\
        &\leq
        \Bigl|
        \partial_x\psi_k(X_t^{i,N},\mu_t^N)D_s^iX_t^{i,N}
        -   \partial_x\psi_k(\bar{X}_t^i,\bar{\mu}_t)D_s^i\bar{X}_t^i
        \Bigr| +  \|\partial_\mu\psi_k\|_{\infty}\frac{\sigma C_T}{N}.
    \end{align*}
    By adding and subtracting the term
    $\partial_x\psi_k(X_t^{i,N},\mu_t^N)D_s^i\bar{X}_t^i$ we have,
    \begin{align*}
    \Bigl|    \partial_x\psi_k(X_t^{i,N},\mu_t^N)D_s^iX_t^{i,N}
    -    \partial_x\psi_k(\bar{X}_t^i,\bar{\mu}_t)D_s^i\bar{X}_t^i
    \Bigr|&\leq
    \|\partial_x\psi_k\|_{\infty}
    \sup_{s\leq t\leq T}
    |D_s^iX_t^{i,N}-D_s^i\bar{X}_t^i|
    \\
    &+
   \|D_{\cdot}^i\bar{X}_{\cdot}^i\|_{\infty}
    \left|
    \partial_x\psi_k(X_t^{i,N},\mu_t^N)
    -
    \partial_x\psi_k(\bar{X}_t^i,\bar{\mu}_t)
    \right|.
    \end{align*}
    By Assumption~\ref{ass::basis functions},
    $
   |
    \partial_x\psi_k(X_t^{i,N},\mu_t^N)
    -
    \partial_x\psi_k(\bar{X}_t^i,\bar{\mu}_t)
   |
    \leq
    L_k
    (
    |X_t^{i,N}-\bar{X}_t^i|
    +
    W_1(\mu_t^N,\bar{\mu}_t)
   ).
    $ 
    Consequently,
    \begin{align*}
    &
    \left|
    D_s^i\psi_k(X_t^{i,N},\mu_t^N)
    -
    D_s^i\psi_k(\bar{X}_t^i,\bar{\mu}_t)
    \right|
    \leq
    \|\partial_x\psi_k\|_{\infty}
    \sup_{s\leq t\leq T}
    |D_s^iX_t^{i,N}-D_s^i\bar{X}_t^i|
    \\
    &\qquad\qquad\qquad+
    \sigma C_T L_k
    \biggl(
    \sup_{t\leq T}|X_t^{i,N}-\bar{X}_t^i|
    +
    W_1(\mu_t^N,\bar{\mu}_t)
    \biggl)
    +
    \frac{\sigma C_T\|\partial_\mu\psi_k\|_{\infty}}{N}.
    \end{align*}
    Taking the squared expectation the claim follows from
    Theorem \ref{Propagation of chaos particles}, together with
    Theorem \ref{thm::poc Malliavin derivatives}.
    \end{proof}

\subsection{Proof of Lemma \ref{decomposition trace 1} }\label{proof::decomposition trace 1}
    
\begin{proof}        
    For $\mathbf{x} = (x_1,\dots,x_N)^T \in \R^N$ we define
     \begin{align*}
    (E^N_k)(\mathbf{x})
    =
    \left(
    \psi_k(x_1,\mu^N(\mathbf{x})),\dots,
    \psi_k(x_N,\mu^N(\mathbf{x}))
    \right ) ,\quad
    (\overline{E}^N_k)(\mathbf{x},t)
    =
    \left(
    \psi_k(x_1,\overline{\mu}_t),\dots,
    \psi_k(x_N,\overline{\mu}_t)
    \right ) \in \R^N,
     \end{align*}
    where 
    \[\mu^N(\mathbf{x}) = \frac{1}{N} \sum_{i=1}^N \delta_{x_i} \in \mathcal{P}_2(\R).\]
    For
    \begin{align*}
    \mathbf{X}^N_t := (X_t^{1,N},\dots,X_t^{N,N})^T,\quad \overline{\mathbf{X}}_t := (\Bar{X}_t^{1},\dots,\Bar{X}_t^{N})^T,\quad \mathbf{
    B}_t = (B^1_t,\dots,B^N_t)^T
    \end{align*}
    
    we can write
    \begin{align}
    \E{(e_N)_k (e_N)_\ell }
    &=
    \frac{\sigma^2}{(NT)^2}
    \mathbb{E}\!\left[
    \delta\left( E_k^N (\mathbf{X}^N)\right)\,\delta\left(E_{\ell}^N (\mathbf{X}^N)\right)
    \right],\label{eq:: identity e N}\\
    (\Psi_{\sigma})_{kl} &= \frac{\sigma^2}{N T^2} \E{\delta (\overline{E}^N_k(\overline{\mathbf{X}},\cdot)) \delta (\overline{E}^N_{\ell}(\overline{\mathbf{X}},\cdot))}.\label{eq:: identity Psi sigma}
    \end{align}    
    By (\ref{divergence N isometry}), we have the identity
    \begin{align}
    \E{\delta(E_k^N(\mathbf{X}^N))\delta(E_\ell^N(\mathbf{X}^N))}
    =
    \E{\langle E_k^N(\mathbf{X}^N),E_\ell^N(\mathbf{X}^N)\rangle_{\mathcal{H}^N}}+
    \E{\langle DE_k^N(\mathbf{X}^N),DE_\ell^N(\mathbf{X}^N)\rangle_{\mathcal{H}^N\otimes\mathcal{H}^N}}.
    \label{eq::isometry delta E}
    \end{align}
    Furthermore, a standard application of the Cauchy--Schwarz inequality yields
    \begin{align}
    \bigl|\langle u,v\rangle-\langle\widetilde u,\widetilde v\rangle\bigr|
    =
    \bigl|\langle u,v-\widetilde v\rangle
    +\langle u-\widetilde u,\widetilde v\rangle\bigr|\leq
    \|u\|\,\|v-\widetilde v\|
    +\|\widetilde v\|\,\|u-\widetilde u\|.
    \label{ineq:: Cauchy Schwartz 1}
    \end{align}
    
    Combining (\ref{eq::isometry delta E}) and (\ref{ineq:: Cauchy Schwartz 1}), we obtain
    \begin{align*}
    \Big(
    \E{\delta(E_k^N(\mathbf{X}^N))\delta(E_\ell^N(\mathbf{X}^N))
    -\delta(\Bar E_k^N(\Bar{\mathbf{X}}^N))
    \delta(\Bar E_\ell^N(\Bar{\mathbf{X}}^N))}
    \Big)^2\leq
    4I_{k\ell}+4\bar I_{k\ell}
    +4II_{k\ell}+4\overline{II}_{k\ell},
    \end{align*}
    where
    \begin{align*}
    I_{k\ell}
    &:=
    \E{\|E_k^N\|_{\mathcal{H}^N}^2}\,
    \E{\|E_\ell^N-\Bar E_\ell^N\|_{\mathcal{H}^N}^2},\\
    \bar I_{k\ell}
    &:=
    \E{\|\Bar E_\ell^N\|_{\mathcal{H}^N}^2}\,
    \E{\|E_k^N-\Bar E_k^N\|_{\mathcal{H}^N}^2},\\
    II_{k\ell}
    &:=
    \E{\|DE_k^N\|_{\mathcal{H}^N\otimes\mathcal{H}^N}^2}\,
    \E{\|DE_\ell-D\Bar E_\ell^N\|_{\mathcal{H}^N\otimes\mathcal{H}^N}^2},\\
    \overline{II}_{k\ell}
    &:=
    \E{\|D\Bar E_\ell^N\|_{\mathcal{H}^N\otimes\mathcal{H}^N}^2}\,
    \E{\|DE_k^N-D\Bar E_k^N\|_{\mathcal{H}^N\otimes\mathcal{H}^N}^2}.
    \end{align*}   
    By \eqref{eq:norm-bounds-H-L2} we have
    \begin{align}
    \E{\|E_k^N\|_{\mathcal{H}^N}^2}
    \leq
    b_H^2 T^{2H-1}
    \sum_{i=1}^N
    \int_0^T \E{\left|\psi_k(X_t^{i,N},\mu_t^N)\right|^2}\,dt\leq
    b_H^2 T^{2H}N\|\psi_k\|_\infty^2, \label{ineq:: bound E k N H norm}
    \end{align}
    while by Proposition~\ref{collection of bounds composition 1} (i) we obtain
    \begin{align*}
    \E{\|E_\ell^N-\bar E_\ell^N\|_{\mathcal{H}^N}^2}
    &\leq
    b_H^2 T^{2H-1}
    \sum_{i=1}^N
    \int_0^T
    \E{\left|
    \psi_\ell(X_t^{i,N},\mu_t^N)
    -\psi_\ell(\bar X_t^i,\bar\mu_t)
    \right|^2}\,dt\\
    &\leq
    b_H^2 T^{2H}C
    \left(
    \|\partial_x\psi_\ell\|_\infty
    +\|\partial_\mu\psi_\ell\|_\infty
    \right)^2.
    \end{align*}
    Consequently,
    \begin{align*}
    I_{k\ell}
    \lesssim
    T^{4H}N\;
    \|\psi_k\|_\infty^2
    \left(
    \|\partial_x\psi_\ell\|_\infty
    +\|\partial_\mu\psi_\ell\|_\infty
    \right)^2.
    \end{align*}
    The corresponding estimate for $\bar I_{k\ell}$ follows in the same way, with $k$ and $\ell$ interchanged. Hence,
    \begin{align*}
    \bar I_{k\ell}
    \lesssim
    T^{4H}N\;
    \|\psi_\ell\|_\infty^2
    \left(
    \|\partial_x\psi_k\|_\infty
    +\|\partial_\mu\psi_k\|_\infty
    \right)^2.
    \end{align*}
    
    We next turn to the Malliavin derivative terms. By Proposition
    \ref{collection of bounds composition 1} (iii)--(iv), separating the diagonal and off-diagonal contributions in the sum over $i,j$, we obtain together with \eqref{eq:norm-bounds-tensor},
    \begin{align}
    \E{\|D\Bar E_\ell^N\|_{\mathcal{H}^N\otimes\mathcal{H}^N}^2}
    &\lesssim
    b_H^2T^{4H} N
    \|\partial_x\psi_\ell\|_\infty^2,\notag
    \\
    \E{\|D E_k^N\|_{\mathcal{H}^N\otimes\mathcal{H}^N}^2}
    &\lesssim
     b_H^2T^{4H} N
    \|\partial_x\psi_k\|_\infty^2
    +
     b_H^2T^{4H}
    \left(
    \|\partial_x\psi_k\|^2_\infty
    +
    N^{-1}\|\partial_\mu\psi_k\|^2_\infty
    \right). \label{ineq:: bound D E N k H times H N norm}
    \end{align}
    
    On the other hand, Proposition
    \ref{collection of bounds composition 1} (ii) and (iv) yields
    \begin{align*}
    &\E{\|DE_\ell^N-D\Bar E_\ell^N\|_{\mathcal{H}^N\otimes\mathcal{H}^N}^2}\\
    &\qquad\leq
    b^2_HT^{4H-2}
    \Bigg(
    \sum_{i=1}^N
    \int_0^T\int_0^t
    \sup_{s\leq t\leq T}\E{
    \left|
    D_s^i\psi_\ell(X_t^{i,N},\mu_t^N)
    -D_s^i\psi_\ell(\bar X_t^i,\bar\mu_t)
    \right|^2}\,ds\,dt\\
    &\qquad\qquad\qquad+
    \int_0^T\int_0^t
    \sum_{i\neq j}
    \E{\sup_{s\leq t\leq T}
    \left|
    D_s^j\psi_\ell(X_t^{i,N},\mu_t^N)
    \right|^2}\,ds\,dt
    \Bigg)\\
    &\qquad\leq
    b^2_H T^{4H}C^2
    \left(
    \|\partial_x\psi_\ell\|_\infty
    +\|\partial_\mu\psi_\ell\|_\infty
    +L_\ell
    \right)^2,
    \end{align*}
    where we have used
    \[
    \int_0^T\int_0^t ds\,dt=\frac{T^2}{2}.
    \]
    The corresponding estimate with $\ell$ replaced by $k$ also holds.
    
    It follows that
    \begin{align*}
    II_{k\ell}
    \lesssim
    T^{8H}N
    \left(
    \|\partial_x\psi_k\|^2_\infty
    +N^{-1}\|\partial_\mu\psi_k\|^2_\infty
    \right)
    \left(
    \|\partial_x\psi_\ell\|_\infty
    +\|\partial_\mu\psi_\ell\|_\infty
    +L_\ell
    \right)^2,
    \end{align*}
    and, similarly,
    \begin{align*}
    \overline{II}_{k\ell}
    \lesssim
    T^{8H}N
    \|\partial_x\psi_\ell\|_\infty^2
    \left(
    \|\partial_x\psi_k\|_\infty
    +\|\partial_\mu\psi_k\|_\infty
    +L_k
    \right)^2.
    \end{align*}
    
    Combining the above estimates, we conclude that
    \begin{align*}
    \Big(
    \E{\delta(E_k^N)\delta(E_\ell^N)
    -\delta(\Bar E_k^N)\delta(\Bar E_\ell^N)}
    \Big)^2&\lesssim
    NT^{4H}
    \left(M^2_{k\ell}+ M^2_{\ell k}\right)+
    NT^{8H}
    \left(M'^2_{k\ell}+ M'^2_{\ell k}\right)
    \\
    &+ T^{8H}\|\partial_{\mu} \psi_k\|^2_{\infty}\left(
    \|\partial_x\psi_\ell\|_\infty
    +\|\partial_\mu\psi_\ell\|_\infty
    +L_\ell
    \right)^2.
    \end{align*}
    The result now follows from the preceding inequality together with the identities \eqref{eq:: identity e N} and \eqref{eq:: identity Psi sigma}:
    \begin{align*}
    &\left|
    \E{(e_N)_k (e_N)_{\ell}}
    -\frac{(\Psi_{\sigma})_{k\ell}}{NT^2}
    \right|
    =
    \frac{\sigma^2}{(NT)^2}
    \left|
    \E{
    \delta(E_k^N)\delta(E_\ell^N)
    -\delta(\overline E_k^N)\delta(\overline E_\ell^N)
    }
    \right| \\
    &\qquad\lesssim\frac{\sigma^2}{N T^2}
    \frac{
    T^{2H}(M_{k\ell} + M_{\ell k} )
    +
    T^{4H}(M'_{k\ell} + M'_{\ell k})}{\sqrt{N}}+\frac{\sigma^2}{NT^2} \frac{T^{4H}\|\partial_{\mu} \psi_k\|^2_{\infty}\left(
    \|\partial_x\psi_\ell\|_\infty
    +\|\partial_\mu\psi_\ell\|_\infty
    +L_\ell
    \right)^2}{N} \\
    &\qquad\lesssim \frac{\sigma^2}{N T^2}
    \frac{
    T^{2H}(M_{k\ell} + M_{\ell k} )
    +
    T^{4H}(M'_{k\ell} + M'_{\ell k})}{\sqrt{N}}.
    \end{align*}
    \end{proof}
\subsection{Proof of Lemma~\ref{lemma:: 4 th moment bound e N}}\label{proof::lemma 4 th moment bound e N}

    \begin{proof}
    Recall the identity from (\ref{eq:: identity e N}), we have
    $
        (e_N)_k
        =
        \frac{\sigma}{NT}
        \delta\left(E_k^N(\mathbf{X}^N)\right).
    $
    By Jensen's inequality,
    \begin{align*}
        \E{\|e_N\|^4}
        =
        \E{\left(\sum_{k=1}^D |(e_N)_k|^2\right)^2} 
        &\leq
        D\sum_{k=1}^D \E{|(e_N)_k|^4}=
        \frac{D\sigma^4}{N^4T^4}
        \sum_{k=1}^D
        \E{\delta^4\left(E_k^N(\mathbf{X}^N)\right)}.
    \end{align*}    
    {By Meyer's inequality in \eqref{eq:meyers-inequality} and an argument analogous to
those used to establish(\ref{ineq:: bound E k N H norm}) and (\ref{ineq:: bound D E N k H times H N norm}), we obtain}
    \begin{align*}
        \E{\delta^4\left(E_k^N(\mathbf{X}^N)\right)}
        \leq
        C N^2
        \left(
            T^{4H}\|\psi_k\|_\infty^4
            +
            T^{8H}
           \|\partial_x\psi_k\|^4_\infty
        \right),
    \end{align*}
    where we absorbed the dependency on $\|\partial_\mu \psi_k\|_{\infty}$ into the constant $C$.\\ 
    Therefore,
    \begin{align*}
        \E{\|e_N\|^4}
        &\leq
        \frac{C D\sigma^4}{N^2}
        \left(
            T^{4H-4}
            \sum_{k=1}^D \|\psi_k\|_\infty^4
            +
            T^{8H-4}
            \sum_{k=1}^D
                \|\partial_x\psi_k\|^4_\infty
        \right).
    \end{align*}    
 Since   $
        \sum_{k=1}^D a^4_k
        \leq
        \left(
            \sum_{k=1}^D a_k^2
        \right)^2,
    $
    the claim follows.
    \end{proof}

\subsection{Proof of Lemma~\ref{lemma::upper and lower Gaussian bounds mean field density}.}
\label{proof::lemma::upper and lower Gaussian bounds mean field density}
\begin{proof}
Recall that $(\bar{X}_t(x_0))_{t\in[0,T]}$ is the solution of the process
\begin{align}
    \bar{X}_t(x_0)
    =
    x_0
    +\int_0^t b\left(\bar{X}_s(x_0),\bar{\mu}_s\right) ds
    +\sigma \bar{B}^H_t,
    \label{condtional mean field process x_0}
\end{align}
and define the centered process
$
    \bar{X}^*_t(x_0)
    :=
    \bar{X}_t(x_0)
    -
    \mathbb{E}\left[\bar{X}_t(x_0)\right].
$
Let $x\mapsto\bar{\mu}_t^*(x;x_0)$ denote the Lebesgue density of
$\mathcal{L}(\bar{X}^*_t(x_0))$. The density $x\mapsto\bar{\mu}_t(x;x_0)$ of
$\mathcal{L}(\bar{X}_t(x_0))$ is therefore given by
\begin{align}
    \bar{\mu}_t(x;x_0)
    =
    \bar{\mu}_t^*
    \left(
        x-\mathbb{E}\left[\bar{X}_t(x_0)\right];x_0
    \right).
    \label{conditional-density-shift}
\end{align}
Consequently, the density of $\bar{X}_t$ can be written as
\begin{align}
    \bar{\mu}_t(x)
    =
    \int_{\mathbb R}
    \bar{\mu}_t(x;x_0)\rho_0(x_0)\,dx_0.
    \label{relation density and cond density}
\end{align}
By Lemma~\ref{lemma::upper lower bounds transition density}, for $t>0$,
\begin{align}
    \frac{\mathbb{E}\left[|\bar{X}^{*}_t(x_0)|\right]}
    {2\Sigma(M,t)^2}
    \exp\left(
        -\frac{x^2}{2\Sigma(m,t)^2}
    \right)
    \leq
    \bar{\mu}^{*}_t(x;x_0)
    \leq
    \frac{\mathbb{E}\left[|\bar{X}^{*}_t(x_0)|\right]}
    {2\Sigma(m,t)^2}
    \exp\left(
        -\frac{x^2}{2\Sigma(M,t)^2}
    \right).
\end{align}
We next estimate the shift appearing in
\eqref{conditional-density-shift}. Notice that
$
    \left|
    \mathbb{E}\left[\bar{X}^{x_0}_t\right]-x_0
    \right|
    \leq t\|\varphi\|_{\infty}.
$
Using Young's inequality, we consequently obtain
\begin{align*}
    \frac{1}{2}|x-x_0|^2
    -\|\varphi\|_{\infty}^2t^2
    \leq
    \left|
    x-\mathbb{E}\left[\bar{X}^{x_0}_t\right]
    \right|^2
    \leq
    2|x-x_0|^2
    +2\|\varphi\|_{\infty}^2t^2.
\end{align*}
Combining these estimates with Lemma~\ref{lemma::bounds on first moment X t (x 0)}, we obtain the following bounds for the conditional density:
\begin{align}
    \bar{\mu}_t(x;x_0)
    &\geq
    \frac{C\sigma t^H e^{(5m-4M)t}}
    {2\Sigma(M,t)^2}
    \exp\left(
        -\frac{|x-x_0|^2+\|\varphi\|_\infty^2t^2}
        {\Sigma(m,t)^2}
    \right)
    \nonumber\\
    &=
    a(t,\sigma,m,M)
    \mathcal{N}\left(
        0,\tfrac{\Sigma(m,t)^2}{2}
    \right)(x-x_0),
    \label{eq:lower-transition-density}
    \\[1ex]
    \bar{\mu}_t(x;x_0)
    &\leq
    \frac{\sigma t^H e^{Mt}}
    {2\Sigma(m,t)^2}
    \exp\left(
        -\frac{|x-x_0|^2}
        {4\Sigma(M,t)^2}
        +
        \frac{\|\varphi\|_\infty^2t^2}
        {2\Sigma(M,t)^2}
    \right)
    \nonumber\\
    &=
    A(t,\sigma,m,M)
    \mathcal{N}\left(
        0,2\Sigma(M,t)^2
    \right)(x-x_0),
    \label{eq:upper-transition-density}
\end{align}
where
\begin{align}
    a(t,\sigma,m,M)
    &:=
    \frac{C\sqrt{\pi}\sigma t^H\Sigma(m,t)}
    {2\Sigma(M,t)^2}
    e^{(5m-4M)t}
    e^{-\frac{\|\varphi\|_\infty^2t^2}{\Sigma(m,t)^2}},
    \\
    A(t,\sigma,m,M)
    &:=
    \frac{\sqrt{\pi}\sigma t^H\Sigma(M,t)}
    {\Sigma(m,t)^2}
    e^{Mt}
    e^{\frac{\|\varphi\|_\infty^2t^2}
    {2\Sigma(M,t)^2}}.
\end{align}

The estimate
\begin{align}
    \sigma^2 e^{2t\min\{a,0\}}t^{2H}
    \leq
    \Sigma(a,t)^2
    \leq
    \sigma^2 e^{2t\max\{a,0\}}t^{2H}
\end{align}
finally let us bound 
\begin{align*}
a(t,\sigma,m,M)
&\geq
\frac{C\sqrt{\pi}}{2}
\exp\!\left\{
t\bigl(5m-4M+m\wedge0-2(M\vee0)\bigr)
-\frac{\|\varphi\|_\infty^2}{\sigma^2}
t^{2-2H}e^{-2t(m\wedge0)}
\right\} \\
&=: \underline{a}(t,\sigma,m,M)
\geq \underline{a}(T,\sigma,m,M),
\end{align*}
\begin{align*}
A(t,\sigma,m,M)
&\leq
\sqrt{\pi}
\exp\!\left\{
t\bigl(M+M\vee0-2(m\wedge0)\bigr)
+\frac{\|\varphi\|_\infty^2}{2\sigma^2}
t^{2-2H}e^{-2t(M\wedge0)}
\right\} \\
&=: \overline{A}(t,\sigma,m,M)
\leq \overline{A}(T,\sigma,m,M).
\end{align*}
The proof is therefore concluded.
\end{proof}

\subsection{Proof of Proposition \ref{prop::upper bound sup norm star projection}}\label{proof::proposition sup norm bound projection}
\begin{proof}
We decompose $\varphi=\varphi^D+\varphi^{-D}:=\sum_{|k|\leq D}\hat\varphi_k e_k+\sum_{|k|>D}\hat\varphi_k e_k$. Since $\varphi^D\in\mathcal{S}^D$ and $\Pi_\star^D$ is the projection onto $\mathcal{S}^D$, we have $\Pi_\star^D\varphi^D=\varphi^D$. Consequently,
\[
\Pi_\star^D\varphi=\varphi^D+\Pi_\star^D\varphi^{-D},
\qquad
\|\Pi_\star^D\varphi\|_\infty\leq\|\varphi^D\|_\infty+\|\Pi_\star^D\varphi^{-D}\|_\infty.
\]

By Assumption~\ref{ass:potential periodicity + regularity}, we have
$C_\varphi:=\sum_{k\in\mathbb Z}(1+|k|)|\hat\varphi_k|<\infty$.
Since $\|e_k\|_\infty\lesssim 1$, it follows that
\[
\|\varphi^D\|_\infty\lesssim\sum_{|k|\leq D}|\hat\varphi_k|\leq C_\varphi.
\]

We now turn to the projection term. Recall that $\Psi(D,T)_{jk}=\langle e_j,e_k\rangle_\star$, for $|j|,|k|\leq D$. Define $\bar e_j:=\sum_{|k|\leq D}(\Psi(D,T)^{-1})_{jk}e_k$. We can now write
\[
\Pi_\star^D\varphi^{-D}=\sum_{|j|\leq D}\langle\varphi^{-D},e_j\rangle_\star\,\bar e_j,
\]
and hence
\begin{align*}
\|\Pi_\star^D\varphi^{-D}\|_\infty
\leq\sum_{|j|\leq D}\|\bar e_j\|_\infty|\langle\varphi^{-D},e_j\rangle_\star|
\leq\sum_{|j|\leq D}\|\bar e_j\|_\infty\sum_{|\ell|>D}|\hat\varphi_\ell||\langle e_\ell,e_j\rangle_\star|.
\end{align*}
For $|\ell|>D$ and $|j|\leq D$, we have
\[
|\langle e_\ell,e_j\rangle_\star|
\lesssim\frac{1}{T}\int_0^T|\hat\mu_t(\ell)\overline{\hat\mu_t(j)}\hat\mu_t(j-\ell)|\,dt
\leq\frac{1}{T}\int_0^T|\hat\mu_t(\ell)|\,dt.
\]
By the estimate established in \eqref{bound::upper bound fourier transform}, for $T\leq\gamma(D)$,
\[
\frac{1}{T}\int_0^T|\hat\mu_t(\ell)|\,dt
\lesssim |\ell|D^{-1}|\hat\rho_0(D)|.
\]
Next, from the definition of $\bar e_j$,
\[
\|\bar e_j\|_\infty\lesssim\sqrt{2D+1}\,\|\Psi^{-1}(D,T)\|_{\mathrm{op}}.
\]
Using \eqref{upper lower bound smalles eigenvalue Gram matrix} and \eqref{bound::lower bound lambda min D}, we have
\[
\|\Psi^{-1}(D,T)\|_{\mathrm{op}}
=\lambda_{\min}(\Psi(D,T))^{-1}
\lesssim c_{\rho_0}^{-1} c_\star^{-1}|\hat\rho_0(D)|^{-1}.
\]
Hence,
\begin{align*}
\|\Pi_\star^D\varphi^{-D}\|_\infty
&\lesssim D^{1/2}\|\Psi^{-1}(D,T)\|_{\mathrm{op}}D^{-1}|\hat\rho_0(D)|
\sum_{|\ell|>D}|\hat\varphi_\ell||\ell|\\
&\lesssim\frac{1}{c_{\rho_0} c_\star\sqrt D}
\sum_{|\ell|>D}|\hat\varphi_\ell||\ell|
\leq\frac{C_\varphi}{\sqrt D}.
\end{align*}

For the derivative, we use
\[
(\Pi_\star^D\varphi)'=(\varphi^D)'+(\Pi_\star^D\varphi^{-D})',
\qquad
(\Pi_\star^D\varphi^{-D})'=\sum_{|j|\leq D}\langle\varphi^{-D},e_j\rangle_\star\,\bar e_j',
\quad
\bar e_j'=\sum_{|k|\leq D}\Psi^{-1}_{jk}e_k'.
\]
Since $\|e_k'\|_\infty\lesssim |k|$, we have
\[
\|(\varphi^D)'\|_\infty
\lesssim\sum_{|k|\leq D}|k|\,|\hat\varphi_k|
\leq C_\varphi.
\]
Moreover, by Cauchy--Schwarz,
\[
\|\bar e_j'\|_\infty
\leq\left(\sum_{|k|\leq D}\|e_k'\|_\infty^2\right)^{1/2}
\left(\sum_{|k|\leq D}|\Psi^{-1}_{jk}|^2\right)^{1/2}
\lesssim D^{3/2}\|\Psi^{-1}(D,T)\|_{\mathrm{op}}.
\]
Repeating the preceding estimates for the projection term, we obtain
\begin{align*}
\|(\Pi_\star^D\varphi^{-D})'\|_\infty
&\leq\sum_{|j|\leq D}\|\bar e_j'\|_\infty|\langle\varphi^{-D},e_j\rangle_\star|\\
&\lesssim D^{3/2}\|\Psi^{-1}(D,T)\|_{\mathrm{op}}D^{-1}|\hat\rho_0(D)|
\sum_{|\ell|>D}|\hat\varphi_\ell||\ell|\\
&\lesssim \sqrt D\,C_\varphi.
\end{align*}
Consequently,
$
\|(\Pi_\star^D\varphi)'\|_\infty
\lesssim \sqrt D\,C_\varphi.
$
\end{proof}

\subsection{Proof of Proposition~\ref{prop:: distance mimmicking estimator part 1}} \label{proof:: Proposition distance malliavin correction}
\begin{proof} We start by decomposing
\begin{align*}
&\left| D^i_s \left(e_k\star\mu^N_t\right)(X^{i,N}_t)
-\left(e'_k\star\mu^N_t\right)(X^{i,N}_t)\sigma\,\mathbb{1}_{s\leq t}\right|\leq \left|D^i_s \left(e_k\star\mu^N_t\right)(X^{i,N}_t)
-D^i_s \left(e_k\star\bar{\mu}_t\right)(\bar{X}^i_t)\right|\\
&\quad\quad\quad+\left|\left(e'_k\star\bar{\mu}_t\right)(\bar{X}^i_t)D^i_s\bar{X}^i_t
-\left(e'_k\star\mu^N_t\right)(X^{i,N}_t)\sigma\,\mathbb{1}_{s\leq t}\right|=:|I_{s,t}|+|II_{s,t}|.
\end{align*}
By Proposition~\ref{collection of bounds composition 1} (ii) together with \eqref{identities partial derivatives psi k}, we have
\begin{align*}
&\mathbb{E}\left[\frac{\alpha_H}{T}\int_0^T\int_0^t
|I_{s,t}||t-s|^{2H-2}\,ds\,dt\right]\leq \frac{T^{2H-1}}{2}C
\sqrt{\|e'_k\|_{\infty}^2+
\|e''_k\|_{\infty}^2}\,N^{-1/2}.
\end{align*}
For the second term, adding and subtracting
\(
\left(e'_k\star\bar{\mu}_t\right)(\bar{X}^i_t)\,
\sigma\,\mathbb{1}_{s\leq t},
\)
and using for $s\leq t$
$
|D^i_s\bar{X}^i_t-\sigma|
\leq \sigma C_{\varphi'}(t)|t-s|,\,
C_{\varphi'}(t)=\exp(t\|\varphi'\|_{\infty})\|\varphi'\|_{\infty},
$
we obtain
\begin{align*}
|II_{s,t}|
&\leq \sigma\, C_{\varphi'}(T)\|e'_k\|_{\infty}|t-s|+\sigma\mathbb{1}_{s\leq t}
\left|\left(e'_k\star\bar{\mu}_t\right)(\bar{X}^i_t)
-\left(e'_k\star\mu^N_t\right)(X^{i,N}_t)\right|.
\end{align*}
Consequently, recalling that $\alpha_H=H(2H-1)$, we have by Proposition~\ref{collection of bounds composition 1} (i):
\begin{align*}
&\mathbb{E}\left[\frac{\alpha_H}{T}\int_0^T\int_0^t
|II_{s,t}||t-s|^{2H-2}\,ds\,dt\right]
\leq \frac{\alpha_H\sigma\, C_{\varphi}(T)\|e'_k\|_{\infty}}{T}
\int_0^T\int_0^t |t-s|^{2H-1}\,ds\,dt\\
&\quad\quad\quad+\frac{\alpha_H\sigma}{T}\mathbb{E}\left[
\int_0^T\left|\left(e'_k\star\bar{\mu}_t\right)(\bar{X}^i_t)
-\left(e'_k\star\mu^N_t\right)(X^{i,N}_t)\right|
\int_0^t|t-s|^{2H-2}\,ds\,dt\right]\\
&\quad\quad\quad\leq \sigma C_{\varphi'}(T)\|e'_k\|_{\infty}\frac{(2H-1)}{2(2H+1)}T^{2H}
+\sigma T^{2H-1}
C \|e''_k\|_{\infty} N^{-1/2}.
\end{align*}

\end{proof}

\subsection{Proof of Lemma~\ref{lemma::bounds on first moment X t (x 0)} }\label{proof::lemma::bounds on first moment X t (x 0)} 
\begin{proof}
Let $Y:= \left|X^*_t(x_0)\right|,$
by the Paley--Zygmund inequality, applied to the nonnegative random
variable $Y^2$, we have
\begin{align*}
    \mathbb P\left(
        Y^2>\theta\,\mathbb E[Y^2]
    \right)
    \geq
    (1-\theta)^2
    \frac{\mathbb E[Y^2]^2}{\mathbb E[Y^4]},
    \qquad
    0<\theta<1.
\end{align*}
    Moreover, by (\ref{eq:clark-ocone-fbm}),
    \begin{align*}
       X_t^*(x_0) = {X}_t^{x_0}- \E{{X}_t^{x_0}}
        =
        \int_0^t
        \E{K_H^*\left(D_t^{x_0}\right)_s|\mathcal{F}_s}
        dW_s .
    \end{align*}
    Hence, by the It\^o isometry,
    \begin{align*}
        \E{\left|{X}_t^{x_0}- \E{{X}_t^{x_0}}\right|^2}
        =
        \E{\int_0^t
        \left(
        \E{K_H^*\left(D{X}_t^{x_0}\right)_s|\mathcal{F}_s}
        \right)^2ds } .
    \end{align*}
    As we assume that $m \leq b(x,s) \leq M$,
    \begin{align*}
        \sigma e^{tm}\mathbb{1}_{[0,t]}(s)
        \leq
        D_s\bar X_t^{x_0}
        =
        \sigma\,\exp\left(\int_s^t
        \partial_xb(\bar{X}_r^{x_0},\bar{\mu}_r)dr \right)
        \,\mathbb{1}_{[0,t]}(s)
        \leq
        \sigma\,e^{tM}\mathbb{1}_{[0,t]}(s).
    \end{align*}
    Since the operator $ K_H^*$ is monotone and linear with $ K_H^*(\mathbb{1}_{[0,t]})(s)
        =
        K_H(t,s)\mathbb{1}_{[0,t]}(s),$
    and $ \int_0^tK_H^2(t,s)\,ds= \E{(B^{H}_t)^2} = t^{2H},$
    we obtain
    \begin{align*}
        \sigma^2t^{2H}e^{2mt}
        \leq
        \E{Y^2}
        \leq
        \sigma^2t^{2H}e^{2Mt},\,\forall x_0 \in \R.
    \end{align*}

    By the Burkholder--Davis--Gundy inequality,
    \begin{align*}
        \E{Y^4}
        \leq
        C_q\sigma^4t^{4H}e^{4Mt}.
    \end{align*}
    Finally we have,
    \begin{align*}
        \E{Y}
        &\geq
        \E{\left[
        Y\,
        \mathbbm{1}_{\{Y>\sqrt{\theta\E{Y^2}}\}}
        \right]}\geq
        \sqrt{\theta\E{Y^2}}\,
        \P\!\left(
        Y^2>\theta\E{Y^2}
        \right)\geq
        \sqrt{\theta}\,
        (1-\theta)
        \frac{\E{Y^2}^{5/2}}{\E{Y^4}}.
    \end{align*}
    Using the estimates above,
    \begin{align*}
        \E{Y}
        \geq
        \frac{\sqrt{\theta}(1-\theta)}{C_q}
        \sigma
        t^H
        e^{(5m-4M)t}.
    \end{align*}
    \(c=\sqrt{\theta}(1-\theta)C_q^{-1}>0\), which is maximized for $\theta = \tfrac{1}{3}$.
\end{proof}         
\subsection{Proof of Corollary \ref{L-derivative dual paring}} \label{proof:CorollaryL-derivative dual paring}
\begin{proof}
   For $ u:  \mu \mapsto \langle b(\cdot,\mu), \mu \rangle = \int_{\R} b(x,\mu) d\mu(x),$
we define the Hilbert space lifting for $X \in L^2(\Omega)$ by
\begin{align*}
    U[X] = \E{b(\mathcal{L}(X),X)},
\end{align*}
and notice that this does only depend on $X$ through its law. For $H\in L^2(\Omega)$ we compute the directional derivative
\begin{align*}
    U'[X](H)
    = \lim_{\varepsilon\to 0}
    \frac{
    \mathbb{E}\Big[
    b(\mathcal{L}(X+\varepsilon H),X+\varepsilon H)
    -
    b(\mathcal{L}(X),X)
    \Big]
    }{\varepsilon}=
    \lim_{\varepsilon\to 0}
    \frac{
    \mathbb{E}\Big[
    b(\mu^\varepsilon, X^\varepsilon)
    -
    b(\mu, X)
    \Big]
    }{\varepsilon},
\end{align*}
where \(\mu^\varepsilon := \mathcal{L}(X^{\varepsilon})\), \(X^\varepsilon := X+\varepsilon H\), and \(\mu := \mathcal{L}(X)\).
We use the triangular decomposition:
\begin{align*}
b(\mu^\varepsilon, X^\varepsilon) - b(\mu, X)
=
\big(b(\mu^\varepsilon, X^\varepsilon) - b(\mu, X^\varepsilon)\big)
+
\big(b(\mu, X^\varepsilon) - b(\mu, X)\big).
\end{align*}
For the first term, using differentiability in \(x\),
$
\lim_{\varepsilon\to 0}
\frac{
\mathbb{E}[b(\mu, X^\varepsilon) - b(\mu, X)]
}{\varepsilon}
=
\mathbb{E}[\partial_x b(\mu, X)\,H].
$
For the second term, let \((\widetilde X,\widetilde H)\) be an independent copy of \((X,H)\). Using Lions differentiability in the measure argument we have, by \eqref{taylor measure expansion}, 
\begin{align*}
b(\mu^\varepsilon, X^{\varepsilon})
=
b(\mu,X^{\varepsilon})
+
\Et{
\partial_{\mu}b(\mu,X^{\varepsilon})(\widetilde X)
(\widetilde X^{\varepsilon}-\widetilde X)
}
+ o (\varepsilon),
\end{align*}
where \(\widetilde X^\varepsilon := \widetilde X+\varepsilon \widetilde H\). Hence
$
\frac{
b(\mu^\varepsilon, X^{\varepsilon})-b(\mu, X^{\varepsilon})
}{\varepsilon}
\to
\E{
\partial_\mu b(\mu,X)(\widetilde X)\widetilde H
}, \varepsilon \to 0.
$
Therefore,
\[
\lim_{\varepsilon \to 0}
\frac{
\E{
b(\mu^\varepsilon, X^{\varepsilon})-b(\mu, X^{\varepsilon})
}
}{\varepsilon}
=
\E{\Et{
\partial_\mu b(\mu,X)(\widetilde X)\widetilde H
}}.
\]
By exchangeability of \((X,H)\) and \((\widetilde X,\widetilde H)\),
\[
\E{\Et{
\partial_\mu b(\mu,X)(\widetilde X)\widetilde H
}}
=
\E{\Et{
\partial_\mu b(\mu,\widetilde X)(X)
} H}.
\]
Therefore,
\begin{align*}
DU[X](H)
=
\mathbb{E}\Big[
\Big(
\partial_x b(\mu, X)
+
\Et{
\partial_\mu b(\mu,\widetilde X)(X)
}
\Big)\,H
\Big].
\end{align*}
This finally yields that
\[\partial_{\mu}\langle b(\cdot,\mu) , \mu \rangle (x)\,=\,\partial_x b(x,\mu) + \int_{\R} \partial_{\mu}b(y,\mu) (x) d\mu(y).\] 
\end{proof}

\subsection{Proofs for propagation of chaos}{\label{s: proof prop}}

\begin{proof}{(Proposition \ref{concentration W_1 distance}.)}
First, by Assumption~\ref{assumption :: regularity drift} we have that $(x,\mu)\mapsto b(x,\mu)$ is uniformly bounded, hence, 
\begin{align*}
    |\Bar{X}_t|^2 \le  3\left( |\bar{X}_0|^2 + t^2\|b\|^2_{\infty}+ \sigma^2 |\bar{B}^H_t|^2\right) .
\end{align*}

Since $\bar{X}_0$ and $(\bar{B}^H_t)_{t\leq T}$ are independent, the exponential moment factorizes:
\begin{align*}
    \mathbb{E}\Big[\exp\big(\gamma |\Bar{X}_t|^2 \big)\Big]
    \le e^{3\gamma t^2 \|b\|^2_{\infty}}\mathbb{E}\Big[\exp\big(3\gamma  |\bar{X}_0|^2 \big)\Big] 
      \, \mathbb{E}\Big[\exp\big(3\gamma  \sigma^2 |\bar{B}^H_t|^2 \big)\Big] < \infty,
\end{align*}
which is by Assumption~\ref{sub gaussianity assumption} finite for any
\begin{align*}
    \gamma < \frac{1}{3\left(\lambda^2 \,\lor\,T^{2H} \sigma^2 \right)}.
\end{align*}
The concentration inequality follows then from \cite[Theorem 2]{fournier:hal-00915365} with the choice $\alpha = 2$.
\end{proof}

\begin{proof}{(Theorem \ref{Propagation of chaos particles}).}
By Proposition~\ref{concentration W_1 distance}, for all $z>0$:
\begin{align*}
    \mathbb{P}\big(N W_1^2(\Bar{\mu}_t^N,\Bar{\mu}_t) > z\big)
    = \mathbb{P}\Big(W_1^2(\Bar{\mu}_t^N,\Bar{\mu}_t) > \tfrac{z}{N}\Big)
    \leq\,C \exp(-\mathfrak{c} z).
\end{align*}

Using the identity for moments of nonnegative random variables we have,
\begin{align*}
    \mathbb{E}\Big[\big(N W_1^2(\Bar{\mu}_t^N,\Bar{\mu}_t)\big)^{q/2}\Big]
    &= \frac{q}{2} \int_0^\infty z^{\frac{q}{2}-1}
    \,\mathbb{P}\big(N W_1^2(\Bar{\mu}_t^N,\Bar{\mu}_t) > z\big)\,dz \\
    &\leq C \int_0^\infty z^{\frac{q}{2}-1} e^{-\mathfrak{c} z}\,dz
    =: C_q < \infty.
\end{align*}
Therefore,
\begin{align}\label{W1 concentration 1}
    \mathbb{E}\big[ W_1^q(\Bar{\mu}_t^N,\Bar{\mu}_t) \big]
    \leq\,C_q N^{-q/2}.
\end{align}

Next, using a standard coupling argument we have,
\begin{align*}
    W_1(\mu^N_t,\bar{\mu}_t^N) &\leq
    \frac{1}{N}\sum_{i=1}^N|X^{i,N}_t - \Bar{X}^i_t|\\
    &\leq\,\|\partial_x b\|_{\infty}\int_0^t 
         \frac{1}{N}\sum_{i=1}^N|X^{i,N}_s - \Bar{X}^i_s|\,ds+\|\partial_\mu b\|_{\infty}\int_{0}^t W_1(\mu_s^N,\bar{\mu}_s)ds\\
        &\leq \left(\|\partial_x b\|_{\infty}+\|\partial_\mu b\|_{\infty} \right)\int_0^t 
         \frac{1}{N}\sum_{i=1}^N|X^{i,N}_s - \Bar{X}^i_s|\,ds + \|\partial_\mu b\|_{\infty}\int_0^t W_1( \bar{\mu}^N_s,\bar{\mu})ds,
\end{align*}
where we have used again that $W_1(\mu_s^N,\bar{\mu}_s) \leq \frac{1}{N}\sum_{i=1}^N |X^{i,N}_s-\bar{X}_s^i| + W_1(\bar{\mu}^N_s,\bar{\mu}_s)$.
Applying Gronwall's lemma on the coupling $\frac{1}{N}\sum_{i=1}^N |X^{i,N}_t-\bar{X}_t^i|$ then yields,
\begin{align*}
    W_1(\mu_t^N,\bar{\mu}_t^N) \leq \frac{1}{N}\sum_{i=1}^N|X^{i,N}_t - \Bar{X}^i_t| \leq \|\partial_\mu b\|_{\infty}\exp(T(\|\partial_x b\|_{\infty}+\|\partial_\mu b\|_{\infty}))\int_{0}^t W_1(\bar{\mu}_s^N,\bar{\mu}_s)ds. 
\end{align*}
We conclude with Jensen's inequality and \eqref{W1 concentration 1} that
\begin{align*}
    \E{\sup_{t\leq T}W^q_1(\mu_t^N,\bar{\mu}_t^N) }&\leq \exp(q T(\|\partial_x b\|_{\infty}+\|\partial_\mu b\|_{\infty}))\|\partial_\mu b\|^q_{\infty} T^{q-1}\left(\int_0^T \E{W^q_1(\bar{\mu}_s^N,\bar{\mu}_s)}ds\right)\notag\\
    &\leq \exp(q T(\|\partial_x b\|_{\infty}+\|\partial_\mu b\|_{\infty}))T^q\|\partial_\mu b\|^q_{\infty} C_q N^{-q/2}\notag\\
    &\leq  \exp(q T(\|\partial_x b\|_{\infty}+2\|\partial_\mu b\|_{\infty}))C_q N^{-q/2} \\
    &\leq C^q_T C_q N^{-q/2},\notag
\end{align*}
with $C_T = \exp(2T(\|\partial_x b\|_{\infty}+\|\partial_\mu b\|_{\infty}))$.
From here we can now conclude the result in $W_1$ distance since,
\begin{align}
    \sup_{t\leq T}\E{W^q_1(\mu_t^N,\bar{\mu}_t)} &\leq 2^{q-1}\E{\sup_{t\leq T}W^q_1(\mu_t^N,\bar{\mu}_t^N) } +  2^{q-1}\sup_{t\leq T}\E{W^q_1(\bar{\mu}_t^N,\bar{\mu}_t)}\notag\\
    &\leq 2^{q-1} C_q (C^q_T + 1) N^{-q/2} \leq 2^{q} C_q C_T^q.\label{bound W1 sharp}
\end{align}
To finish the proof on the path-level we argue again by Gronwall's lemma and the previous coupling argument for $1\leq i \leq N$,
\[|X^{i,N}_t-\bar{X}^i_t| \leq \exp(T\|\partial_x b\|_{\infty}) \|\partial_{\mu}b\|_{\infty}\left(\int_0^T W_1(\mu_t^N,\bar{\mu}_t)dt\right),\]
and using \eqref{W1 concentration 1} and \eqref{bound W1 sharp} finally yields,
\begin{align*}
    \E{\sup_{t\leq T}|X^{i,N}_t-\bar{X}^i_t|^q} &\leq \exp(q T\|\partial_x b\|_{\infty})T^q\|\partial_\mu b\|^q_{\infty}2^q C_q C^q_T  N^{-q/2}\\
    &\leq \exp(q T(\|\partial_x b\|_{\infty}+2\|\partial_\mu b\|_{\infty})) C_q C^q_T  N^{-q/2}\\
    &\leq  C_qC_T^{2q} N^{-q/2}.
\end{align*}

\end{proof}
\begin{proof}{(Theorem \ref{thm::poc Malliavin derivatives}).}
        (1) We have for the empirical average of the $j$-th Malliavin derivatives:
    \begin{align*}
        \frac{1}{N}\sum_{i=1}^N  |D_s^jX^{i,N}_t| &\leq \frac{\sigma}{N}+\int_s^t \frac{1}{N}\sum_{i= 1}^N  \left(|\partial_x b(X^{i,N}_r,\mu_r^N)|\,|D_s^jX^{i,N}_r| +\frac{1}{N}\sum_{k=1}^N |\partial_{\mu}b(X^{i,N}_r,\mu_r^N)(X^{k,N}_r)| \,| D^j_sX^{k,N}_r| \right)dr\\
        &\leq \frac{\sigma}{N}+(\|\partial_x b\|_{\infty} + \|\partial_\mu b\|_{\infty} )\int_s^t \left(\frac{1}{N}\sum_{i=1}^N | D^j_sX^{i,N}_r|\right) dr.    
    \end{align*}
    By Gronwall's lemma we bound 
    \begin{align}
          \frac{1}{N}\sum_{i=1}^N  |D_s^jX^{i,N}_t| \leq \frac{\sigma\exp\left({T(\|\partial_x b\|_{\infty} + \|\partial_\mu b\|_{\infty} )}\right)}{N}. \label{bound mean Malliavin derivatives}
    \end{align}
    Plugging this back into (\ref{Malliavin derivative IPS}) yields,
    \begin{align*}
         |D_s^jX^{i,N}_t| &\leq  \|\partial_x b\|_{\infty}\int_s^t \,|D_s^jX^{i,N}_r| dr +\sigma\left(\mathbb{1}_{\{i=j\}}+\frac{\exp\left({T(\|\partial_x b\|_{\infty} + \|\partial_\mu b\|_{\infty} )}\right) }{N}\right),
    \end{align*}
    and so, again by Gronwall,
    \begin{align*}
        |D_s^jX^{i,N}_t|\,\leq  \mathbb{1}_{\{i=j\}}\sigma \exp(T\|\partial_x b\|_{\infty})+\frac{\sigma\exp\left({T(2\|\partial_x b\|_{\infty} + \|\partial_\mu b\|_{\infty} )}\right)}{N} \leq \mathbb{1}_{\{i=j\}}\sigma \exp(T\|\partial_x b\|_{\infty})+\frac{\sigma }{N}\,C_T.
    \end{align*}
    \begin{align*}   
        |D_s^i\bar{X}^{i}_t -D_s^iX^{i,N}_t|\,&\leq\, \int_s^t |\partial_x b(\bar{X}^i_r,\bar{\mu}_r)D_s^j\bar{X}^i_r - \partial_x b(X^{i,N}_r,\mu_r^N)D_s^jX^{i,N}_r|^qdr\\
        &+\int_s^t\frac{1}{N}\sum_{k=1}^N \partial_{\mu}b(X^{i,N}_r,\mu_r^N)(X^{k,N}_r) D^j_sX^{k,N}_rdr\\
        &\,\leq\,\|\partial_x b\|_{\infty}\int_s^t |D_s^j\bar{X}^i_r-D_s^jX^{i,N}_r|dr + L(\partial_x b)\|D_{\cdot}^i\bar{X}^i_{\cdot}\|_{\infty} \int_s^t \left(|\bar{X}^i_r-X^{i,N}_r|+W_1(\mu_r^N, \bar{\mu}_r)\right) dr\\
        &+ T\|\partial_{\mu}b\|_{\infty} \frac{\sigma\exp(T( \|\partial_{x}b\|_{\infty}+ \|\partial_{\mu}b\|_{\infty}))}{N}.
    \end{align*}
    Gronwall's lemma gives us now, using $\|D_{\cdot}^i\bar{X}^i_{\cdot}\|_{\infty}\leq \exp(T\|\partial_x b\|_{\infty})$,
    \begin{align*}
        |D_s^i\bar{X}^{i}_t -D_s^iX^{i,N}_t| &\leq \exp(2T\|\partial_xb\|_{\infty})  L(\partial_x b)\int_0^T \left(|\bar{X}^i_r-X^{i,N}_r|+W_1(\mu_r^N, \bar{\mu}_r)\right) dr \\        &+\exp(T\|\partial_xb\|_{\infty})\|\partial_{\mu}b\|_{\infty} \frac{\sigma\exp(T( \|\partial_{x}b\|_{\infty}+ \|\partial_{\mu}b\|_{\infty}))}{N}.
    \end{align*}
 By Jensen and Theorem~\ref{Propagation of chaos particles} we finally have  
 \begin{align*}
     &\E{\sup_{0\leq s\leq t \leq T} |D_s^i\bar{X}^{i}_t -D_s^iX^{i,N}_t|^q} \\
     &\qquad\leq 2^{q-1} \exp(2q T\|\partial_xb\|_{\infty}) T^q  L(\partial_x b)^qC_q\left(  2^{q-1}2^q C_T^q + 2^{q-1} C^{2q}_T   \right) N^{-q/2}+ 2^{q-1} \exp(qT\|\partial_xb\|_{\infty})\frac{\sigma^q C_T^q}{N^q}\\
     &\qquad\leq C_q\left(8T C_T^2L(\partial_x b)\exp(2 T\|\partial_xb\|_{\infty})\right)^q N^{-q/2}+ \left(\frac{2\exp(T\|\partial_xb\|_{\infty})\sigma C_T}{N}\right)^q.
 \end{align*}
\end{proof}

\bibliographystyle{plain} 
\bibliography{references}  
\end{document}